\documentclass[11pt,reqno]{amsart}
\usepackage[T1]{fontenc}
\usepackage{lmodern,amsmath,amssymb,mathtools}
\usepackage[expansion=false]{microtype}
\usepackage[a4paper,top=26mm,bottom=26mm,left=27mm,right=27mm,headheight=14pt]{geometry}
\usepackage{xcolor}
\usepackage{tikz}
\usetikzlibrary{arrows.meta,positioning}
\definecolor{navy}{RGB}{23,67,99}
\usepackage[colorlinks=true,allcolors=navy,pdfusetitle]{hyperref}
\newtheorem{theorem}{Theorem}[section]
\newtheorem{lemma}[theorem]{Lemma}
\newtheorem{corollary}[theorem]{Corollary}
\newtheorem{proposition}[theorem]{Proposition}
\newtheorem*{theoremA}{Theorem A}
\newtheorem{claim}[theorem]{Claim}
\theoremstyle{definition}
\newtheorem{definition}[theorem]{Definition}
\newtheorem{example}[theorem]{Example}
\newtheorem{question}[theorem]{Question}
\theoremstyle{remark}
\newtheorem{remark}[theorem]{Remark}
\numberwithin{equation}{section}
\allowdisplaybreaks[3]
\newcommand{\fint}{\mathop{\mkern2mu\rlap{-}\!\int}\nolimits}
\newcommand{\ind}{\mathbf{1}}
\newcommand{\cP}{\mathcal P}
\newcommand{\cW}{\mathcal W}

\title[Lossless endpoint Strichartz estimates on waveguides]{Lossless global endpoint Strichartz estimates on waveguides
via subcritical periodic Strichartz estimates}
\author{Kailong Yang}
\address{National Center for Applied Mathematics in Chongqing, Chongqing Normal University,
Chongqing 401331, China}
\email{ykailong@mail.ustc.edu.cn}
\date{December 18, 2026}
\begin{document}
\begin{abstract}
We study the global-in-time endpoint Strichartz estimate for the Schr\"odinger equation on the
waveguide manifolds $\mathbb R^m\times\mathbb T^n$, which is an open question raised by Barron, Christ and Pausader. We first show that the
optimal constant of the lossless waveguide estimate is comparable to the optimal constant of the
local periodic $L^2\to L^p$ Strichartz estimate on $[0,1]\times\mathbb T^n$ at the same exponent
$p=2+4/(m+n)$. This exponent lies below the critical periodic exponent $2+4/n$, so the waveguide
problem is equivalent to a subcritical periodic problem; when $m\ge n$ only the range
$2\le p\le 2+2/n$ is needed. We then prove lossless periodic estimates on $\mathbb T^1$ for
$2\le p\le4$, on the square torus $\mathbb T^2$ for $2\le p<4$, and on $\mathbb T^d$, $d\ge2$, for
$2\le p\le 2+2/d+\varepsilon_d$ with some $\varepsilon_d>0$. The estimate on $\mathbb T^2$ settles
Bourgain's conjecture on lossless subcritical periodic Strichartz estimates for the
two-dimensional torus. Consequently the global endpoint
estimate holds with $L^2$ data on $\mathbb R^m\times\mathbb T^n$ whenever $m\ge n\ge1$, and on
$\mathbb R\times\mathbb T^2$. Both exponents in the estimate are sharp.
\end{abstract}
\maketitle
\setcounter{tocdepth}{1}
\tableofcontents

\section{Introduction}\label{sec:intro}

\subsection{The problem}\label{sec:intro-problem}
Strichartz estimates are basic tools in the study of dispersive equations. On the Euclidean space
$\mathbb R^d$ the estimate $\|e^{it\Delta}\phi\|_{L^{2(d+2)/d}_{t,x}(\mathbb R\times\mathbb R^d)}
\lesssim\|\phi\|_{L^2(\mathbb R^d)}$ holds globally in time and without any loss. On the torus
$\mathbb T^d$ the situation is different in two ways. First, the estimate can only hold locally in
time, since a single Fourier mode never disperses. Second, even locally in time, at the critical
exponent $2+4/d$ a logarithmic loss in $N$ is unavoidable for data at frequency $N$, while a loss of
$N^\varepsilon$ suffices, by the work of Bourgain \cite{Bourgain} and
Bourgain--Demeter \cite[Theorem~2.4]{BD}. Above the critical exponent the
scale-invariant estimates are due to Killip and Vi\c{s}an \cite[Theorem~1.1]{KV}.

In this paper we study the waveguide manifolds
\begin{equation}\label{eq:X}
 X_{m,n}=\mathbb R^m\times\mathbb T^n,\qquad
 \mathbb T=\mathbb R/(2\pi\mathbb Z),
\end{equation}
which interpolate between these two situations. We use Lebesgue measure on $\mathbb R^m$ and Haar
probability measure on $\mathbb T^n$, and we write $U_{m,n}(t)=e^{it\Delta_{X_{m,n}}}$ for the free
group, which is the Fourier multiplier $\exp(-it(|\xi|^2+|k|^2))$, $(\xi,k)\in\mathbb R^m\times\mathbb
Z^n$.

Two heuristic observations determine the form of the estimate one can hope for. On a short time
interval, a wave on $X_{m,n}$ can concentrate in all $m+n$ spatial variables, so locally in time
the relevant exponent is the Euclidean one in dimension $m+n$. On the other hand, a wave in a single
periodic mode disperses only in the $m$ Euclidean variables, however long it evolves. Hence, globally
in time, one can only hope to sum the local norms in a weaker sequence space. For finite $p,q$
we therefore measure solutions in the norm
\begin{equation}\label{eq:block}
 \|u\|_{\ell^q_\gamma L^p(X_{m,n})}
 =\Big(\sum_{\gamma\in\mathbb Z}
    \|u\|_{L^p([\gamma,\gamma+1)\times X_{m,n})}^q\Big)^{1/q}.
\end{equation}

On $\mathbb R\times\mathbb T$, Takaoka and Tzvetkov \cite{TT} first proved the local $L^4$
Strichartz estimate without derivative loss. Hani and Pausader \cite{HP} then introduced norms of
the form \eqref{eq:block}, in their study of scattering for the energy-critical (quintic) equation
on $\mathbb R\times\mathbb T^2$; see \cite[Theorem~3.1]{HP}, where $p>4$ and the data are frequency
localized. Barron \cite{Barron} generalized these estimates to all $\mathbb R^m\times\mathbb T^n$.
We state his result in our notation; Barron writes $\mathbb R^n\times\mathbb T^d$ with $n$
Euclidean and $d$ periodic directions.

\begin{theoremA}[Barron {\cite[Theorem~1]{Barron}}]
Let $m,n\ge1$, $p^*=2+4/(m+n)$ and $q(p)=4p/(m(p-2))$. For $p>p^*$ with $q(p)>2$,
\begin{equation}\label{eq:barron}
 \|e^{it\Delta_{X_{m,n}}}f\|_{\ell^{q(p)}_\gamma L^p(X_{m,n})}
 \lesssim\|f\|_{H^s(X_{m,n})},\qquad s=\frac{m+n}2-\frac{m+n+2}p .
\end{equation}
At the endpoint $p=p^*$, \eqref{eq:barron} holds with $q=q(p^*)$ for every $s>0$, with a constant
that blows up as $s\to0$:
\begin{equation}\label{eq:barron-end}
 \|e^{it\Delta_{X_{m,n}}}f\|_{\ell^{q}_\gamma L^{p}(X_{m,n})}
 \lesssim_\varepsilon\|f\|_{H^\varepsilon(X_{m,n})},\qquad
 p=2+\frac4{m+n},\qquad q=\frac{2(m+n+2)}m .
\end{equation}
\end{theoremA}

\begin{remark}\label{rem-intro-scaling}
The regularity $s$ in \eqref{eq:barron} is the one dictated by scaling in the local regime, and it
vanishes exactly at $p=p^*$. Similarly $q(p^*)=2(m+n+2)/m$ is the exponent in
\eqref{eq:barron-end}. Thus \eqref{eq:barron-end} is the only estimate of this family in which
$L^2$ data could be allowed, and Proposition~\ref{prp-blockoptimal} below shows that neither
exponent can be improved. Barron uses the overlapping intervals $[\gamma-1,\gamma+1]$; each of them
is the union of two consecutive unit intervals up to endpoints, so his norm is equivalent to
\eqref{eq:block}.
\end{remark}

Right after his Theorem~1, Barron remarks that at the endpoint one expects the estimate to hold
with $s=0$, at least when the number of Euclidean directions is at least the number of periodic
ones, that is $m\ge n$ in our notation, and that his techniques do not seem sufficient for this
case; see also \cite[Remark~6.3]{Barron}. For $\mathbb R\times\mathbb T$ the endpoint was settled by
Barron, Christ and Pausader \cite[Theorem~1.1]{BCP}, who proved the $\ell^8_\gamma L^4$ estimate
with $L^2$ data and asked whether the analogous lossless estimate holds on every $\mathbb
R^m\times\mathbb T^n$ \cite[Question~(1)]{BCP}. For higher-dimensional waveguides the
endpoint exponent satisfies $p<4$, and the counting arguments available at the even exponent $p=4$
no longer apply. We refer also to Deng, Di, Ma, Yan and Yang for long-time estimates on waveguides
obtained from Theorem~A \cite[Theorem~1.1]{DDMYY}, and for improvements on three-dimensional
waveguides \cite[Theorem~1.4]{DDMYY}.

This leads to the question that motivates the present paper.
\begin{question}\label{q:barron}
Can the derivative loss in \eqref{eq:barron-end} be removed, namely does
\begin{equation}\label{eq:goal}
 \|e^{it\Delta_{X_{m,n}}}f\|_{\ell^{q}_\gamma L^{p}(X_{m,n})}\lesssim\|f\|_{L^2(X_{m,n})},
 \qquad p=2+\frac4{m+n},\quad q=\frac{2(m+n+2)}m,
\end{equation}
hold? In particular, when $m\ge n$, is the dispersion in the noncompact directions strong enough
to remove the loss?
\end{question}

Our main result, Theorem~\ref{thm-vwave} below, answers Question~\ref{q:barron} affirmatively for
all $m\ge n\ge1$ and for $\mathbb R\times\mathbb T^2$. The proof has two independent halves. In
the first half (Section~\ref{sec:intro-reduction}) we show that Question~\ref{q:barron} is
equivalent to a lossless \emph{periodic} Strichartz estimate at the same exponent, and that this
periodic exponent is subcritical. In the second half (Section~\ref{sec:intro-periodic}) we prove
the required subcritical periodic estimates.

\subsection{Reduction to a subcritical periodic problem}\label{sec:intro-reduction}
For $p\ge2$ and $n\ge1$ let
\begin{equation}\label{eq:Pn}
 \cP_n(p)=\sup_{\|g\|_{L^2(\mathbb T^n)}=1}
 \|e^{it\Delta_{\mathbb T^n}}g\|_{L^p([0,1]\times\mathbb T^n)}\in[1,\infty]
\end{equation}
be the optimal constant of the local periodic Strichartz estimate, and let
\begin{equation}\label{eq:Wmn}
 \cW_{m,n}=\sup_{\|f\|_{L^2(X_{m,n})}=1}
 \|e^{it\Delta_{X_{m,n}}}f\|_{\ell^{q}_\gamma L^{p}(X_{m,n})}\in(0,\infty],
 \qquad p=2+\frac4{m+n},\quad q=\frac{2(m+n+2)}m,
\end{equation}
be the optimal constant of the global endpoint estimate \eqref{eq:goal}. Our first result says that
these two constants are comparable.

\begin{theorem}[Equivalence at the same exponent]\label{thm-equiv}
For all integers $m,n\ge1$,
\begin{equation}\label{eq:equiv}
 \boxed{\ \cW_{m,n}\sim_{m,n}\cP_n\Big(2+\frac4{m+n}\Big).\ }
\end{equation}
Both sides are finite or infinite simultaneously. The comparison also holds for each fixed bound
$N$ on the number of periodic Fourier modes of the data, with no restriction on the Euclidean
frequencies; see Theorem~\ref{thm-exact}.
\end{theorem}

The lower bound in \eqref{eq:equiv} is elementary: we test \eqref{eq:goal} on a fixed Gaussian in
the Euclidean variables times an arbitrary periodic datum and keep only the first time block. The
content of Theorem~\ref{thm-equiv} is the upper bound. There the Euclidean directions are added one
at a time by a lossless lifting theorem (Theorem~\ref{thm-time}), and each added direction moves
exactly the amount $1/(m+n)$ of integrability from short time intervals to the summation over unit
blocks; see \eqref{eq:budget} and Section~\ref{sec:ov-transfer}.

\begin{remark}\label{rem-intro-equiv}
Theorem~\ref{thm-equiv} has no loss in the exponent: a lossless periodic estimate at exactly
$p=2+4/(m+n)$ gives the waveguide endpoint, and conversely a counterexample to the periodic
estimate at this exponent is a counterexample to \eqref{eq:goal}. The comparison holds for data
with arbitrary correlations between the Euclidean frequencies and the periodic modes; no
factorization of the data is assumed.
\end{remark}

The point of \eqref{eq:equiv} is the elementary inequality
\begin{equation}\label{eq:subcritical}
 2+\frac4{m+n}<2+\frac4n .
\end{equation}
The right side is the critical exponent on $\mathbb T^n$, where a loss is unavoidable. Thus
\emph{adding Euclidean directions lowers the periodic exponent required by the waveguide
endpoint}, and the critical problem \eqref{eq:goal} on $X_{m,n}$ is converted into a
\emph{subcritical} Strichartz problem on $\mathbb T^n$ alone. This is the guiding idea of the
paper. Theorem~\ref{thm-equiv} also has a monotonicity consequence in $m$
(Corollary~\ref{cor-threshold}): for fixed $n$, the lossless endpoint holds for every $m\ge1$ if
and only if $\cP_n(2+4/(n+1))<\infty$.

\subsubsection*{The periodic range required}
By Theorem~\ref{thm-equiv}, to answer Question~\ref{q:barron} for all $m\ge n\ge1$ it suffices to
prove the lossless periodic estimate
\begin{equation}\label{eq:per-goal}
 \|e^{it\Delta_{\mathbb T^n}}g\|_{L^p([0,1]\times\mathbb T^n)}\lesssim\|g\|_{L^2(\mathbb T^n)}
 \qquad\text{for}\qquad
 \boxed{\ 2\le p\le 2+\frac2n\ }.
\end{equation}
Indeed, the exponents are related by
\begin{equation}\label{eq:key}
 \boxed{\ 2+\frac4{m+n}\le 2+\frac2n\quad\Longleftrightarrow\quad m\ge n,\ }
\end{equation}
with equality exactly on the diagonal $m=n$, where the periodic estimate must reach the exponent
$2+2/n$ itself. In other words, the condition $m\ge n$ in Barron's expectation is exactly the
condition that the required periodic exponent lies in the range \eqref{eq:per-goal}. This range lies strictly inside Bourgain's subcritical range $2\le p<2+4/n$,
in which the lossless estimate is conjectured \cite[p.~119,~(3.2)]{Bourgain}; see also
\cite[(1.13)]{WX}.

\subsection{Lossless subcritical periodic estimates}\label{sec:intro-periodic}
We prove \eqref{eq:per-goal}, proceeding from the special to the general. It is convenient to work
on the unit-period torus $\mathbb T_1=\mathbb R/\mathbb Z$. We put $e(s)=\exp(2\pi i s)$ and, for
finite sequences,
\begin{equation}\label{eq:ext}
 E_d a(x,t)=\sum_{k\in\mathbb Z^d}a_k e(k\cdot x-|k|^2t),
 \qquad (x,t)\in\mathbb T_1^{d+1}.
\end{equation}
By time periodicity and the change of variables $y=2\pi x$, $t\mapsto 2\pi t$, the bound
$\cP_n(p)<\infty$ is equivalent to $\|E_na\|_{L^p(\mathbb T_1^{n+1})}\lesssim\|a\|_{\ell^2}$.
Table~\ref{tab:periodic} summarizes the three periodic estimates we use.

\begin{table}[htbp]
\caption{Lossless periodic estimates used in this paper.}
\label{tab:periodic}
\centering
\renewcommand{\arraystretch}{1.25}
\small
\begin{tabular}{p{2.2cm}p{2.9cm}p{3.3cm}p{5.2cm}}
\hline
Torus & Lossless range & Needed here & Main tool\\
\hline
$\mathbb T^1$ & $2\le p\le4$ & $p\le 4$ & Fourier orthogonality (Lemma~\ref{lem-circle})\\
square $\mathbb T^2$ & $2\le p<4$ & $p\le 3$ ($p\le10/3$ for $m=1$)
 & residue classes, weighted orthogonality (Theorem~\ref{thm-square})\\
$\mathbb T^d$, $d\ge2$ & $2\le p\le2+\frac2d+\varepsilon_d$ & $p\le 2+\frac2d$ ($m\ge n$)
 & heat flow, multilinear rank induction (Theorem~\ref{thm-realform})\\
\hline
\end{tabular}
\end{table}

\subsubsection*{One dimension}
On $\mathbb T^1$ the fourth moment is controlled by Fourier orthogonality alone
(Lemma~\ref{lem-circle}), and $2+2/1=4$. Deng, Fan, Guo, Guo and Luo \cite[Corollary~1.2
and~(1.3)]{DFGGL} have proved the entire one-dimensional subcritical range $2<p<6$; we only need
$p\le4$.

\subsubsection*{The square torus}
In two dimensions Herr and Kwak \cite[Theorem~1.1]{HK} proved the sharp $L^4$ bound with the factor
$(\log\#S)^{1/4}$ for frequency supports $S$. Interpolation with Parseval still leaves a dependence
on the support, so we estimate the smaller moments directly.

\begin{theorem}[The square torus]\label{thm-square}
For $2\le p<4$ and every $a\in\ell^2(\mathbb Z^2)$,
\begin{equation}
 \int_{\mathbb T_1^3} |E_2a|^p\le \Big(1+\frac{32}{4-p}\Big)\|a\|_{\ell^2}^p .
\end{equation}
Here $E_2a$ is defined by convergence in $L^2$. The order $(4-p)^{-1}$ of the constant is sharp
(Proposition~\ref{prp-growth}).
\end{theorem}

Theorem~\ref{thm-square} settles Bourgain's conjecture \cite[p.~119,~(3.2)]{Bourgain} on
$\mathbb T^2$: the lossless estimate holds in the whole subcritical range $2\le p<4$, with a
constant independent of the frequency support. Wang and Xiong \cite[(1.13)]{WX} list this
conjecture as open in dimensions $d\ge2$; on $\mathbb T^1$ the full range $2<p<6$ is due to
\cite{DFGGL}. For $d\ge3$, Theorem~\ref{thm-realform} below gives part of the conjectured range.

\begin{remark}\label{rem-intro-square}
The blow-up of the constant as $p\to4$ is unavoidable: at $p=4$ the logarithmic loss of
\cite{HK} is attained by the box example, and Proposition~\ref{prp-growth} shows that the moment
constant is comparable to $(4-p)^{-1}$ for $3\le p<4$. For the waveguide application only $p\le
10/3$ is needed, where the constant is at most $49$.

Conversely, Theorem~\ref{thm-square} recovers the bound of \cite{HK} for box supports. If $a$ is
supported in $\{k:|k|_\infty\le N\}$ with $N\ge3$, then $E_2a$ is a trigonometric polynomial whose
frequencies lie in a box with $O(N^4)$ points. Bernstein's inequality and Theorem~\ref{thm-square}
with $p=4-1/\log N$ give
\[
 \|E_2a\|_{L^4(\mathbb T_1^3)}\lesssim N^{4(\frac1p-\frac14)}\|E_2a\|_{L^p(\mathbb T_1^3)}
 \lesssim(\log N)^{1/4}\|a\|_{\ell^2},
\]
since $N^{4(1/p-1/4)}=e^{1/p}\le e$ and $(1+32\log N)^{1/p}\lesssim(\log N)^{1/4}$.
\end{remark}

The proof starts from the triadic decomposition of Deng, Fan, Guo, Guo and Luo for the
one-dimensional parabola \cite[Section~2.1, see also Proposition~1.7]{DFGGL}. Two new difficulties arise
in the plane. First, a frequency difference and its energy determine the parent residue class only
up to a line; we control the overlap on each line by probability weights
(Lemma~\ref{lem-probability}). Second, the nonzero first digits split into four directions modulo
three. We recover the singular weight $S^{q-2}$ in a moment of order $2q<4$ by a weighted form of
orthogonality (Lemma~\ref{lem-resolvent}), and close a recursion for a mixed moment by conditional
averaging (Lemma~\ref{lem-fibre}). The heuristics are explained in Section~\ref{sec:ov-square}.

\subsubsection*{General dimensions}
For $d\ge2$ we obtain a range slightly beyond $2+2/d$, uniformly over rational quadratic forms. We
write $k^t$ for the transpose of a column $k$.

\begin{theorem}[Periodic estimates for rational forms]\label{thm-realform}
For every integer $d\ge2$ there are $\varepsilon_d>0$ and $C_d<\infty$ with the following
property. Let $D$ be a rational symmetric positive definite $d\times d$ matrix and let $L$ be any
positive integer such that $LD$ has integral entries. If
\begin{equation}
 2\le p\le 2+\frac2d+\varepsilon_d ,
\end{equation}
then for every $a\in\ell^2(\mathbb Z^d)$,
\begin{equation}
 \frac{1}{L}\int_0^L\!\!\int_{\mathbb T_1^d}
 \Big|\sum_{k\in\mathbb Z^d} a_k e(k\cdot x-k^tDk\,t)\Big|^p\,dx\,dt
 \le C_d\|a\|_2^p .
\end{equation}
The sum is understood in $L^2$. Both constants are independent of $D$ and $L$.
\end{theorem}

The exponent $2+2/d$ is exactly the endpoint of the $(d+1)$-linear (Loomis--Whitney type) estimate
in the $d+1$ space-time variables, and $\varepsilon_d>0$ measures how far beyond it the argument
reaches. The proof evolves the squared moduli of the waves by heat flow, in the spirit of Bennett,
Carbery and Tao \cite{BCT}. At lower multilinear rank the heat-flow monotonicity can fail. We show
that this failure selects a frequency difference in a direction complementary to the normals
already known, localize it in frequency, and turn it into one more normal direction. An induction
on the rank closes with a full-rank estimate (Lemma~\ref{lem-topheat}). The uniformity in $D$ is
used inside the proof, because rational changes of coordinates are made each time the rank
increases; for the waveguide application only $D=I$ and $L=1$ are needed. The heuristics are
explained in Section~\ref{sec:ov-heat}.

\begin{remark}\label{rem-eps}
The increment $\varepsilon_d$ in Theorem~\ref{thm-realform} is not effective: it is fixed only
after all lower-rank constants, and those come in part from a compactness argument (the detection
step in Section~\ref{heat3}). The proof gives no explicit lower bound for $\varepsilon_d$.
\end{remark}

\subsection{Main result: answer to Barron's question for $m\ge n$}\label{sec:intro-main}
Inserting the periodic estimates into Theorem~\ref{thm-equiv} we obtain the lossless global
endpoint estimate.

\begin{theorem}[Lossless global endpoint]\label{thm-vwave}
Let $m\ge n\ge1$ be integers. Set
\begin{equation}
 p_{m,n}=2+\frac4{m+n},\qquad q_{m,n}=\frac{2(m+n+2)}{m}.
\end{equation}
Then for every $f\in L^2(X_{m,n})$,
\begin{equation}\label{eq:main}
 \boxed{\ \|e^{it\Delta_{X_{m,n}}} f\|_{\ell^{q_{m,n}}_\gamma L^{p_{m,n}}(X_{m,n})}
 \le C_{m,n}\|f\|_{L^2(X_{m,n})}.\ }
\end{equation}
The same conclusion holds for $(m,n)=(1,2)$, that is, on $\mathbb R\times\mathbb T^2$.
\end{theorem}

Equivalently, \eqref{eq:main} holds for every $m\ge1$ when $n\in\{1,2\}$, and for $m\ge n$ when
$n\ge3$. The case $\mathbb R\times\mathbb T^2$ uses Theorem~\ref{thm-square} beyond the diagonal
range, since $p_{1,2}=10/3>3=2+2/2$.

\begin{remark}\label{rem-intro-main}
For $\mathbb R\times\mathbb T$ we recover the estimate of \cite{BCP}. All other cases covered by
Theorem~\ref{thm-vwave} are new, including the whole diagonal $m=n\ge2$, where Barron's expectation is reached exactly at the
endpoint of the range \eqref{eq:per-goal}. The estimate allows arbitrary correlations between the
Euclidean frequencies and the periodic modes.
\end{remark}

Both exponents in Theorem~\ref{thm-vwave} are optimal. This follows from a concentrated datum and a
low-frequency Gaussian datum, as for the cylinder \cite[discussion of (1.3)]{BCP}; the second
example is also the one in \cite[Remark~6.2]{Barron}.

\begin{proposition}[Necessary exponents]\label{prp-blockoptimal}
Let $m,n\ge1$ and let $2\le p_1,q_1<\infty$. If
\begin{equation}
 \|e^{it\Delta_{X_{m,n}}} f\|_{\ell^{q_1}_\gamma L^{p_1}(X_{m,n})}\le C\|f\|_{L^2(X_{m,n})}
\end{equation}
for every $f\in L^2(X_{m,n})$, then
\begin{equation}
 p_1\le 2+\frac4{m+n},\qquad
 \frac2{q_1}\le m\Big(\frac12-\frac1{p_1}\Big).
\end{equation}
Both inequalities are equalities at $(p_1,q_1)=(p_{m,n},q_{m,n})$.
\end{proposition}

\begin{remark}\label{rem-intro-sharp}
The examples behind Proposition~\ref{prp-blockoptimal} impose no condition of the form $m\ge n$.
The dimension restriction in Theorem~\ref{thm-vwave} comes only from the periodic input, through
\eqref{eq:key}. The remaining cases, below the diagonal, are discussed in
Section~\ref{sec:further}. By Theorem~\ref{thm-equiv} each of them is equivalent to the periodic
estimate at $2+4/(m+n)$, and by Corollary~\ref{cor-threshold} all of them, for a given $n$, follow
from the single exponent $2+4/(n+1)$.
\end{remark}

\subsection{Organization}\label{sec:intro-structure}
The rest of the paper is organized as follows. Section~\ref{sec:overview} explains the four main
ideas informally; a reader who wants only the overall strategy may stop there.
In Section~\ref{sec:transfer} we prove Theorem~\ref{thm-equiv}, in the sharper form of
Theorem~\ref{thm-exact}, assuming the one-dimensional lifting Theorem~\ref{thm-time}, and derive
the monotonicity in the number of Euclidean directions. Section~\ref{sec:line} proves
Theorem~\ref{thm-time} by wave packets in two time charts. Section~\ref{sec:square} treats the
periodic problem on $\mathbb T^1$ and on the square torus. Sections~\ref{sec:heat}
and~\ref{sec:top} prove Theorem~\ref{thm-realform}: Section~\ref{sec:heat} carries out the
induction on the multilinear rank, and Section~\ref{sec:top} proves the full-rank estimate and
closes the induction. In Section~\ref{sec:return} we return to Barron's question and prove
Theorem~\ref{thm-vwave} and Proposition~\ref{prp-blockoptimal}. In Section~\ref{sec:further} we
discuss the cases below the diagonal. Sections~\ref{sec:square}, \ref{sec:heat}
and~\ref{sec:top} can be read independently of Sections~\ref{sec:transfer} and~\ref{sec:line}.

\subsection{Notation}\label{sec:notation}
We write $A\lesssim B$ if $A\le CB$ with a constant $C$ independent of the Fourier supports of the
data; other dependences are indicated by subscripts or specified locally. $A\sim B$ means
$A\lesssim B\lesssim A$. In Section~\ref{sec:overview} only, $A\approx B$ is a heuristic statement
without precise meaning.

We use two normalizations of the circle. On waveguides, $\mathbb T=\mathbb R/(2\pi\mathbb Z)$ as in
\eqref{eq:X}, with Haar probability measure. In the periodic estimates we use the unit-period torus
$\mathbb T_1=\mathbb R/\mathbb Z$, the character $e(s)=\exp(2\pi is)$ and the extension operator
$E_d$ of \eqref{eq:ext}. The block norm $\ell^q_\gamma L^p$ is defined in \eqref{eq:block}, the
free groups $U_{m,n}$ after \eqref{eq:X}, and the optimal constants $\cP_n$ and $\cW_{m,n}$ in
\eqref{eq:Pn} and \eqref{eq:Wmn}.

Several letters have a meaning local to one part of the paper. In Sections~\ref{sec:transfer}
and~\ref{sec:line}, $F=m+n$ and $\tau=(p-2)/4$. The letters $p,q$ in the proofs of the periodic
estimates (Sections~\ref{sec:square}--\ref{sec:top}) are local and independent of the pair in
\eqref{eq:block}. The same applies to $m$, which denotes a mass in Section~\ref{sec:square}, and to
the auxiliary parameter $\tau$ in Sections~\ref{sec:heat}--\ref{sec:top}. In
Sections~\ref{sec:heat} and~\ref{sec:top}, $n=d+1$ counts the space and time variables together.

\section{Overview of the argument}\label{sec:overview}

In this section we explain the main ideas of the proof informally. We ignore finiteness of
supports, convergence, measurability and the precise values of constants, and we freely use the
heuristic notation $X\approx Y$. Nothing in this section is used later in a logical sense; all
arguments are given rigorously in Sections~\ref{sec:transfer}--\ref{sec:top}. The reader may find
it useful to return to the relevant subsection before reading each of those sections.

\subsection{From the waveguide to the torus}\label{sec:ov-transfer}
Let $F=m+n$ be the total dimension and $p=2+4/F$ the endpoint exponent. We think of the waveguide
$X_{m,n}$ as obtained from the torus $X_0=\mathbb T^n$ by adding the Euclidean directions one at a
time, through the intermediate manifolds $X_j=\mathbb R^j\times\mathbb T^n$, $0\le j\le m$.

\subsubsection*{An integrability budget}
For a solution $U_jf$ on $X_j$ with $\|f\|_2=1$ we track two quantities: a gain on short time
intervals and a summability over unit time blocks. Heuristically, we expect
\begin{equation}\label{eq:ov-budget}
 \int_{I\times X_j}|U_jf|^p\lesssim|I|^{(m-j)/F}\quad(|I|\le1),
 \qquad
 \Big(\sum_{\ell\in\mathbb Z}\|U_jf\|^{q_j}_{L^p([\ell,\ell+1)\times X_j)}\Big)^{1/q_j}\lesssim1,
 \qquad q_j=\frac{pF}{j}.
\end{equation}
The two exponents are tied together by the identity
\begin{equation}
 \frac{m-j}{F}+\frac p{q_j}=\frac mF ,
\end{equation}
which is \eqref{eq:budget} below. Thus the total ``budget'' $m/F$ is conserved, and passing from
$X_{j-1}$ to $X_j$ moves exactly $1/F$ of it from the short-time gain to the summation exponent.
At the last stage $j=m$ the short-time gain is exhausted, and
\begin{equation}
 q_m=\frac{pF}{m}=\frac{2(F+2)}{m}=q
\end{equation}
is exactly the summation exponent in \eqref{eq:goal}. This exact balance is why no loss occurs and
why the periodic estimate is needed at the same exponent $p$.

\subsubsection*{Why one Euclidean direction costs exactly $1/F$}
The step from $X_{j-1}$ to $X_j$ is Theorem~\ref{thm-time}, applied with
$\tau=(p-2)/4=1/F$. To see why this value of $\tau$ is the right one, consider the model case of a
product datum $\varphi(x)b$, where $\varphi$ is a unit-scale bump on the line and $b$ is a datum on
$X_{j-1}$. The output factorizes:
\begin{equation}
 \int|V(t)b|^p\,|S(t)\varphi(x)|^p\,dt\,dx\,dy
 =\int\Big(\int|V(t)b|^p\,dy\Big)\,\|S(t)\varphi\|^p_{L^p_x}\,dt .
\end{equation}
By dispersion on the line, $\|S(t)\varphi\|_{L^p}^p\approx\langle t\rangle^{-(p-2)/2}=\langle
t\rangle^{-2\tau}$, while the hypothesis $\int_I\int|V(t)b|^p\lesssim|I|^\tau$ allows the inner
integral to grow only like $|I|^{\tau}$. Summing over the dyadic ranges $|t|\approx2^k$ gives
\begin{equation}
 \sum_{k\ge0}2^{k\tau}\,2^{-2k\tau}<\infty .
\end{equation}
So in the product case a gain of $|I|^\tau$ on short intervals is exactly what one Euclidean
direction can absorb. The content of Theorem~\ref{thm-time} is that the same is true for data that
do not factor; see Section~\ref{sec:ov-lifting}.

\subsubsection*{The initial gain}
At the stage $j=0$ the short-time gain must come from the periodic problem itself. Let $I$ be an
interval of length $T\le1$ and let $\Lambda\approx T^{-1/2}$ be an integer. We split the frequencies
into residue classes, $k=r+\Lambda u$, and write $b_r$ for the piece with residue $r$. On the
coarser lattice $\Lambda\mathbb Z^n$ each piece is again a periodic solution, which after rescaling
evolves for time $\Lambda^2T\approx1$; hence it is controlled by $P(N)$, the periodic constant for
data with at most $N$ modes defined in Theorem~\ref{thm-exact}. The pieces are orthogonal in the
fine spatial variable, so their sum is controlled by the square function in $L^2$ and by
$\Lambda^{n/2}$ times the square function in $L^\infty$. Interpolating, and including the factor
$\Lambda^{-2/p}$ from the time rescaling, we obtain
\begin{equation}
 \|U_0g\|_{L^p(I\times\mathbb T^n)}\lesssim\Lambda^{\,n(\frac12-\frac1p)-\frac2p}P(N)
 =\Lambda^{-\frac{2m}{pF}}P(N)\approx T^{\frac m{pF}}P(N),
\end{equation}
which is the case $j=0$ of \eqref{eq:ov-budget}. The exponent of $\Lambda$ is negative precisely
when $p<2+4/n$. This is the quantitative form of the subcriticality \eqref{eq:subcritical}: below
the critical exponent, a periodic solution gains from being observed on a short interval.

\subsubsection*{The lower bound}
Let $Z(N)$ be the waveguide constant for data with at most $N$ periodic modes, as in
Theorem~\ref{thm-exact}. The reverse inequality $P(N)\lesssim Z(N)$ is elementary. We take a fixed
Gaussian in the
Euclidean variables times an arbitrary periodic datum. On the unit time interval the Gaussian
factor has $L^p$ norm bounded above and below, so the zeroth block already controls the periodic
norm. This is carried out, together with the upper bound, in Section~\ref{sec:transfer}.

\subsection{The lifting theorem}\label{sec:ov-lifting}
Theorem~\ref{thm-time} adds one Euclidean direction. Its hypothesis is a short-interval gain
$\int_{I\times Y}|V(t)b|^p\le|I|^\tau$ for the ``vertical'' evolution $V$, uniform over vectors
$b$ in a Hilbert space $\mathcal H$, and its conclusion is an $L^p$ bound for $V(t)S(t)f(x)$ with
$f\in L^2(\mathbb R;\mathcal H)$.

\subsubsection*{The difficulty}
The model computation in Section~\ref{sec:ov-transfer} handles product data. A general datum
$f=\sum_a\psi_a\otimes b_a$ couples the vertical vector $b_a$ to the position and velocity of each
Euclidean wave packet $\psi_a$. Different packets meet at different times, and $V(t)$ may be large
in different directions of $\mathcal H$ at different times. The triangle inequality over packets
loses, and for $p>2$ there is no orthogonality in $L^p$. We need to exploit the fact that a packet
cannot interact strongly with the output both at short times and at long times.

\subsubsection*{Normalization}
We argue by bootstrapping on the best constant $A$, which is finite a priori after truncation.
Given an almost extremal datum, we choose the shortest interval of time carrying a fixed small
fraction $c$ of the $p$-th power of the output, and rescale it to $[-1,1]$. The normalization
factor $T^{(1-\tau)/p}$ makes the hypothesis on $V$ invariant under this rescaling, and the output
norm is unchanged because $1-\tau+p/4=3/2$. After rescaling, the inner region
$|t|\le1$ carries the fraction $c$ of the output, and the outer region $|t|\ge2$ carries at least
the fraction $1-3c$, since every interval of length two carries at most $c$.

\subsubsection*{Two charts}
In the inner region we use ordinary wave packets at unit scale, concentrated near the lines
$x=z+2tv$. In the outer region we use the pseudoconformal change of variables $s=-1/t$, $X=sx$,
which maps $|t|\ge2$ to $0<|s|\le1/2$ and free solutions to free solutions. In the new chart the
same datum is again a superposition of unit wave packets, with the roles of position and velocity
exchanged: the packet $a=(z,v)$ becomes a packet with position $-2v$ and velocity $z/2$. The
hypothesis on $V$ transforms into a hypothesis of the same kind, because the extra weight
$|t|^{-2\tau}$ is summable over dyadic ranges.

\subsubsection*{Transversality}
The only geometric input is the following fact. Fix a unit cell at time $s$ in the inner chart and
a unit cell at time $s'$ in the outer chart. A packet $(z,v)$ passes through both only if the point
$(z+2sv,\,-2v+s'z)$ lies in a fixed unit square. The linear map $(z,v)\mapsto(z+2sv,-2v+s'z)$ has
determinant $-2(1+ss')$, and $|ss'|\le1/2$, so
\begin{equation}
 \#\{\text{packets through both cells}\}\lesssim1 .
\end{equation}

\subsubsection*{Allocation}
For each packet $a$ we measure how much it interacts with the output in each chart, obtaining two
numbers $D^1_a,D^2_a\ge0$. We give the fraction $D^l_a/(D^1_a+D^2_a)$ of its coefficient to a new
datum $f_l$, so that $\|f_1\|^2+\|f_2\|^2\le\|f\|^2$. The idea of distributing a packet among
several pieces in proportion to its interactions goes back to the wave tables of Tao
\cite{TaoCone}. In chart $l$ the discarded part of packet $a$ has relative size
$D^{3-l}_a/D_a$, which is small unless the packet interacts mostly with the other chart.
Transversality converts this into the bound $O(1)$ for the discarded output, uniformly in the
datum. Hence
\begin{equation}
 \|VSf\|_{L^p(\text{inner})}\le A\|f_1\|+C_p,\qquad
 \|VSf\|_{L^p(\text{outer})}\le A\|f_2\|+C_p .
\end{equation}

\subsubsection*{Self-improvement}
Let $B$ be the output norm of the datum. The two regional norms are at least $c^{1/p}B$ and
$(1-3c)^{1/p}B$. Taking the Euclidean norm of the pair and using $\|f_1\|^2+\|f_2\|^2\le1$, we
obtain
\begin{equation}
 \varkappa B\le A+\sqrt2\,C_p,\qquad \varkappa=\big(c^{2/p}+(1-3c)^{2/p}\big)^{1/2}.
\end{equation}
Since $p>2$, we have $2/p<1$, so the map $x\mapsto x^{2/p}$ has infinite slope at $0$. Indeed
$(1-3c)^{2/p}\ge1-3c$, while $c^{2/p}>3c$ for $0<c<3^{-p/(p-2)}$, so $c^{2/p}+(1-3c)^{2/p}>1$ and
$\varkappa>1$ for $c$ small enough depending on $p$. Taking
the supremum over data gives $\varkappa A\le A+\sqrt2\,C_p$, hence $A\le \sqrt2\,C_p/(\varkappa-1)$. The gain comes
from the fact that the output splits into two pieces of fixed proportions, while the input splits
orthogonally. This is carried out in Section~\ref{sec:line}.

\subsection{The square torus}\label{sec:ov-square}
\subsubsection*{Why counting is not available}
On $\mathbb T^1$ the fourth moment is computed by counting solutions of $k_1+k_2=k_3+k_4$,
$k_1^2+k_2^2=k_3^2+k_4^2$ (Lemma~\ref{lem-circle}). On $\mathbb T^2$ the same count produces rectangles, and the
box example shows that a logarithmic loss at $p=4$ is unavoidable (Proposition~\ref{prp-growth}).
For $2<p<4$ the moment $\int|E_2a|^p$ has no algebraic expansion. We need an argument that works
directly with non-integer powers.

\subsubsection*{A one-step expansion}
In this subsection, as in Section~\ref{sec:square}, the letter $F$ denotes a wave and $m$ denotes
a mass, not a dimension. Write $q=p/2=1+\delta$ with $0<\delta<1$. Let $F=\sum_hF_h$, where $F_h$ are the restrictions of
the wave to the nine residue classes modulo three, and put
\begin{equation}
 S=\sum_h|F_h|^2,\qquad D=\sum_{h\ne h'}F_h\overline{F_{h'}},\qquad |F|^2=S+D .
\end{equation}
For $y\ge0$ and $x>0$ we have the elementary inequality
$y^q-x^q-qx^{q-1}(y-x)\le\delta x^{\delta-1}(y-x)^2$, so pointwise
\begin{equation}
 |F|^{2q}\le S^q+qS^{q-1}D+\delta S^{q-2}|D|^2 .
\end{equation}
Averaging over the spatial translations by $(\mathbb Z/3)^2/3$ leaves $S$ invariant and kills the
linear term, since $D$ has only frequencies that are nonzero modulo three. Hence
\begin{equation}
 \int|F|^{2q}\le\int S^q+\delta\int S^{q-2}|D|^2 .
\end{equation}
Iterating this down the triadic tree of residue classes, with $A_j$ the square function at depth
$j$ and $D_j$ the cross terms at depth $j$, we arrive at
\begin{equation}\label{eq:ov-square}
 \int|E_2a|^{2q}\le m^q+\delta\sum_j\int A_{j+1}^{\delta-1}|D_j|^2,\qquad m=\|a\|_2^2 .
\end{equation}
Everything is thus reduced to a weighted square function estimate for the cross terms.

\subsubsection*{The negative power}
The weight $A_{j+1}^{\delta-1}=S^{q-2}$ is singular where the square function is small, and
multiplication by it destroys the Fourier support of $D_j$, which is what makes the cross terms at
different parents orthogonal. Lemma~\ref{lem-resolvent} repairs this. Each cross term $d_i$ is split
according to its own density $a_i$ at a threshold $s$, into a low part, estimated by orthogonality,
and a high part, estimated by Cauchy--Schwarz against $S$. Since the splitting multipliers depend
only on $a_i$, they preserve the translation invariances that give orthogonality. The weight is then
recovered by the identity
\begin{equation}
 \int_0^\infty\frac{s^{q-2}}{s+S}\,ds=S^{q-2}\int_0^\infty\frac{u^{q-2}}{1+u}\,du .
\end{equation}

\subsubsection*{Lines of parents and row weights}
In one dimension a frequency difference together with its energy determines the parent residue
class \cite{DFGGL}. In the plane it determines the parent only up to a line of residues, so a single
output frequency can see many parents. We assign probability weights $W_i$ to the rows of children
so that the weights on each such line sum to at most one, while the costs telescope along the tree
to at most $m^q$ (Lemma~\ref{lem-probability}). Weighted Cauchy--Schwarz at each frequency then
reduces \eqref{eq:ov-square} to a single row.

\subsubsection*{Mixed moments and absorption}
Inside one row, the weighted cross terms are bounded by the power gap
\begin{equation}
 \Phi(z)=\Big(\sum_iz_i\Big)^q-\sum_iz_i^q
\end{equation}
of the children (Lemma~\ref{lem-gap}). After rescaling, a row is a family of two or three waves with
distinct collinear first residues, so we are led to the mixed moment constant $K_N$, the best
constant in $\int\Phi((|Fa_i|^2)_i)\le K_N\Phi((m_i)_i)$. The scalar estimate becomes
\begin{equation}
 \int|E_2a|^{2q}\le(1+4c_\delta K_N)m^q,\qquad c_\delta=\frac4{5-\delta},
\end{equation}
the factor $4$ counting the four directions in $\mathbb F_3^2$. For the mixed moment we repeat the
expansion with conditional averaging along the line of first residues. The children of the
different inputs then become pairwise independent, and only the direction perpendicular to that
line contributes (Lemma~\ref{lem-fibre}). This gives
\begin{equation}
 K_N\le1+c_\delta K_N .
\end{equation}
Since $c_\delta<1$ and $K_N\le N^q$ is finite a priori, we may absorb and obtain
$K_N\le(5-\delta)/(1-\delta)$, uniformly in $N$. Substituting gives the constant
$1+16/(1-\delta)=1+32/(4-p)$ of Theorem~\ref{thm-square}. This is carried out in
Section~\ref{sec:square}.

\subsection{Heat flow in higher dimensions}\label{sec:ov-heat}
Throughout this subsection $n=d+1$ denotes the number of space-time variables and
$p_*=2n/(n-1)=2+2/d$.

\subsubsection*{The model: Loomis--Whitney by heat flow}
Suppose that $F_1,\ldots,F_n$ are waves on $\mathbb T^n$ such that $|F_i|^2$ does not depend on
the coordinate $x_i$. The Loomis--Whitney inequality \cite{LW} gives
\begin{equation}
 \int\prod_{i=1}^n|F_i|^{p_*/n}\le\prod_{i=1}^n\|F_i\|_2^{2/(n-1)},
 \qquad\frac{p_*}n=\frac2{n-1}.
\end{equation}
This is why $2+2/d$ is the endpoint of the $(d+1)$-linear estimate. Bennett, Carbery and Tao
\cite[Section~3 and Remark~3.3]{BCT} obtained it by a Gaussian monotonicity formula; we sketch its
heat-flow form, compare \cite{CLL} and \cite[Section~2]{BCCT}. Let $f_i=P_t|F_i|^2$ be the Gaussian
heat evolutions and $\Phi=\prod_if_i^{a}$ with $a=1/(n-1)$. In the direction $x_j$, writing
$X_i=\partial_j\log f_i$, the Hessian of $\Phi$, viewed as a function of $(f_1,\ldots,f_n)$ and
applied to the vector $(\partial_jf_i)_i$, divided by $\Phi$, is
\begin{equation}\label{eq:ov-hessian}
 \Big(a\sum_iX_i\Big)^2-a\sum_iX_i^2 .
\end{equation}
Since $X_j=0$, Cauchy--Schwarz over the remaining $n-1$ indices shows that this form is
nonpositive. Hence $\int\Phi$ is nondecreasing in $t$, and its limit at $t=\infty$ is
$\prod_i\|F_i\|_2^{2a}$, which is the right side of the Loomis--Whitney inequality.

\subsubsection*{Waves with approximate normals}
In our setting, within a component, the frequency differences of the $i$-th wave are almost
orthogonal to $e_i$, up to a quadratic correction. Thus $|F_i|^2$ is not exactly independent of
$x_i$, but its derivative in $x_i$ is a divergence of small fields. This error is absorbed into a
modified functional in the heat identity.

\subsubsection*{From linear to multilinear}
A single wave $E_da$ fits this framework with one normal, the time direction. We call a system of
$r$ waves with $r$ approximate coordinate normals admissible of rank $r$, and denote by $M_r$ the
best constant in $\int\prod_{i=1}^r|F_i|^{p/r}\lesssim1$ for unit masses. Thus $M_1=K$ is the
linear constant we want to bound, and $M_n$ is a Loomis--Whitney quantity.

\subsubsection*{Lower rank: where monotonicity fails}
For $r<n$ we run the heat flow with $a=q/r$, where $q=p/2$. Since $p<2r/(r-1)$, we have $(r-1)a<1$,
and \eqref{eq:ov-hessian} is strictly negative in the $r$ known normal directions, up to the
divergence error. In the remaining directions, which span a space $V$, strict negativity can fail
only where all the logarithmic gradients $\partial_v\log f_i$ are comparable: all waves oscillate
together in a direction not yet accounted for. The heat identity therefore bounds $\int\Phi(0)$
by a constant plus the part of the energy on these bad sets.

\subsubsection*{Detection and a new normal}
On the bad sets, a compactness argument shows that at the heat scale $\sqrt t$ some $|U_i|^2$ has a
detectable Fourier component at a frequency $\zeta/\sqrt t$ with $|\zeta_V|$ bounded below. This is a
frequency difference inside the $i$-th wave in a direction transverse to the known normals. Its
cost is again a weighted square function with the singular weight $S^{q-2}$, which we treat as on
the square torus: geometric mass layers replace the row weights, and Lemma~\ref{lem-resolvent} is
used with smooth Fourier projections. A pair of terms of the $i$-th wave realizing the difference
$\zeta$ has, after averaging in the distinguished direction and a rational change of variables, a new
normal transverse to the previous ones. Together with the other waves it forms an admissible system
of rank $r+1$. This yields
\begin{equation}
 M_r\le C+\tau K+C_\tau M_{r+1}\qquad(1\le r<n),
\end{equation}
for every $\tau>0$. The changes of variables produce new rational quadratic forms, which is why
Theorem~\ref{thm-realform} is formulated uniformly in $D$.

\subsubsection*{Full rank and the gain $\varepsilon_d$}
At full rank all normals are known, and Loomis--Whitney applies at $p_*$ up to small errors. To go
slightly beyond $p_*$ we first shrink the frequency diameters of all components by averaging along
each coordinate, at the cost of a factor $h^{-\sigma}$, and then apply the heat flow to single
components, where the divergence error has size $h$. Choosing $h$ small and then $p-p_*$ small
gives
\begin{equation}
 M_n\le C_\tau+\tau K\qquad(p_*\le p\le p_*+c_\tau).
\end{equation}

\subsubsection*{Closing the induction}
Substituting the inequalities into one another gives the chain
\begin{equation}
 K=M_1\ \longrightarrow\ M_2\ \longrightarrow\ \cdots\ \longrightarrow\ M_n,
 \qquad
 K\le C_d+\tfrac12K,
\end{equation}
where at each step $\tau$ is chosen so small that the accumulated coefficient of $K$ stays below
$1/2$. Since $K$ is finite for each fixed number of frequencies, we may absorb, and the bound is
uniform. The detection step is the only non-quantitative ingredient, and it is the reason why
$\varepsilon_d$ is not effective (Remark~\ref{rem-eps}). The rank induction is carried out in
Section~\ref{sec:heat}, and the full-rank estimate and the closure in Section~\ref{sec:top}.

\section{From waveguide endpoints to periodic restriction}\label{sec:transfer}

In this section we prove Theorem~\ref{thm-equiv}. This is the step that turns the critical
waveguide problem \eqref{eq:goal} into the subcritical periodic problem \eqref{eq:per-goal}, and
everything after this section concerns either the one-dimensional lifting Theorem~\ref{thm-time}
(Section~\ref{sec:line}) or the periodic constant $\cP_n(p)$ (Sections~\ref{sec:square}
to~\ref{sec:top}). The main idea is to add the Euclidean directions one at a time. Each added
direction converts a fixed amount of short-time integrability into summability over unit time
blocks, and Theorem~\ref{thm-time} says that this conversion costs only a constant. The heuristic
behind this bookkeeping is explained in Section~\ref{sec:overview}; here we give the precise
statements and proofs.

\subsection{Comparison for each support size}
It is convenient to prove a slightly sharper statement, in which the number of periodic modes of the
data is fixed but their locations are arbitrary. This formulation keeps track of any dependence of
the best constants on the support size, and in particular it can be used before a uniform bound is
known.

\begin{theorem}[Transfer at the same exponent]\label{thm-exact}
Let $m,n\ge1$ be integers, $F=m+n$ and
\begin{equation}
 p=2+4/F,\qquad q=2(F+2)/m.
\end{equation}
For fixed $n$ abbreviate $X_j=X_{j,n}$ and $U_j=U_{j,n}$, with $X_0=\mathbb T^n$. For a positive
integer $N$, define
\begin{equation}
 \begin{aligned}
 P(N)&=\sup_{\|g\|_{L^2(X_0)}=1}
          \|U_0(t)g\|_{L^p([0,1]\times X_0)},\\
 Z(N)&=\sup_{\|f\|_{L^2(X_m)}=1}
 \left(\sum_{\ell\in\mathbb Z}
 \|U_m(t) f\|_{L^p([\ell,\ell+1)\times X_m)}^q\right)^{1/q}.
 \end{aligned}
\end{equation}
In both suprema the data have at most $N$ periodic modes, that is,
$\#\{k\in\mathbb Z^n:\widehat f(\cdot,k)\neq0\}\le N$, where $\widehat f(\cdot,k)$ denotes the $k$-th
Fourier coefficient in the periodic variables, an element of $L^2(\mathbb R^m)$ (for $X_0$ it is a
number). There is no restriction on the real frequencies. For every positive
integer $N$,
\begin{equation}
 P(N)\lesssim_{m,n} Z(N)\lesssim_{m,n} P(N).
\end{equation}
The comparison extends to unrestricted operator norms, allowing infinity. In the notation of
\eqref{eq:Pn} and \eqref{eq:Wmn}, $\sup_N P(N)=\cP_n(p)$ and $\sup_N Z(N)=\cW_{m,n}$, so
Theorem~\ref{thm-equiv} follows.
\end{theorem}

\begin{remark}\label{rem-tr-support}
The proof below never uses the arithmetic structure of the periodic support, only its cardinality.
In particular the comparison holds for each $N$ separately, which gives the finite-support form of
Corollary~\ref{cor-threshold}: a bound for the periodic problem with at most $N$ modes
gives a bound for the waveguide problem with at most $N$ periodic modes, and conversely.
\end{remark}

\subsection{How much local integrability does one direction cost?}
To motivate the next theorem, consider a solution of the free Schr\"odinger equation on the line
with $L^2$ norm one and data at spatial scale $T^{1/2}$, observed on a time interval of length $T$.
By dispersion it is spread over a
spatial interval of length about $T^{1/2}$, so heuristically $|S(t)f|\approx T^{-1/4}$ there and
\begin{equation}
 \int|S(t)f(x)|^p\,dx\approx T^{1/2-p/4}.
\end{equation}
If the remaining variables contribute an integral of size $T^{\tau}$ on such an interval, the
product is scale invariant exactly when $\tau=p/4-1/2=(p-2)/4$. The next theorem says that this
heuristic is correct for general data that need not factor: an interval condition with exponent
$\tau=(p-2)/4$ in the remaining variables is enough to absorb one Euclidean direction without loss.
Its proof occupies Section~\ref{sec:line}.

\begin{theorem}[One Euclidean direction]\label{thm-time}
Let $2<p\le4$, $\tau=(p-2)/4$, and let $\mathcal H$ be a finite-dimensional Hilbert space. Let
$V(t)$ be linear from $\mathcal H$ to measurable functions on a $\sigma$-finite measure space $Y$
with jointly measurable basis images, vanishing outside a bounded time interval. Assume that for
every bounded interval $I$ and every $b\in\mathcal H$
\begin{equation}
 \int_{I\times Y}|V(t)b|^p\,dt\,dy
 \le K^p |I|^\tau\|b\|^p.
\end{equation}
Write $S(t)=\exp(it\partial_x^2)$ on the real line, with Fourier transform phase $-ix\xi$ and
inverse measure $d\xi/(2\pi)$. Then
\begin{equation}
 \| V(t) S(t) f(x)\|_{L^p(dt\,dx\,dy)}
 \le C_p K \|f\|_{L^2(\mathbb R;\mathcal H)}.
\end{equation}
The constant is uniform in all auxiliary choices.
\end{theorem}

\begin{remark}\label{rem-tr-time}
The hypothesis of Theorem~\ref{thm-time} only concerns intervals, and the conclusion is an estimate
on all of $\mathbb R\times\mathbb R\times Y$. The operator $V(t)$ is allowed to depend on time in an
arbitrary way; in the applications below it will be a periodic or waveguide evolution multiplied by
a time weight $w(t)^{1/p}$. This flexibility is what allows us to treat short time intervals and the
summation over unit blocks by the same theorem.
\end{remark}

\subsection{Recovering the global sum}
In the setting of Theorem~\ref{thm-exact} one has
\begin{equation}\label{eq:budget}
 \tau=\frac{p-2}{4}=\frac1F,\qquad
 \frac{m-j}{F}+\frac{p}{q_j}=\frac mF,\qquad
 q_j=\frac{pF}{j}\quad(0\le j\le m),
\end{equation}
where $q_0=\infty$. The first term in the middle identity is the gain, in the $p$-th power, on a
short time interval after $j$ Euclidean directions have been added; the second is the reciprocal
summation exponent for the $p$-th powers over unit blocks. Each application of
Theorem~\ref{thm-time} moves exactly $1/F$ from the first term to the second. At $j=m$ the short-time
gain is exhausted and $q_m=pF/m=q$ is exactly the summation exponent in \eqref{eq:goal}. The initial
gain at $j=0$ does not come from dispersion at all: it comes from an arithmetic decomposition of the
periodic frequencies, which we carry out in Lemma~\ref{lem-tr-stagezero} below.

\subsection{Proof of Theorem~\ref{thm-exact}}
We first dispose of the lower bound, which is elementary.

\par\medskip\noindent\textbf{The lower bound.}\quad
Let $G$ be a fixed Gaussian on $\mathbb R^m$ with $\|G\|_{L^2}=1$, and let $g\in L^2(\mathbb T^n)$
have at most $N$ modes and norm one. The datum $f=G\otimes g$ has norm one and at most $N$ periodic
modes, and $|U_m(t)f(x,y)|=|e^{it\Delta_{\mathbb R^m}}G(x)|\,|U_0(t)g(y)|$. By the explicit formula
for the evolution of a Gaussian, the norm $\|e^{it\Delta_{\mathbb R^m}}G\|_{L^p(\mathbb R^m)}$ is
bounded below by a positive constant $c_{m,n}$ for $t\in[0,1]$. Keeping only the block $\ell=0$, we
obtain
\begin{equation}
 Z(N)\ge\|U_m f\|_{L^p([0,1)\times X_m)}\ge c_{m,n}\|U_0 g\|_{L^p([0,1)\times X_0)} ,
\end{equation}
and taking the supremum over $g$ gives $P(N)\lesssim Z(N)$.

\par\medskip\noindent\textbf{Strategy for the upper bound.}\quad
We add the Euclidean directions one at a time. For $0\le j\le m$ let $C_j$ be the supremum, over
data $f\in L^2(X_j)$ of norm one with at most $N$ periodic modes, of the maximum of the two
quantities
\begin{equation}\label{eq:tr-Cj}
 \left\|\left(\|U_j f\|_{L^p([\ell,\ell+1)\times X_j)}\right)_{\ell\in\mathbb Z}\right\|_{\ell^{q_j}},
 \qquad
 \sup_{0<|I|\le1}|I|^{-(m-j)/(pF)}\|U_j f\|_{L^p(I\times X_j)},
\end{equation}
where $q_j=pF/j$ (with $q_0=\infty$) and $I$ ranges over intervals of length at most one. The first
quantity is the block norm we are after; the second records the short-time gain which is still
available, in accordance with \eqref{eq:budget}. At $j=m$ the first quantity is exactly the one in
the definition of $Z(N)$, so $Z(N)\le C_m$. The upper bound therefore follows from the two lemmas
below, which give $C_0\lesssim P(N)$ and $C_j\lesssim C_{j-1}$ for $1\le j\le m$.

\begin{lemma}[The initial short-time gain]\label{lem-tr-stagezero}
With the notation above, $C_0\lesssim_{m,n}P(N)<\infty$.
\end{lemma}

To motivate the proof, recall that on $\mathbb T^n$ there is no dispersion over long times, but on a
time interval of length $T\le1$ a periodic solution behaves like a solution on the larger torus of
side $\Lambda\approx T^{-1/2}$ observed for a time of order one. We realize this heuristic by
splitting the frequencies into residue classes modulo $\Lambda$: each class is a rescaled periodic
solution, and the different classes are orthogonal with respect to the fine spatial translations
$2\pi h/\Lambda$.

\begin{proof}
Finiteness of $P(N)$ follows from Cauchy--Schwarz: a datum with at most $N$ modes satisfies
$|U_0(t)f|\le\sqrt N\|f\|_2$ pointwise. Since time translations act unitarily and preserve the
number of modes, $\|U_0f\|_{L^p([\ell,\ell+1)\times X_0)}\le P(N)$ for every $\ell$, which bounds the
first quantity in \eqref{eq:tr-Cj} at $j=0$.

It remains to bound the short-time quantity. Let $I$ be an interval of length $T\le1$ and put
$\Lambda=\lfloor T^{-1/2}\rfloor\ge1$, so that $\Lambda\ge T^{-1/2}/2$ and $\Lambda^2T\le1$. Write
each frequency as
\begin{equation}
 k=r+\Lambda u,\qquad r\in\{0,\ldots,\Lambda-1\}^n,\quad u\in\mathbb Z^n,
\end{equation}
and let $b_r\in L^2(\mathbb T^n)$ be the function whose Fourier coefficient at $u$ is
$\widehat f(r+\Lambda u)$. Then each $b_r$ has at most $N$ modes and, by Parseval,
\begin{equation}\label{eq:tr-br}
 \sum_r\|b_r\|_2^2=\|f\|_2^2=1 .
\end{equation}
We write the angular spatial variable as $y=(z+2\pi h)/\Lambda$, where $z$ is uniformly distributed in
$[0,2\pi)^n$ and $h$ is independently uniformly distributed in $(\mathbb Z/\Lambda\mathbb Z)^n$, with representatives in
$\{0,\ldots,\Lambda-1\}^n$; the
resulting $y$ is uniformly distributed on $\mathbb T^n$. Expanding $|r+\Lambda u|^2=|r|^2+2\Lambda
r\cdot u+\Lambda^2|u|^2$, we find
\begin{equation}\label{eq:tr-split}
 U_0(t)f(y)=\sum_r e^{ir\cdot(z+2\pi h)/\Lambda -it|r|^2}
   \big(U_0(\Lambda^2t)b_r\big)(z-2\Lambda tr).
\end{equation}
Fix $t$ and $z$, and write $Q=Q(t,z)$ for the square function
$\big(\sum_r|(U_0(\Lambda^2t)b_r)(z-2\Lambda tr)|^2\big)^{1/2}$. The characters $h\mapsto e^{2\pi
i r\cdot h/\Lambda}$ are orthogonal for distinct residues $r$, so the mean square of
\eqref{eq:tr-split} over $h$ equals $Q^2$. On the other hand, by Cauchy--Schwarz over the
$\Lambda^n$ residues, the maximum over $h$ is at most $\Lambda^{n/2}Q$. Interpolating between these
two facts,
\begin{equation}
 \Big(\mathbb E_h|U_0(t)f(y)|^p\Big)^{1/p}\le\Lambda^{n(1/2-1/p)}Q(t,z).
\end{equation}
We now take the $L^p$ norm in $(t,z)\in I\times[0,2\pi)^n$ and use Minkowski's inequality, which is
available since $p\ge2$, to move the $L^p$ norm inside the square function. Translation in $z$
preserves the normalized measure, and the change of time variable $s=\Lambda^2t$ maps $I$ onto an
interval of length $\Lambda^2T\le1$. Hence, by the definition of $P(N)$ and a time translation,
\begin{equation}
 \big\|(U_0(\Lambda^2t)b_r)(z-2\Lambda tr)\big\|_{L^p(I\times[0,2\pi)^n)}
 \le\Lambda^{-2/p}P(N)\|b_r\|_2 .
\end{equation}
Combining these bounds with \eqref{eq:tr-br}, we arrive at
\begin{equation}\label{eq:tr-stage0}
 \|U_0f\|_{L^p(I\times X_0)}\le\Lambda^{n(1/2-1/p)-2/p}P(N)
 \Big(\sum_r\|b_r\|_2^2\Big)^{1/2}=\Lambda^{n(1/2-1/p)-2/p}P(N).
\end{equation}
Since $p=2+4/F$ we have $1/2-1/p=2/(pF)$, and therefore
\begin{equation}\label{eq:tr-exponent}
 n\Big(\frac12-\frac1p\Big)-\frac2p=\frac{2n-2F}{pF}=-\frac{2m}{pF}.
\end{equation}
As $\Lambda\ge T^{-1/2}/2$, the right side of \eqref{eq:tr-stage0} is at most
$2^{2m/(pF)}T^{m/(pF)}P(N)$. This is the short-time bound at $j=0$.
\end{proof}

\begin{remark}\label{rem-tr-stagezero}
The exponent identity \eqref{eq:tr-exponent} is the only place where the specific value
$p=2+4/(m+n)$ enters the stage-zero estimate. It says that the arithmetic gain $\Lambda^{-2m/(pF)}$
is precisely the gain which the $m$ Euclidean directions will later convert into summability over
unit blocks.
\end{remark}

\begin{lemma}[Adding one Euclidean direction]\label{lem-tr-step}
For $1\le j\le m$ one has $C_j\lesssim_{m,n}C_{j-1}$.
\end{lemma}

\begin{proof}
Throughout the proof we fix a finite periodic support of cardinality at most $N$ and a nonzero
finite-dimensional subspace $\mathcal H$ of the functions in $L^2(X_{j-1})$ with this periodic
support. Given a nonnegative weight $w(t)$ with bounded support, we apply Theorem~\ref{thm-time}
with $Y=X_{j-1}$ and
\begin{equation}
 V(t)b=w(t)^{1/p}U_{j-1}(t)b,\qquad b\in\mathcal H .
\end{equation}
The basis images are jointly measurable, since $t\mapsto U_{j-1}(t)b$ is strongly continuous into the
separable space $L^2(X_{j-1})$ and we may choose spacetime representatives, which agree with
$U_{j-1}(t)b$ for almost every $t$; since only space-time integrals enter Theorem~\ref{thm-time}, the
choice of representative is immaterial. The added real flow
$S(t)$ of Theorem~\ref{thm-time} acts in the new Euclidean variable, and the composition $V(t)S(t)f$
is exactly $w(t)^{1/p}U_j(t)f$, because $U_j$ is given by the product Fourier multiplier. Note also
that $2<p\le4$, since $F\ge2$, and that $\tau=1/F$ by \eqref{eq:budget}. It remains to choose $w$ and
to verify the hypothesis of Theorem~\ref{thm-time}.

\par\medskip\noindent\textbf{Step 1: short intervals.}\quad
Let $J$ be an output interval of length $T\le1$ and take $w=\ind_J$. For a testing interval $I$ of
length $t_*>0$ and a unit vector $b\in\mathcal H$, the short-time bound at stage $j-1$ gives
\begin{equation}
 \int_{I\times Y}|V(t)b|^p\,dt\,dy=\|U_{j-1}b\|_{L^p((I\cap J)\times X_{j-1})}^p
 \le C_{j-1}^p\min(t_*,T)^{(m-j+1)/F}
 \le C_{j-1}^p T^{(m-j)/F}t_*^{1/F}.
\end{equation}
Thus the hypothesis of Theorem~\ref{thm-time} holds with $K=C_{j-1}T^{(m-j)/(pF)}$, and the conclusion
reads
\begin{equation}
 \|U_jf\|_{L^p(J\times X_j)}\le C_pC_{j-1}T^{(m-j)/(pF)}\|f\|_{L^2(\mathbb R;\mathcal H)} .
\end{equation}
This is the short-time bound at stage $j$.

\par\medskip\noindent\textbf{Step 2: duality in the block variable.}\quad
For the block norm we test against weights. Let $(\lambda_\ell)_{\ell\in\mathbb Z}$ be nonnegative and
finitely supported with
\begin{equation}\label{eq:tr-weights}
 \sum_\ell \lambda_\ell^{F/(F-j)}=1 ,
\end{equation}
and let $w$ be the step function equal to $\lambda_\ell$ on $[\ell,\ell+1)$. Every weight is at most
one. Fix a unit vector $b$ and a testing interval $I$ of length $t_*$, and write
$a_\ell=\|U_{j-1}b\|_{L^p([\ell,\ell+1)\times X_{j-1})}^p$.

If $t_*\le1$, then $I$ meets at most two blocks in sets of positive length, and the short-time bound
at stage $j-1$ gives $\int_{I\times Y}|V(t)b|^p\le2C_{j-1}^pt_*^{(m-j+1)/F}\le2C_{j-1}^pt_*^{1/F}$.

If $t_*>1$, then $I$ meets at most $3t_*$ blocks. We apply H\"older's inequality to the product
$\lambda_\ell\cdot a_\ell\cdot1$ over these blocks, with the reciprocal exponents
\begin{equation}
 \frac{F-j}F,\qquad\frac{j-1}F,\qquad\frac1F ,
\end{equation}
which sum to one; when $j=1$ the middle exponent is zero and the corresponding factor is a supremum.
The first factor is at most one by \eqref{eq:tr-weights}. The second is
$\big(\sum_\ell a_\ell^{F/(j-1)}\big)^{(j-1)/F}$, which is the $p$-th power of the block norm with
exponent $q_{j-1}=pF/(j-1)$, and hence at most $C_{j-1}^p$. The third is at most $(3t_*)^{1/F}$. We
conclude that
\begin{equation}
 \int_{I\times Y}|V(t)b|^p\,dt\,dy\le C_{j-1}^p(3t_*)^{1/F}.
\end{equation}

In both cases the hypothesis of Theorem~\ref{thm-time} holds with $K\lesssim C_{j-1}$, and $V$
vanishes outside a bounded time interval because the weights are finitely supported. The theorem
gives
\begin{equation}
 \sum_\ell\lambda_\ell\|U_jf\|_{L^p([\ell,\ell+1)\times X_j)}^p\lesssim C_{j-1}^p
 \|f\|_{L^2(\mathbb R;\mathcal H)}^p .
\end{equation}
Taking the supremum over all weights satisfying \eqref{eq:tr-weights} and using the duality between
$\ell^{F/(F-j)}$ and $\ell^{F/j}$, with $F/j=q_j/p$, we obtain the block bound at stage $j$ for data
in $L^2(\mathbb R;\mathcal H)$.

\par\medskip\noindent\textbf{Step 3: removing the finite-dimensional restriction.}\quad
Finite sums of tensors $\sum_i\varphi_i\otimes b_i$, with $\varphi_i\in L^2(\mathbb R)$ and $b_i$ in
some finite-dimensional $\mathcal H$ as above, are dense in the data on $X_j$ with the fixed periodic
support, and the constants in Steps~1 and~2 do not depend on $\mathcal H$. For general data in this
class we approximate by such sums. By unitarity the evolutions converge in $L^2$ on every bounded time
slab, so by exhaustion a single subsequence converges almost everywhere. Fatou's lemma, applied in
each interval and then in the sum over blocks, followed by the supremum over intervals, proves
$C_j\lesssim C_{j-1}$.
\end{proof}

\par\medskip\noindent\textbf{Conclusion of the proof of Theorem~\ref{thm-exact}.}\quad
Lemmas~\ref{lem-tr-stagezero} and~\ref{lem-tr-step} give $Z(N)\le C_m\lesssim C_0\lesssim P(N)$,
which together with the lower bound proves the comparison for each $N$. For the unrestricted
operator norms, we truncate arbitrary data in the periodic variables, use the same convergence and
Fatou argument as in Step~3, and take the supremum over $N$. \qed

Keeping track of the constants, let $C_p$ be the constant of Theorem~\ref{thm-time}. Since
$pF=2(F+2)$, the proof of Lemma~\ref{lem-tr-stagezero} gives $C_0\le2^{m/(F+2)}P(N)$. In Step~2 of
Lemma~\ref{lem-tr-step} one may take $K^p=\max(2,3^{1/F})C_{j-1}^p=2C_{j-1}^p$, so that
$C_j\le2^{1/p}C_pC_{j-1}$. For the lower bound we may take $G(x)=(2/\pi)^{m/4}e^{-|x|^2}$, for which
$\|e^{it\Delta_{\mathbb R^m}}G\|_{L^p(\mathbb R^m)}=(2/\pi)^{m/4}(\pi/p)^{m/(2p)}(1+16t^2)^{-m/(2(F+2))}$.
Hence
\begin{equation*}
 c_{m,n}P(N)\le Z(N)\le2^{m/p+m/(F+2)}C_p^mP(N),\qquad
 c_{m,n}=\Big(\frac2\pi\Big)^{m/4}\Big(\frac\pi p\Big)^{m/(2p)}17^{-m/(2(F+2))},
\end{equation*}
and the same constants pass to the unrestricted norms.

\subsection{The dimension threshold}
The comparison has a useful monotonicity consequence. Once the periodic dimension is fixed, an
estimate with fewer Euclidean directions controls the entire range above it, even at a finite
support size. The reason is simply that adding Euclidean directions lowers the exponent $p=2+4/(m+n)$
required of the periodic problem, and lower exponents follow from higher ones by H\"older's
inequality on the probability space.

\begin{corollary}[The periodic exponent and the number of Euclidean directions]\label{cor-threshold}
In Theorem~\ref{thm-exact} denote $Z(N)$ by $Z_{m,n}(N)$ to display the dimensions.
Denote by $P_n(s,N)$ its periodic constant with the exponent replaced by $s$, so that
$\sup_NP_n(s,N)=\cP_n(s)$. If $s>2$ and $m+n\ge
4/(s-2)$, then
\begin{equation}
 Z_{m,n}(N)\lesssim_{m,n}
 P_n(s,N)^\theta,\qquad
 \theta=\frac{s}{s-2}\frac{2}{m+n+2}.
\end{equation}
In particular for integers $m\ge m_0\ge1$ one has
\begin{equation}
 Z_{m,n}(N)\lesssim_{m,m_0,n}
 Z_{m_0,n}(N)^{(m_0+n+2)/(m+n+2)} .
\end{equation}
For fixed $n$, the global endpoints for all integers $m\ge1$ therefore hold if and only if the
periodic constant is uniformly bounded in $N$ at $s=2+4/(n+1)$.
\end{corollary}

\begin{proof}
Let $p=2+4/(m+n)$ as in Theorem~\ref{thm-exact}, so that $P(N)=P_n(p,N)$ there. The condition on the dimensions gives $p\le s$,
and $1/p=(1-\theta)/2+\theta/s$ with $0<\theta\le1$.

\par\medskip\noindent\textbf{Step 1: the two inequalities.}\quad
For a unit periodic input the spacetime $L^2$ norm on $[0,1]\times\mathbb T^n$ equals one by
unitarity. H\"older's interpolation inequality between $L^2$ and $L^s$ for that input therefore gives
$P_n(p,N)\le P_n(s,N)^\theta$, and the upper comparison in Theorem~\ref{thm-exact} gives the first
inequality. For the second inequality we put $s=2+4/(m_0+n)$, so that $m+n\ge m_0+n=4/(s-2)$, and use
the lower comparison in Theorem~\ref{thm-exact} for $m_0$, namely $P_n(s,N)\lesssim Z_{m_0,n}(N)$.

\par\medskip\noindent\textbf{Step 2: necessity in the last assertion.}\quad
If the global endpoint holds for $m=1$, then restricting it to finite periodic supports and using the
lower comparison in Theorem~\ref{thm-exact} shows that $P_n(2+4/(n+1),N)$ is bounded uniformly in
$N$.

\par\medskip\noindent\textbf{Step 3: sufficiency in the last assertion.}\quad
Let $s=2+4/(n+1)$ and suppose $P_n(s,N)\le B$ for every $N$. For every $m\ge1$ we have
$m+n\ge n+1=4/(s-2)$, so the first inequality gives $Z_{m,n}(N)\lesssim_{m,n}B^\theta$ for every $N$,
and $\sup_NZ_{m,n}(N)=\cW_{m,n}$ by Theorem~\ref{thm-exact}.
\end{proof}

The threshold $m\ge n$ is the special case $s=2+2/n$ of the corollary. Then the condition
$m+n\ge4/(s-2)=2n$ is exactly $m\ge n$, in accordance with \eqref{eq:key}, and
$\theta=2(n+1)/(m+n+2)$ equals one exactly when $m=n$. Thus $\cP_n(2+2/n)<\infty$ implies
$\cW_{m,n}<\infty$ for every $m\ge n$.

\section{A lossless one-dimensional lifting theorem}\label{sec:line}

In this section we prove Theorem~\ref{thm-time}, the engine of the transfer in
Section~\ref{sec:transfer}: it adds one Euclidean direction to a time-dependent operator $V(t)$ at
the cost of a constant depending only on $p$. The proof is a bootstrap argument for the best
constant. We fix the time scale by the shortest interval carrying a prescribed small fraction of
the output, describe the solution near this interval by ordinary Schr\"odinger wave packets and far
from it by the same packets after a pseudoconformal inversion of time, and then split the data
into two pieces adapted to the two regions, with squared costs summing to at most the original
mass. Since a fixed proportion of the output lives in each region, this forces the best constant to
be bounded.

The idea of distributing a packet among several pieces in proportion to its interactions comes from
the wave tables of Tao \cite{TaoCone}. See also Candy's construction for general phases
\cite[Definition~9.1 and Sections~9--10]{Candy} and Yang's construction for paraboloids
\cite[Section~2.3, Definition~2.5]{Yang}. Here the two weights are computed from a single input in
two time coordinates, and the intersection estimate for one cell in each coordinate system
(Lemma~\ref{lem-line-transversal}) replaces the interaction with a second wave. We give the
argument in full and use no bilinear restriction theorem.

\subsection{A model case and the strategy}\label{sec:line-model}
To see why the exponent $\tau=(p-2)/4$ is the right one, consider first product data
$f=\varphi\otimes b$ with $\varphi$ a wave packet of unit width and unit mass, and $\|b\|=1$. The
output is then
\begin{equation}
 \int\|S(t)\varphi\|_{L^p(\mathbb R)}^p\,d\mu(t),\qquad
 d\mu(t)=\Big(\int_Y|V(t)b|^p\,dy\Big)\,dt ,
\end{equation}
and the hypothesis of Theorem~\ref{thm-time} says that $\mu(I)\le K^p|I|^\tau$ for every interval
$I$. Heuristically, $S(t)\varphi$ is spread over an interval of length about $\max(1,|t|)$ with
amplitude about $\max(1,|t|)^{-1/2}$, so $\|S(t)\varphi\|_p^p\approx\min(1,|t|^{1-p/2})$. Decomposing
into dyadic shells $|t|\approx2^k$, we get the bound
\begin{equation}
 K^p\sum_{k\ge0}2^{k(1-p/2)}2^{k\tau}=K^p\sum_{k\ge0}2^{-k(p-2)/4}\lesssim_pK^p ,
\end{equation}
which is summable precisely because $\tau<(p-2)/2$, and is scale invariant precisely because
$\tau=(p-2)/4$. A packet of width $\sigma$ is handled by rescaling.

For general data the difficulty is that the output is a superposition of packets at all positions
and frequencies, the time measures attached to different directions $b$ are correlated, and the
triangle inequality over packets loses a logarithm or worse. We avoid this by a bootstrap. Let $A$
be the best constant in Theorem~\ref{thm-time} with $K=1$. For a datum of norm one with output norm
$B$ close to $A$ we shall show:
\begin{enumerate}
\item after rescaling, a fixed fraction $c$ of the output $p$-th power lies in $|t|\le1$ and a
fraction at least $1-3c$ lies in $|t|\ge2$ (Lemma~\ref{lem-line-normalize});
\item the datum splits as $f_1$ and $f_2$ with $\|f_1\|^2+\|f_2\|^2\le1$, where $f_1$ reproduces the
output on $|t|\le1$ and $f_2$ reproduces it on $|t|\ge2$, up to errors bounded by a constant $C_p$
(Proposition~\ref{prp-line-allocation}).
\end{enumerate}
Since $c^{2/p}+(1-3c)^{2/p}>1$ for small $c$ (because $2/p<1$), the square sum of the two regional
norms exceeds $B^2$ by a fixed factor, while by (2) and Minkowski's inequality in $\ell^2$ it is at
most $(A+\sqrt2C_p)^2$. This gives $\varkappa A\le A+\sqrt2C_p$ with $\varkappa>1$, hence
$A\le\sqrt2C_p/(\varkappa-1)$.

\subsection{Reductions}
Throughout the rest of this section we normalize $K=1$; the case $K=0$
is immediate. We first assume that $Y$ has finite measure and that all basis images $V(t)e_i$ are
bounded; this assumption is removed at the end of the proof. Let $A$ denote the best constant in the
conclusion of Theorem~\ref{thm-time}.

\begin{lemma}[A priori finiteness]\label{lem-line-apriori}
Under the above assumptions $A<\infty$, possibly with a bound depending on the auxiliary data.
\end{lemma}

\begin{proof}
Let $(e_i)$ be an orthonormal basis of $\mathcal H$ and write $f=\sum_if_ie_i$. Since $Y$ has finite measure and
the basis images are bounded and vanish outside a bounded time interval $I_0$, we have
$\sup_t\|V(t)e_i\|_{L^p(Y)}<\infty$, and
\begin{equation}
 \|V(t)S(t)f\|_{L^p}\le\sum_i\sup_t\|V(t)e_i\|_{L^p(Y)}\,\|S(t)f_i\|_{L^p(I_0\times\mathbb R)} .
\end{equation}
It therefore suffices to show that $\|S(t)\varphi\|_{L^p(I_0\times\mathbb R)}\lesssim_{I_0}\|\varphi\|_2$
for $2\le p\le4$. By interpolation with the trivial $L^2$ bound $|I_0|^{1/2}\|\varphi\|_2$, it suffices
to prove the sixth moment bound $\|S(t)\varphi\|_{L^6(\mathbb R\times\mathbb R)}\lesssim\|\varphi\|_2$.

For smooth rapidly decreasing $\varphi$, the space-time Fourier transform of $(S(t)\varphi)^3$ is, up
to constants, the pushforward of $\widehat\varphi(\xi_1)\widehat\varphi(\xi_2)\widehat\varphi(\xi_3)$
under the map $(\xi_1,\xi_2,\xi_3)\mapsto(\xi_1+\xi_2+\xi_3,-(\xi_1^2+\xi_2^2+\xi_3^2))$. We use an
orthogonal rotation of $\mathbb R^3$ whose first coordinate is $(\xi_1+\xi_2+\xi_3)/\sqrt3$, followed
by polar coordinates $(\varrho,\theta)$ in the remaining two coordinates. Since
$\xi_1^2+\xi_2^2+\xi_3^2$ is the first coordinate squared plus $\varrho^2$, and
$\varrho\,d\varrho=\frac12d(\varrho^2)$, the Jacobian of the change to the sum, the sum of squares and
the angle $\theta$ is constant. Thus the pushforward at a point is a constant times an integral over
$\theta\in[0,2\pi)$. Cauchy--Schwarz in $\theta$ and Plancherel give
$\|(S(t)\varphi)^3\|_{L^2}^2\lesssim\|\varphi\|_2^6$, and the bound extends by density. For
$f\in L^2(\mathbb R;\mathcal H)$ each $S(t)f_i(x)$ is thus defined as an element of $L^6_{t,x}$, and
$V(t)S(t)f=\sum_iS(t)f_i\,V(t)e_i$ is a well-defined measurable function, independent of the choice of
basis by linearity.
\end{proof}

We may suppose $A>0$. Fix once and for all $0<c<1/4$ so small that
\begin{equation}\label{eq:line-c}
 c^{2/p}+(1-3c)^{2/p}>1 ;
\end{equation}
this is possible since $2/p<1$. Write $\varkappa=\big(c^{2/p}+(1-3c)^{2/p}\big)^{1/2}>1$.

\begin{lemma}[Normalization of the time scale]\label{lem-line-normalize}
Let $f\in L^2(\mathbb R;\mathcal H)$ have norm one and nonzero output. After a translation and a
parabolic rescaling, which preserve $\|f\|_2$, the output norm, the interval hypothesis and the best
constant $A$, the following holds: the region $|t|\le1$ carries the fraction $c$ of the output $p$-th
power, and the region $|t|\ge2$ carries at least the fraction $1-3c$.
\end{lemma}

\begin{proof}
Integrating out the spatial variables, we normalize the output $p$-th power of $f$ to a probability
measure on the time axis. It has a compactly supported density, the mass of an interval depends
continuously on its endpoints, and sufficiently short intervals have uniformly small mass. Let $M(L)$
be the largest mass of an interval of length $L$; the maximum is attained because the support is
compact, and $M$ is continuous and nondecreasing with $M(0)=0$. Hence $L^*=\min\{L:M(L)\ge c\}$ is
positive, $M(L^*)=c$, and every interval of length at most $L^*$ carries mass at most $c$. We choose an
interval of length $L^*$ carrying mass $c$ and write it as $[t_0-T,t_0+T]$.

We pass to the variables $s=(t-t_0)/T$ and $X=x/\sqrt T$, with the new data and coefficient map
\begin{equation}\label{eq:line-rescale}
 f_{\rm new}(X)=T^{1/4}(S(t_0)f)(\sqrt T X),\qquad
 V_{\rm new}(s)=T^{(1-\tau)/p}V(t_0+Ts).
\end{equation}
The free evolution satisfies $S(s)f_{\rm new}(X)=T^{1/4}(S(t_0+Ts)f)(\sqrt TX)$. Changing variables,
the output $p$-th power is multiplied by $T^{1-\tau+p/4}\cdot T^{-3/2}$, and
\begin{equation}
 1-\tau+\frac p4=\frac32\qquad\text{since }\tau=\frac{p-2}4 .
\end{equation}
Thus the output norm and its restrictions to time regions are unchanged. Similarly the interval
hypothesis is invariant: $\int_{I\times Y}|V_{\rm new}(s)b|^p\,ds\,dy=T^{-\tau}\int_{(t_0+TI)\times
Y}|V(t)b|^p\,dt\,dy\le|I|^\tau\|b\|^p$. The map $f\mapsto f_{\rm new}$ is unitary and onto, so $A$ is
unchanged. In the new variables, which we continue to denote by $t,x$, the interval $[-1,1]$ carries
mass $c$. The interval $[-2,2]$ is covered by $[-2,-1]$, $[-1,1]$ and $[1,2]$, each of length at most
two, so it carries mass at most $3c$, and the region $|t|\ge2$ carries mass at least $1-3c$.
\end{proof}

\subsection{Wave packets in two time charts}\label{sec:line-packets}
We fix a smooth function $\widehat\varphi$ supported in $[-1,1]$ with
\begin{equation}
 \sum_{v\in\mathbb Z}|\widehat\varphi(\xi-v)|^2=1\qquad(\xi\in\mathbb R),
\end{equation}
obtained by normalizing a bump which is positive on $[-2/3,2/3]$. For $a=(z,v)\in\mathbb Z^2$ we put
\begin{equation}
 \psi_a(x)=e^{ivx}\varphi(x-z).
\end{equation}

\begin{lemma}[Isometric analysis]\label{lem-line-atoms}
The analysis map $f\mapsto(\langle f,\psi_a\rangle)_{a\in\mathbb Z^2}$ is an isometry from
$L^2(\mathbb R;\mathcal H)$ into $\ell^2(\mathbb Z^2;\mathcal H)$. Consequently the synthesis map
$(c_a)\mapsto\sum_ac_a\psi_a$ is a contraction and reconstructs $f$ from its analysis coefficients.
\end{lemma}

\begin{proof}
Since $\widehat{\psi_a}(\xi)=e^{-iz(\xi-v)}\widehat\varphi(\xi-v)$, for fixed $v$ the numbers
$\langle f,\psi_a\rangle$, $z\in\mathbb Z$, are the Fourier coefficients of
$\widehat f(\xi)\overline{\widehat\varphi(\xi-v)}$, a function supported in an interval of length
$2\pi$ centered at $v$. Parseval for Fourier series on that interval gives
$\sum_z|\langle f,\psi_a\rangle|^2=\int|\widehat f(\xi)|^2|\widehat\varphi(\xi-v)|^2\,d\xi/(2\pi)$, and
summing over $v$ gives $\|f\|_2^2$. The same computation applies to Hilbert-space valued
coefficients. The statements about synthesis follow by taking adjoints.
\end{proof}

By Lemma~\ref{lem-line-atoms} we may approximate $f$ by a finite synthesis $\sum_ab_au_a\psi_a$ with
$b_a>0$, $\|u_a\|=1$ and $\sum_ab_a^2\le1$. By Lemma~\ref{lem-line-apriori} the error in the output norm
is at most $A$ times the error in $L^2$, so it can be made arbitrarily small.

We now introduce the two time charts. On the \emph{inner region} $|t|\le1$ we use the original
variables, $s=t\in[-1,1]$, and set $V_1(s)=V(s)$ for $|s|\le1$ and $V_1(s)=0$ for $|s|>1$. On the \emph{outer region} $|t|\ge2$ we use the
pseudoconformal change of variables
\begin{equation}\label{eq:line-pc}
 s=-1/t,\qquad X=sx,\qquad
 V_2(s)= |s|^{(p/2-3)/p} V(-1/s)\quad(0<|s|\le1/2),
\end{equation}
with $V_2(0)=0$. This is the classical pseudoconformal transformation in the normalization of the
present free group; compare \cite[(3)]{TaoPC}, where the coefficient of the Laplacian differs. The
scalar packets in the two charts are
\begin{equation}\label{eq:line-packets}
 P^1_a(s,X)=(S(s)\psi_a)(X),\qquad
 P^2_a(s,X)=|s|^{-1/2}e^{iX^2/(4s)}(S(-1/s)\psi_a)(X/s).
\end{equation}

\begin{lemma}[Packets and the chart estimate]\label{lem-line-charts}
\begin{enumerate}
\item In both charts and for every unit vector $u\in\mathcal H$,
\begin{equation}\label{eq:line-chart}
 \int|V_l(s)u|^p\,ds\,dy\lesssim_p1 .
\end{equation}
\item The $p$-th power of the output of a finite synthesis over the outer region $|t|\ge2$ equals the
same expression in the second chart, with $P^2_a$ in place of $S(t)\psi_a$ and $V_2$ in place of
$V$.
\item In both charts, $P^l_a(s,\cdot)$ is, up to a phase of modulus one independent of $X$, a
modulation $e^{iv_a^lX}$ of a uniformly Schwartz profile centered at $z_a^l+2sv_a^l$, where
\begin{equation}\label{eq:line-centers}
 (z_a^1,v_a^1)=(z,v),\qquad (z_a^2,v_a^2)=(-2v,z/2).
\end{equation}
\end{enumerate}
\end{lemma}

\begin{proof}
(1) In the first chart this is the interval hypothesis on $[-1,1]$. In the second chart we change
back to $t=-1/s$, so that $ds=dt/t^2$ and $|s|^{p/2-3}\,ds=|t|^{1-p/2}\,dt=|t|^{-2\tau}\,dt$. Summing
over the shells $2^k\le|t|<2^{k+1}$, $k\ge1$, the interval hypothesis gives a contribution at most
$2^{-2k\tau}2^{(k+2)\tau}=O_p(2^{-k\tau})$ from the $k$-th shell, which is summable.

(2) By \eqref{eq:line-packets}, $S(t)\psi_a(x)=|s|^{1/2}e^{-iX^2/(4s)}P^2_a(s,X)$, where the
unimodular factor does not depend on $a$. Hence for a finite synthesis $f=\sum_ab_au_a\psi_a$ we have
$V(t)S(t)f(x)=|s|^{1/2}e^{-iX^2/(4s)}\sum_ab_a\,P^2_a(s,X)\,V(-1/s)u_a$. Since
$dt\,dx=|s|^{-3}\,ds\,dX$ and $|s|^{p/2}\cdot|s|^{-3}$ is the factor absorbed in $V_2$, the claim
follows.

(3) In the first chart this follows by modulation in the Fourier integral: the phase $xv-tv^2$ has
group velocity $2v$. In the second chart we use the free kernel. Up to a constant of modulus
$(4\pi)^{-1/2}$, the quadratic phase $e^{iX^2/(4s)}$ cancels and
\begin{equation}
 P^2_a(s,X)=\int e^{iX y'/2-is(y')^2/4+iv y'}\varphi(y'-z)\,dy'.
\end{equation}
Substituting $y'=z+w$ exhibits the modulation $e^{iXz/2}$, phases independent of $X$, and the Fourier
transform of the uniformly Schwartz function $e^{-isw^2/4}\varphi(w)$, $|s|\le1/2$, evaluated at
$-(X-(sz-2v))/2$. This gives the center $-2v+sz$ and the frequency $z/2$. The same formulas can be
obtained by Gaussian regularization of the free kernel.
\end{proof}

\begin{remark}[Why two charts]\label{rem-line-twocharts}
A packet of unit width is localized only for $|t|\lesssim1$; for $|t|\gg1$ it spreads over an
interval of length $|t|$, and packets that are distinct at time zero overlap heavily. The
pseudoconformal transformation \eqref{eq:line-pc} maps the region $|t|\ge2$ to $|s|\le1/2$, where the
transformed packets are again localized, with the roles of position and frequency exchanged as in
\eqref{eq:line-centers}. The weight $|t|^{-2\tau}$ produced by the change of variables is exactly what
makes the chart estimate \eqref{eq:line-chart} summable, and this is one of the places where we use
the strict inequality $\tau>0$, that is, $p>2$; another is the choice \eqref{eq:line-c}, which
needs $2/p<1$.
\end{remark}

\subsection{Two estimates on unit cells}
We decompose both charts into \emph{cells} $Q=(s,j)$, with continuous time $s$ and an integer spatial
label $j$ referring to the interval $[j,j+1]$; the measure $dQ$ is $ds$ times counting measure. Here
$s$ ranges over $[-1,1]$ in the first chart and over $0<|s|\le1/2$ in the second. For a
packet index $a$ and a cell $Q$ in chart $l$ we put
\begin{equation}\label{eq:line-h}
 h^l_{aQ}=(1+|j-z_a^l-2s v_a^l|)^{-10},
\end{equation}
which measures how close the center of the packet is to the cell. The first estimate says that a
packet cannot be close to a given cell in both charts unless it belongs to a bounded set.

\begin{lemma}[Transversality of the two charts]\label{lem-line-transversal}
For any cell $Q$ in the first chart and any cell $Q'$ in the second chart,
\begin{equation}
 \sum_a h^1_{aQ} h^2_{aQ'}\lesssim1 .
\end{equation}
\end{lemma}

\begin{proof}
Write $Q=(s,j)$ and $Q'=(s',j')$, so that $|s|\le1$ and $|s'|\le1/2$. By \eqref{eq:line-centers} the
two centers of the packet $a=(z,v)$ are the coordinates of the image of $(z,v)$ under the real linear
map
\begin{equation}
 (z,v)\mapsto(z+2sv,\,-2v+s'z),
\end{equation}
which has bounded entries and determinant $-2(1+ss')$, of modulus at least one. Hence the images of
distinct integer pairs are separated, and each unit square contains boundedly many of them. Summing
the two decay factors over the unit squares proves the claim.
\end{proof}

The second estimate is a local version of the bound $\|\sum_ac_aP_a\|_p\lesssim\|c\|_{\ell^{p'}}$,
weighted by the proximity of the packets to the cell.

\begin{lemma}[A local $L^p$ estimate on a cell]\label{lem-line-cell}
Fix a chart $l$, write $h=h^l$, fix a cell $Q=(s,j)$, and let $p'=p/(p-1)$. For all finitely
supported scalars $c_a$,
\begin{equation}\label{eq:line-cell}
 \Big\|\sum_a c_a P^l_a(s,\cdot)\Big\|_{L^p([j,j+1])}
 \lesssim_p \Big(\sum_a h_{aQ}|c_a|^{p'}\Big)^{1/p'} .
\end{equation}
\end{lemma}

\begin{proof}
We interpolate between $p=\infty$ and $p=2$, using on the coefficients the measure which gives mass
$h_{aQ}$ to the index $a$.

For $p=\infty$, the triangle inequality and the decay of the uniformly Schwartz profiles in
Lemma~\ref{lem-line-charts}(3) give $\sup_{[j,j+1]}|\sum_ac_aP^l_a|\lesssim\sum_ah_{aQ}|c_a|$.

For $p=2$, we insert a smooth nonnegative cutoff $\chi$ which dominates $\ind_{[j,j+1]}$, is supported
in $[j-1,j+2]$ and has uniformly bounded derivatives. By Lemma~\ref{lem-line-charts}(3), two
integrations by parts when the modulation frequencies are separated, and the trivial estimate
otherwise, bound the Gram entries by
\begin{equation}
 |\langle\chi P^l_a,P^l_{a'}\rangle|\le C h_{aQ} h_{a'Q}(1+|v_a^l-v_{a'}^l|)^{-2}.
\end{equation}
For each fixed $v_{a'}^l$ the sum of $h_{a'Q}$ over the remaining coordinate of $a'$ is uniformly
bounded, and the sum of $(1+|v_a^l-v_{a'}^l|)^{-2}$ over the integer or half-integer lattice of
frequencies is bounded. Hence the absolute row sums of the Gram matrix are at most $Ch_{aQ}$. Using
$2|c_ac_{a'}|\le|c_a|^2+|c_{a'}|^2$, we obtain $\|\sum_ac_aP^l_a\|_{L^2([j,j+1])}^2\lesssim
\sum_ah_{aQ}|c_a|^2$.

The Riesz--Thorin theorem, applied with the same measure $h_{aQ}$ on the coefficients at both
endpoints, gives \eqref{eq:line-cell}.
\end{proof}

\subsection{Allocation}
We now split the finite synthesis $\sum_ab_au_a\psi_a$ into two pieces, assigning each packet to the
chart in which it interacts most with the output. To quantify the interaction we introduce, for each
chart $l$ and cell $Q=(s,j)$, the \emph{charge}
\begin{equation}\label{eq:line-charge}
 \Gamma_l(Q)=\sum_a h^l_{aQ}b_a^2\int_Y |V_l(s)u_a|^p\,dy,
\end{equation}
and for each packet the \emph{interaction} with chart $l$,
\begin{equation}\label{eq:line-Dal}
 D^l_a=\int h^l_{aQ}\Gamma_l(Q)\,dQ,\qquad D_a=D^1_a+D^2_a.
\end{equation}
Since $\sum_jh^l_{aQ}$ is bounded uniformly in $s$, the chart estimate \eqref{eq:line-chart} and
$\sum_ab_a^2\le1$ give
\begin{equation}\label{eq:line-Gamma}
 \int\Gamma_l(Q)\,dQ\lesssim_p1\qquad(l=1,2).
\end{equation}

\begin{proposition}[Allocation]\label{prp-line-allocation}
Let $f=\sum_ab_au_a\psi_a$ be a finite synthesis as above. There are $f_1,f_2\in L^2(\mathbb
R;\mathcal H)$ with $\|f_1\|_2^2+\|f_2\|_2^2\le1$ such that
\begin{equation}
 \|VS(f-f_1)\|_{L^p(\{|t|\le1\})}\le C_p,\qquad \|VS(f-f_2)\|_{L^p(\{|t|\ge2\})}\le C_p ,
\end{equation}
where $C_p$ depends only on $p$.
\end{proposition}

\begin{proof}
\par\medskip\noindent\textbf{Step 1: definition of the pieces.}\quad
If $D_a=0$ for some index $a$ in the synthesis, then, since $h^l_{aQ}>0$ for every cell, both charges
vanish almost everywhere. Then $V_l(s)u_{a'}=0$ almost everywhere on both charts for every index $a'$
present, every packet output vanishes on the two regions, and we may take $f_1=f_2=0$. Otherwise all
$D_a$ are positive, and we let $f_l$ be the synthesis of the coefficients $(D^l_a/D_a)b_au_a$. By
Lemma~\ref{lem-line-atoms} and $(D^1_a/D_a)^2+(D^2_a/D_a)^2\le1$,
\begin{equation}
 \|f_1\|_2^2+\|f_2\|_2^2\le\sum_ab_a^2\le1 .
\end{equation}

\par\medskip\noindent\textbf{Step 2: reduction to one chart.}\quad
Fix a chart $l$. By Lemma~\ref{lem-line-charts}(2) the error on the corresponding region is the
synthesis, in chart $l$, of the coefficients $d_ab_au_a$, where
\begin{equation}
 d_a=D^{3-l}_a/D_a\in[0,1]
\end{equation}
is the fraction discarded from chart $l$. We introduce the weight
\begin{equation}
 W_Q=\sum_a h^l_{aQ} b_a^2/D_a .
\end{equation}
Two facts about it will be used. First, by the definition \eqref{eq:line-Dal},
\begin{equation}\label{eq:line-GW}
 \int \Gamma_l(Q)W_Q\,dQ=\sum_a b_a^2 \frac{D_a^l}{D_a}\le\sum_a b_a^2\le1.
\end{equation}
Second, by Lemma~\ref{lem-line-transversal} and \eqref{eq:line-Gamma} for the opposite chart,
\begin{equation}\label{eq:line-opp}
 \sum_a h^l_{aQ}D^{3-l}_a=\int\sum_ah^l_{aQ}h^{3-l}_{aQ'}\Gamma_{3-l}(Q')\,dQ'\lesssim_p1
 \qquad\text{for every cell }Q .
\end{equation}

\par\medskip\noindent\textbf{Step 3: the estimate on one cell.}\quad
Fix $s$ and $y$, and apply Lemma~\ref{lem-line-cell} with $c_a=b_ad_a(V_l(s)u_a)(y)$. By H\"older's
inequality with exponents $p-1$ and $(p-1)/(p-2)$, the right side of \eqref{eq:line-cell} raised to
the power $p$ is at most
\begin{equation}
 \Big(\sum_a h^l_{aQ} b_a^2 |(V_l(s)u_a)(y)|^p\Big)
 \Big(\sum_a h^l_{aQ} b_a d_a^{p/(p-2)}\Big)^{p-2}.
\end{equation}
Since $0\le d_a\le1$ and $p/(p-2)\ge2$, we have $d_a^{p/(p-2)}\le d_a^{1/2}$. By Cauchy--Schwarz and
\eqref{eq:line-opp},
\begin{equation}
 \sum_a h^l_{aQ} b_a d_a^{1/2}\le W_Q^{1/2}\Big(\sum_ah^l_{aQ}D^{3-l}_a\Big)^{1/2}\lesssim_pW_Q^{1/2}.
\end{equation}
Integrating in $y$ and recalling \eqref{eq:line-charge}, the $p$-th power of the error on the cell
$Q$ is at most $C_p\Gamma_l(Q)W_Q^{(p-2)/2}$.

\par\medskip\noindent\textbf{Step 4: summation over cells.}\quad
Since $0<(p-2)/2\le1$, H\"older's inequality together with \eqref{eq:line-GW} and
\eqref{eq:line-Gamma} gives
\begin{equation}
 \int\Gamma_l(Q)W_Q^{(p-2)/2}\,dQ\le\Big(\int\Gamma_lW\,dQ\Big)^{(p-2)/2}
 \Big(\int\Gamma_l\,dQ\Big)^{(4-p)/2}\lesssim_p1 .
\end{equation}
This bounds the $p$-th power of the error on the region of chart $l$, and proves the proposition.
\end{proof}

\subsection{Proof of Theorem~\ref{thm-time}}\label{sec:line-proof}
We first treat the case where $Y$ has finite measure and all basis images are bounded. Let $f$ be a
datum of norm one with nonzero output, normalized as in Lemma~\ref{lem-line-normalize}, and let $B$
be its output norm. The two regions $|t|\le1$ and $|t|\ge2$ carry output norms at least $Bc^{1/p}$
and $B(1-3c)^{1/p}$, respectively. We approximate $f$ by a finite synthesis as in
Section~\ref{sec:line-packets}, with an error in the output smaller than one; no uniformity of the
approximation is needed. By Proposition~\ref{prp-line-allocation}, the triangle inequality and the
definition of $A$, the regional norms are at most $A\|f_1\|_2+C_p$ and $A\|f_2\|_2+C_p$. Taking the
Euclidean norm of the pair and using $\|f_1\|_2^2+\|f_2\|_2^2\le1$, we obtain
\begin{equation}
 \varkappa B\le A+C_p,\qquad \varkappa=\big(c^{2/p}+(1-3c)^{2/p}\big)^{1/2}>1 ,
\end{equation}
with a new constant $C_p$. Taking the supremum over unit data gives $\varkappa A\le A+C_p$. Since $A$
is finite by Lemma~\ref{lem-line-apriori}, this yields
\begin{equation}
 A\le\frac{C_p}{\varkappa-1},
\end{equation}
which depends only on $p$ through the choice \eqref{eq:line-c} of $c$.

For the general case we restrict to an increasing sequence of sets of finite measure in $Y$ and to
the points $(t,y)$ where all basis images have modulus at most a truncation level. The same common
indicator multiplies every image, so the interval hypothesis is preserved, and the basis images are
finite almost everywhere by the hypothesis. Monotone convergence of the resulting output moments
proves Theorem~\ref{thm-time}. \qed

\begin{remark}\label{rem-line-constants}
The only parameter in the argument is $c$, which is fixed by \eqref{eq:line-c} in terms of $p$
alone. In particular the constant in Theorem~\ref{thm-time} is independent of $\dim\mathcal H$, of
the measure space $Y$ and of the time support of $V$, which is what allows the induction in
Lemma~\ref{lem-tr-step} to be iterated $m$ times without loss.
\end{remark}

\section{Subcritical estimates on $\mathbb T^1$ and on the square torus}\label{sec:square}

In this section we prove the periodic inputs used in Theorem~\ref{thm-vwave} when the number of
periodic directions is $n=1$ or $n=2$: Lemma~\ref{lem-circle} on $\mathbb T^1$ and
Theorem~\ref{thm-square} on the square torus $\mathbb T^2$. The one-dimensional case is the
classical fourth-moment computation. The square torus is the heart of the section. Since
$p_{m,2}\le 10/3<4$ (here $m$ is the number of Euclidean directions; from
Section~\ref{def-square} on, $m$ denotes a mass), we need moments of order strictly below four, and for these Fourier
orthogonality no longer gives an identity. The main idea is to replace the fourth moment by the
\emph{power gap} $\Phi$ of the squared moduli of the pieces of the wave, which is quadratic in the
cross terms, and to estimate it by descending the tree of $3$-adic residue classes, following the
one-dimensional argument of Deng, Fan, Guo, Guo and Luo \cite{DFGGL}. The overview in
Section~\ref{sec:overview} explains how this fits into the paper.

The two-dimensional argument has the following structure.
\begin{enumerate}
\item Lemma~\ref{lem-gap} records three elementary inequalities for the power gap: a lower bound
 by the cross terms, a second-order Taylor bound, and a Jensen-type inequality for pairwise
 independent variables.
\item Lemma~\ref{lem-resolvent} (a weighted form of orthogonality) and Lemma~\ref{lem-probability}
 (probability weights on lines of parents) combine to give Lemma~\ref{lem-direction}, which bounds
 the cross terms in one direction by $c_\delta K_N m^q$, where $K_N$ is the best constant of a
 \emph{mixed} moment (Definition~\ref{def-sq-KN}).
\item Lemma~\ref{lem-fibre} is a conditional version of the descent for collinear families. With
 Lemma~\ref{lem-direction} it gives the recursion $K_N\le 1+c_\delta K_N$, hence
 Theorem~\ref{thm-mixed}.
\item Finally Lemma~\ref{lem-direction}, summed over the four directions, and
 Theorem~\ref{thm-mixed} give Theorem~\ref{thm-square}. Proposition~\ref{prp-growth} shows that the
 constant has the correct order as $p\to4$.
\end{enumerate}

\subsection{The one-dimensional torus}
We first record the case $n=1$, which uses only Fourier orthogonality. Recall $E_1$ from
\eqref{eq:ext}.
\begin{lemma}[The fourth moment on the circle]\label{lem-circle}
For every $a\in\ell^2(\mathbb Z)$,
\begin{equation}
 \int_{\mathbb T_1^2}|E_1a|^4=2\|a\|_{\ell^2}^4-\sum_k|a_k|^4\le 2\|a\|_{\ell^2}^4 .
\end{equation}
Consequently $\|E_1a\|_{L^p(\mathbb T_1^2)}\le 2^{1/4}\|a\|_{\ell^2}$ for $2\le p\le4$.
\end{lemma}
\begin{proof}
Suppose first that $a$ is finitely supported, and expand $|E_1a|^4=|(E_1a)^2|^2$. The characters
$e(kx-k^2t)$ are orthogonal on $\mathbb T_1^2$, so only quadruples with
\begin{equation}
 k_1+k_2=k_3+k_4,\qquad k_1^2+k_2^2=k_3^2+k_4^2
\end{equation}
survive. These two relations give $k_1k_2=k_3k_4$. Thus $\{k_1,k_2\}$ and $\{k_3,k_4\}$ are the
roots of the same quadratic polynomial, that is, $(k_3,k_4)=(k_1,k_2)$ or $(k_3,k_4)=(k_2,k_1)$.
Counting the diagonal $k_1=k_2$ only once gives the identity.

For general $a$ we apply the bound to differences of finite truncations. These converge in $L^4$,
and the limit agrees with the $L^2$ extension. The last assertion follows from H\"older's
inequality on the probability space $\mathbb T_1^2$.
\end{proof}

\subsection{A weighted form of orthogonality}
To motivate the next lemma, consider a function of the form $F=\sum_h F_h$ and the density
$S=\sum_h|F_h|^2$, so that $|F|^2=S+D$ with $D=\sum_{h\neq h'}F_h\overline{F_{h'}}$. Heuristically,
for $1<q<2$ a second-order Taylor expansion gives
\begin{equation}\label{eq:sq-taylor-heur}
 |F|^{2q}=(S+D)^q\approx S^q+qS^{q-1}D+\tfrac{q(q-1)}2S^{q-2}D^2 .
\end{equation}
The linear term will average to zero by translation invariance, so the cost of passing from
$|F|^{2q}$ to $S^q$ is governed by the weighted quantity $\int S^{q-2}|D|^2$. The weight $S^{q-2}$
is singular where the density is small, and this creates a difficulty: the natural way to estimate
$\int|D|^2$ is by orthogonality of Fourier supports, but multiplying $D$ by $S^{q-2}$ destroys
these supports.

The way around this is the elementary identity
\begin{equation}\label{eq:sq-resolvent-id}
 S^{q-2}=c_q^{-1}\int_0^\infty\frac{s^{q-2}}{s+S}\,ds,\qquad
 c_q=\int_0^\infty\frac{u^{q-2}}{1+u}\,du\in(0,\infty).
\end{equation}
For each fixed level $s$ we split every summand into a part where its \emph{own} density is small
compared with $s$ and a part where it is large. The splitting multipliers depend only on the
individual densities, so they do not destroy the orthogonality, and integrating in $s$ recovers the
weight $S^{q-2}$. The splitting is the pointwise minimization for the quadratic $K$-functional of
two weighted $L^2$ spaces; compare Chandler-Wilde, Hewett and Moiola \cite[proof of
Theorem~3.1]{CHM}. We shall use the lemma twice, with point masses in Lemma~\ref{lem-direction} and
with smooth Fourier projections in Section~\ref{heat6}.

\begin{lemma}[A weighted square estimate]\label{lem-resolvent}
Let $G$ be a torus with Haar probability measure, $\Omega\subset G$ a measurable set, and $1<q<2$.
For finitely many indices $i$ let $W_i>0$, let $K_i$ be finite complex Borel measures on $G$, and
let $a_i\ge0$ and $d_i$ be bounded measurable functions with $|d_i|\le C a_i$. Write $L_i=|K_i|$
for total variation measures. Suppose $L_i(G)\le \beta$ and, on $\Omega$,
\begin{equation}
 \sum_i L_i*a_i\le \alpha S
\end{equation}
for a finite nonnegative measurable $S$. Assume that for arbitrary bounded measurable scalar
functions $b_i$ on the nonnegative half-line,
\begin{equation}
 \int_G\left|\sum_i K_i*(b_i(a_i)d_i)\right|^2
 \le \kappa\sum_i W_i^{-1}\int_G |b_i(a_i)d_i|^2 .
\end{equation}
Then, with zero products at zero densities,
\begin{equation}
 \int_\Omega S^{q-2}\left|\sum_i K_i*d_i\right|^2
 \le \max(\kappa,\alpha\beta)\sum_i W_i^{1-q}\int_G a_i^{q-2}|d_i|^2.
\end{equation}
\end{lemma}
\begin{proof}
\par\medskip\noindent\textbf{Step 1: splitting at level $s$.}\quad Fix $s>0$. We decompose
$d_i=l_i+h_i$, where
\begin{equation}
 l_i=\frac{sW_i}{a_i+sW_i}\,d_i,\qquad
 h_i=\frac{a_i}{a_i+sW_i}\,d_i ,
\end{equation}
and we put $\mathcal L=\sum_i K_i*l_i$ and $\mathcal H=\sum_i K_i*h_i$. Thus $l_i$ is the part of $d_i$ where the
density $a_i$ is small compared with $sW_i$, and $h_i$ is the part where it is large. Since
$|d_i|\le Ca_i$, both $l_i$ and $h_i$ vanish where $a_i$ vanishes.

\par\medskip\noindent\textbf{Step 2: two pointwise inequalities.}\quad By the Cauchy--Schwarz
inequality on the disjoint union of the measures $L_i$, and the hypothesis on $\Omega$, we have on
$\Omega$
\begin{equation}
 |\mathcal H|^2\le \Big(\sum_iL_i*a_i\Big)\sum_i L_i*\frac{|h_i|^2}{a_i}
 \le\alpha S\sum_i L_i*\frac{|h_i|^2}{a_i}.
\end{equation}
By the Cauchy--Schwarz inequality for two summands,
\begin{equation}
 \frac{|\mathcal L+\mathcal H|^2}{s+S}\le \frac{|\mathcal L|^2}{s}+\frac{|\mathcal H|^2}{S}.
\end{equation}
Here quotients with zero denominators are set to zero. This is consistent: $h_i$ vanishes with
$a_i$, and on $\Omega$ both $\mathcal L$ and $\mathcal H$ vanish where $S$ does, because $|K_i*l_i|$ and $|K_i*h_i|$
are bounded by $C L_i*a_i\le C\alpha S$.

\par\medskip\noindent\textbf{Step 3: the bound at a fixed level.}\quad We apply the assumed square
estimate to $\mathcal L$, whose summands have the form $b_i(a_i)d_i$ with the bounded function
$b_i(u)=sW_i/(u+sW_i)$. For $\mathcal H$ we use the bound of Step~2, translation invariance and $L_i(G)\le
\beta$. This gives
\begin{equation}\label{eq:sq-fixed-level}
 \begin{aligned}
 \int_\Omega \frac{|\mathcal L+\mathcal H|^2}{s+S}
 &\le \max(\kappa,\alpha\beta)\sum_i \int_G
 \left(\frac{|l_i|^2}{sW_i}+\frac{|h_i|^2}{a_i}\right)\\
 &=\max(\kappa,\alpha\beta)\sum_i\int_G\frac{|d_i|^2}{a_i+sW_i}.
 \end{aligned}
\end{equation}
The equality is the computation
$sW_i(a_i+sW_i)^{-2}+a_i(a_i+sW_i)^{-2}=(a_i+sW_i)^{-1}$.

\par\medskip\noindent\textbf{Step 4: integration in the level.}\quad We multiply
\eqref{eq:sq-fixed-level} by $s^{q-2}$ and integrate over $0<s<\infty$. The numerator $|\mathcal L+\mathcal H|^2=
|\sum_iK_i*d_i|^2$ on the left does not depend on $s$. The substitution $s=Su$ on the left, and
$s=a_iu/W_i$ on the right where the densities are positive, produce the common factor $c_q$ of
\eqref{eq:sq-resolvent-id}: indeed
\begin{equation}
 \int_0^\infty\frac{s^{q-2}}{s+S}\,ds=c_qS^{q-2},\qquad
 \int_0^\infty\frac{s^{q-2}}{a_i+sW_i}\,ds=c_qW_i^{1-q}a_i^{q-2}.
\end{equation}
All integrands are nonnegative, so Tonelli's theorem applies, and cancelling $c_q$ proves the
claim.
\end{proof}

\subsection{The power gap and the residue tree}\label{def-square}
We now turn to Theorem~\ref{thm-square}. Our starting point is the triadic decomposition for the
one-dimensional periodic parabola in Deng, Fan, Guo, Guo and Luo \cite[Proposition~1.7,
Section~2.1 and Lemma~2.3]{DFGGL}; compare in particular their translation averages and the
differences of successive $3$-adic projections in (2.1) and (2.6). That argument refines the
bilinear reduction of Guo, Li and Yung \cite[Section~5]{GLY}, which builds on the high--low method
of Guth, Maldague and Wang \cite{GMW}.

Two new features appear in the plane. First, fixing a frequency difference and its energy restricts
the possible parent classes only to a \emph{line} of residues, so a single output frequency can see
many parents. We shall assign weights with total at most one on each such line
(Lemma~\ref{lem-probability}). Second, the nonzero first digits in $\mathbb F_3^2$ split into four
directions. All four are used in the scalar estimate, but after conditioning only one direction
contributes to the recursion for the mixed moment (Lemma~\ref{lem-fibre}).

Throughout the rest of this section, $G=(\mathbb R/\mathbb Z)^2\times(\mathbb R/\mathbb Z)$ carries
its Haar probability measure, with coordinates $(x,t)$, and $e(s)=\exp(2\pi i s)$. For a finitely
supported complex sequence $a$ on $\mathbb Z^2$ we write
\begin{equation}
 Fa(x,t)=\sum_k a_k e(k\cdot x-|k|^2 t),\qquad
 m=\sum_k|a_k|^2 ,
\end{equation}
and call $m$ the mass of $a$. We fix $0<\delta<1$, set $q=1+\delta$, and put
\begin{equation}
 \Phi(z)=\left(\sum_i z_i\right)^q-\sum_i z_i^q
 \quad(z_i\ge0),\qquad c_\delta=\frac{4}{5-\delta}.
\end{equation}
We call $\Phi$ the \emph{power gap}. It vanishes when at most one entry is positive, and it
measures the interaction between the entries.

\begin{definition}[The residue tree]\label{def-sq-tree}
\leavevmode
\begin{enumerate}
\item A \emph{node} of depth $j\ge0$ is a residue class modulo $P=3^j$ in $\mathbb Z^2$. Its
 \emph{children} are the nine classes modulo $3P$ contained in it. A representative of a node $r$
 is also denoted by $r$.
\item For a node $r$ we write $F_r$ for the extension $Fa$ with the coefficients restricted to
 $r$, and $m_r$ for the sum of $|a_k|^2$ over $k\in r$.
\item We write $\mathbb F_3$ for the field with three elements. A \emph{direction} $V$ is a
 one-dimensional subspace of $\mathbb F_3^2$. Every nonzero vector spans a unique direction,
 consisting of zero and its two nonzero multiples, so the eight nonzero vectors of $\mathbb F_3^2$
 are partitioned into four directions after removing zero.
\item For $j\ge0$ and a direction $V$ we define
\begin{equation}\label{eq:sq-AD}
 A_j=\sum_{r\text{ at depth }j}|F_r|^2,\qquad
 D_{j,V}=\sum_{r\text{ at depth }j}
 \ \sum_{\substack{h,h'\text{ children of }r\\
 (h-h')/P\bmod 3\in V\setminus\{0\}}} F_h\overline{F_{h'}} .
\end{equation}
 The inner sum is over ordered pairs.
\end{enumerate}
\end{definition}

We record the elementary properties of these quantities. Two children $h,h'$ of $r$ agree modulo
$P$, and changing either representative adds a multiple of $3P$ in each coordinate, so the digit
difference $(h-h')/P\bmod3$ is well defined. Distinct children have a nonzero digit difference,
which lies in exactly one direction, namely its span. Reversing a pair negates the difference
within the same direction and replaces the term by its complex conjugate, so $D_{j,V}$ is real.
Expanding $|F_r|^2=|\sum_hF_h|^2$ over the children therefore gives the telescoping identity
\begin{equation}\label{eq:sq-telescope}
 A_j-A_{j+1}=\sum_V D_{j,V}.
\end{equation}
A finite \emph{separating depth} $J$ exists: it suffices that $3^J$ exceed every coordinate
diameter of the support. At such a depth each nonzero $F_r$ is a single character times its
coefficient, so
\begin{equation}\label{eq:sq-terminal}
 A_J=m .
\end{equation}
Throughout, a negative power of a vanishing square sum multiplying a vanishing square is assigned
the value zero.

\begin{example}\label{ex-sq-children}
Take $j=0$, so that $P=1$ and the only node is $\mathbb Z^2$, with $A_0=|Fa|^2$. Its children are
the nine classes $h\in\mathbb F_3^2$. Let $V$ be spanned by $(1,0)$. Then $D_{0,V}$ collects the
ordered pairs of distinct children with the same second digit: there are three such rows of three
children, hence $3\cdot6=18$ ordered pairs. The four directions together account for all
$4\cdot18=72=9\cdot8$ ordered pairs of distinct children, in accordance with
\eqref{eq:sq-telescope}.
\end{example}

The quantity we shall control by a recursion is a mixed moment of two or three waves.

\begin{definition}[The mixed constant]\label{def-sq-KN}
For every positive integer $N$ let $K_N$ be the supremum of
\begin{equation}
 \frac{\int_G\Phi((|Fa_i|^2)_i)}{\Phi((m_i)_i)}
\end{equation}
over two or three nonzero inputs $a_i$, each having at most $N$ frequencies and each supported on a
single residue class modulo three, where these residues are distinct and lie on a common affine
line in $\mathbb F_3^2$. Here $m_i=\|a_i\|_2^2$.
\end{definition}

The family in Definition~\ref{def-sq-KN} is nonempty even for $N=1$: take singletons at $(0,0)$ and
$(1,0)$. The denominator is positive. Indeed, on the closed nonnegative orthant the one-sided
derivative of $\Phi$ in the increasing $k$th direction is
$q((\sum_i z_i)^{q-1}-z_k^{q-1})\ge0$, and it is strictly positive if another entry is positive.
Starting from a vector with one positive entry, where the gap vanishes, and adding another positive
entry therefore produces a strictly positive gap.

We also have the a priori bound
\begin{equation}\label{eq:sq-apriori}
 K_N\le N^q .
\end{equation}
Indeed, each character has unit modulus, so the triangle inequality and the Cauchy--Schwarz
inequality on the support give $|Fa_i|\le\sum_k|a_{i,k}|\le\sqrt{Nm_i}$. By the monotonicity just
proved and the degree-$q$ homogeneity of $\Phi$, the numerator is at most $N^q$ times the
denominator on the probability space $G$. The bound \eqref{eq:sq-apriori} is poor, but it will
allow us to absorb $K_N$ in the recursion of Theorem~\ref{thm-mixed}.

\begin{remark}[Why collinear residues]\label{rem-sq-collinear}
Any two or three points of $\mathbb F_3^2$ on an affine line are the possible first residues of the
inputs in Definition~\ref{def-sq-KN}. The restriction to collinear families is not a loss: in the
proof of Lemma~\ref{lem-direction} the children of a node that interact in a fixed direction $V$
have digits on an affine line parallel to $V$, and after rescaling they become exactly a family of
this type. The restriction is also what makes the conditional argument of Lemma~\ref{lem-fibre}
possible, since there the first residues have the form $r_*+b_iw$ with a common $w$.
\end{remark}

\begin{lemma}[Three inequalities for the power gap]\label{lem-gap}
Use Section~\ref{def-square}. For a finite nonnegative vector $z$ of sum $S$,
\begin{equation}
 \delta S^{\delta-1}\sum_{i\ne k}z_i z_k\le c_\delta\Phi(z).
\end{equation}
For any probability vector $p_i>0$, and nonnegative $x,y$ with $y_i=0$ whenever $x_i=0$,
\begin{equation}
 \Phi(y)-\Phi(x)-\nabla\Phi(x)\cdot(y-x)
 \le\delta\sum_i (p_i^{-\delta}-1)x_i^{\delta-1}(y_i-x_i)^2 .
\end{equation}
Finally, for bounded pairwise independent nonnegative random variables $U_i$,
\begin{equation}
 \mathbb E\Phi(U)\le\Phi((\mathbb E U_i)_i).
\end{equation}
\end{lemma}
\begin{proof}
\par\medskip\noindent\textbf{The lower bound by the cross terms.}\quad By homogeneity we may take
$S=1$, the case $S=0$ being immediate. The second derivative of $1-t^\delta$ on $(0,1]$ is at least
$\delta(1-\delta)$, so Taylor's inequality and continuity give
\begin{equation}
 1-t^\delta\ge\delta(1-t)+\tfrac12\delta(1-\delta)(1-t)^2 \qquad(0\le t\le1).
\end{equation}
We take $t=z_i$, multiply by $z_i$ and sum over $i$. The left side becomes $\Phi(z)$, the first
term on the right becomes $\delta\sum_iz_i(1-z_i)=\delta\sum_{i\ne k}z_iz_k$, and
\begin{equation}
 \sum_i z_i(1-z_i)^2=\sum_{i<k}z_i z_k(2-z_i-z_k)
 \ge\tfrac12\sum_{i\ne k}z_i z_k .
\end{equation}
Hence $\Phi(z)\ge\delta\big(1+\tfrac14(1-\delta)\big)\sum_{i\ne k}z_iz_k=c_\delta^{-1}\delta
\sum_{i\ne k}z_iz_k$, which is the first assertion. Note that $c_\delta<1$. Conversely,
$1-t^\delta\le1-t$ on $[0,1]$ gives $\Phi(z)\le S^{\delta-1}\sum_{i\ne k}z_iz_k$, so the power gap
is comparable to $S^{\delta-1}\sum_{i\ne k}z_iz_k$; this is the precise sense in which it is
quadratic in the cross terms.

\par\medskip\noindent\textbf{The Taylor bound.}\quad The function
$\sum_i p_i^{-\delta} x_i^q-(\sum_i x_i)^q$ is convex. On the positive cone its Hessian is
nonnegative by the Cauchy--Schwarz and H\"older inequalities, since for any real vector $h$,
\begin{equation}
 (\sum_i h_i)^2\le
 \Big(\sum_i p_i^{-\delta}x_i^{\delta-1}h_i^2\Big)
 \Big(\sum_i p_i^\delta x_i^{1-\delta}\Big),\qquad
 \sum_i p_i^\delta x_i^{1-\delta}\le(\sum_i x_i)^{1-\delta}.
\end{equation}
Continuity extends convexity to the boundary, where the first derivatives also extend. The
supporting plane of this convex function therefore bounds the Taylor remainder of $\Phi$ by the sum
of the remainders of the individual powers, with weights $p_i^{-\delta}-1$. For a single power we
use, for real numbers $y\ge0$ and $x>0$,
\begin{equation}
 y^q-x^q-qx^{q-1}(y-x)\le\delta x^{\delta-1}(y-x)^2 ,
\end{equation}
which is the inequality $u^q\le(1-\delta)u+\delta u^2$ at $u=y/x$. A coordinate with both entries
zero contributes nothing.

\par\medskip\noindent\textbf{The Jensen-type inequality.}\quad Write $c_i=\sum_{k\ne i}\mathbb E
U_k$. Conditionally on $U_i$ alone, the sum of the other variables has mean $c_i$, by pairwise
independence. Since $\Phi(U)=\sum_iU_i\big((\sum_kU_k)^\delta-U_i^\delta\big)$ and the power
$\delta$ is concave, we obtain
\begin{equation}
 \mathbb E\Phi(U)\le\sum_i\mathbb E\, g_{c_i}(U_i),
 \qquad g_c(u)=u((u+c)^\delta-u^\delta).
\end{equation}
For each $c\ge0$ the function $g_c$ is concave. Indeed for $u>0$ we have
$g_c(u)=\delta\int_0^c u(u+t)^{\delta-1}dt$, and the second derivative of the integrand in $u$ is
$(\delta-1)(u+t)^{\delta-3}(\delta u+2t)\le0$; continuity covers $u=0$. Jensen's inequality now
gives $\mathbb Eg_{c_i}(U_i)\le g_{c_i}(\mathbb EU_i)$, and summing over $i$ gives the claim.
\end{proof}

\subsection{Weights and orthogonality}
\textbf{A model case.} To see why weights are needed, fix a depth $j$ with $P=3^j$, a direction
$V$, and a space-time frequency $(\xi,\tau)$. We shall see in the proof of
Lemma~\ref{lem-direction} that the cross terms of the children of a parent $r$ can contribute at
$(\xi,\tau)$ only if $\xi/P\bmod 3$ spans $V$ and the parent satisfies one congruence
$(\xi/P)\cdot r\equiv(\tau/P)/2\pmod P$. In one dimension such a congruence determines $r$; in the
plane it only confines $r$ to a line of residues, which can contain many parents. If we simply
applied the Cauchy--Schwarz inequality at this frequency, we would lose the number of parents on
the line. Instead we attach a weight $W_i$ to every group $i$ of interacting children, with total
weight at most one on every such line, and use the weighted Cauchy--Schwarz inequality
$|\sum_iz_i|^2\le(\sum_iW_i)\sum_iW_i^{-1}|z_i|^2$. The price is the factor $W_i^{-\delta}$ in the
final bound, and the point of the next lemma is that these prices are affordable: summed over the
whole tree they cost at most $m^q$. The weights are built from the probability law $|a_k|^2/m$ on
the frequencies, revealed one base-three digit at a time.

\begin{lemma}[Row weights]\label{lem-probability}
In Section~\ref{def-square} let $m>0$, fix $V$, choose $v$ spanning it, and use coordinates
$X(k)=(-v_2,v_1)\cdot k$, $Y(k)=v\cdot k$ with fixed integer lifts. At every depth $0\le j<J$
group the children of each parent $r$ into rows $i=(r,X_{\rm next})$ by the next $3$-adic digit
of $X$, that is, by $\lfloor (X(h)\bmod 3^{j+1})/3^j\rfloor\in\{0,1,2\}$ for a child $h$; the
lower digits are common to all children of $r$, since $X(h)\equiv X(r)\pmod{3^j}$. In a row label
its three children by the next $3$-adic digit of $Y$, and put $m_i=\sum_{h\in i}m_h$.
There exist numbers $W_i>0$ for positive-mass rows satisfying
\begin{equation}
 \sum_{\substack{i\text{ at depth }j\\d\cdot r=b\bmod 3^j}} W_i\le1
 \quad\text{whenever }d\bmod 3\in V\setminus\{0\},
 \qquad
 \sum_{j=0}^{J-1}\sum_{i\text{ at }j} W_i^{-\delta}\Phi((m_h)_{h\in i})\le m^q .
\end{equation}
Here $r$ is the parent of the row $i$. All row sums omit zero-mass rows. A row at depth $j$ groups children of depth $j+1$.
\end{lemma}
\begin{proof}
\par\medskip\noindent\textbf{Step 1: the coordinates.}\quad Every nonzero vector of
$\mathbb F_3^2$ has nonzero squared length, since squares modulo three are $0$ and $1$, so that
$x^2+y^2\equiv0$ forces $x\equiv y\equiv0$. The determinant of the coordinate change $k\mapsto
(X(k),Y(k))$ is $-|v|^2$, a unit modulo three. Hence $(X,Y)$ are compatible invertible coordinates
modulo every power of three. Two children of one parent have the same next $X$ digit exactly when
their digit difference lies in $V$; this is why the rows are the right groups for the direction
$V$.

\par\medskip\noindent\textbf{Step 2: the weights.}\quad We generate a random frequency with the
probability law $|a_k|^2/m$, revealing it one level at a time: given the parent, we first reveal the
next $X$ digit (which selects a row), and then, given the row, the next $Y$ digit (which selects a
child). We put $Q_{\rm root}=1$ and, along paths of positive mass,
\begin{equation}
 Q_h=Q_r\,\frac{m_h}{m_i}\quad\text{for a child $h$ in the row $i$ of the parent $r$},
 \qquad W_i=\frac{m_i}{mQ_r}.
\end{equation}
By induction, $Q_r$ is the product of the conditional $Y$ probabilities along the path to $r$, and
$m_r/(mQ_r)$ is the product of the conditional $X$ probabilities along that path.

\par\medskip\noindent\textbf{Step 3: the line bound.}\quad Let $d\bmod3\in V\setminus\{0\}$. In the
coordinates $(X,Y)$ the line $d\cdot r=b\bmod 3^j$ is a graph of $Y$ over $X$, because the
coefficient of $Y$ is a unit, and the same holds after reduction to every earlier depth. Thus along
the line each prefix allows at most one next $Y$ digit for any next $X$ digit. Summing the products
of $X$ probabilities over the prefixes lying on the line therefore gives at most one, by induction
from the root. Summing $W_i$ first over the next $X$ digit at each parent gives precisely the
quotient $m_r/(mQ_r)$, so the line bound follows, also for $j=0$.

\par\medskip\noindent\textbf{Step 4: the cost.}\quad For each row, the definition of $Q$ gives
\begin{equation}
 W_i^{-\delta}\Phi((m_h)_{h\in i})
 =m^\delta\sum_{h\in i}m_h(Q_r^\delta-Q_h^\delta),
\end{equation}
where children of zero mass may be omitted. Summing over the whole tree, all intermediate terms
cancel telescopically and at most $m^{1+\delta}=m^q$ remains. This is the second bound.
\end{proof}

\begin{lemma}[Weighted estimate in one direction]\label{lem-direction}
In Section~\ref{def-square} every input of mass $m$ with at most $N$ frequencies satisfies, for
each direction $V$,
\begin{equation}
 \delta\sum_{j=0}^{J-1}\int_G A_{j+1}^{\delta-1}|D_{j,V}|^2
 \le c_\delta K_N m^q .
\end{equation}
\end{lemma}
The idea is as follows. Grouping the cross terms of one direction into rows, Fourier support
considerations and the row weights give a square estimate for $D_{j,V}$; Lemma~\ref{lem-resolvent}
converts it into an estimate with the singular weight $A_{j+1}^{\delta-1}$; inside one row the cross
terms are orthogonal, which reduces matters to a single row; and a rescaling turns a row into a
family of the type in Definition~\ref{def-sq-KN}.
\begin{proof}
The case $m=0$ is immediate, so let $m>0$, and use the rows and weights of
Lemma~\ref{lem-probability}.

\par\medskip\noindent\textbf{Step 1: notation for one depth.}\quad Fix a depth $j$, set $P=3^j$,
and write
\begin{equation}
 a_i=\sum_{h\in i}|F_h|^2,\qquad
 d_i=\sum_{\substack{h,h'\in i\\h\ne h'}}F_h\overline{F_{h'}},
 \qquad A=\sum_i a_i=A_{j+1},\qquad D=\sum_i d_i=D_{j,V}.
\end{equation}
The identity $D=D_{j,V}$ holds because two children of one parent interact in the direction $V$
exactly when they lie in the same row. Rows of zero mass may be omitted.

\par\medskip\noindent\textbf{Step 2: a square estimate from Fourier supports.}\quad We claim that
for any bounded measurable scalar functions $b_i$ of one real variable,
\begin{equation}\label{eq:sq-dir-square}
 \int_G\left|\sum_i b_i(a_i)d_i\right|^2
 \le\sum_i W_i^{-1}\int_G |b_i(a_i)d_i|^2.
\end{equation}
We use Fourier characters $e(\xi\cdot x-\tau t)$. Each summand belonging to a row inside a parent
$r$ has Fourier support in
\begin{equation}\label{eq:sq-dir-support}
 P\mid \xi,\qquad (\xi/P)\bmod3\in V\setminus\{0\},
 \qquad \tau\equiv 2r\cdot\xi\pmod {P^2}.
\end{equation}
To see this, note first that each child has a fixed residue modulo $3P$, so under a spatial
translation by $\ell/(3P)$ with $\ell$ integral its modulus is invariant and a product of two
distinct children in the row is multiplied by the character of their difference; this gives the
first two conditions. Next, the shift of $(x,t)$ by $(2r,1)/P^2$ multiplies all child waves of the
parent by the same phase $e(|r|^2/P^2)$, since
\begin{equation}
 2r\cdot k-|k|^2=|r|^2-|k-r|^2
\end{equation}
and $|k-r|^2$ is divisible by $P^2$; this gives the third condition. Both invariances survive the
multiplication by $b_i(a_i)$, and translating the Fourier integral gives the support statements
even for merely measurable bounded multipliers.

At a contributing frequency we therefore have $P\mid\tau$, and the contributing rows satisfy the
line condition of Lemma~\ref{lem-probability} with normal $d=\xi/P$ and right-hand side
$b=(\tau/P)/2$ modulo $P$; here two is invertible modulo $P$, and for $P=1$ there is no constraint
on the single parent. We apply the weighted Cauchy--Schwarz inequality at each frequency, using the
line bound $\sum W_i\le1$, and then Parseval's identity. This proves \eqref{eq:sq-dir-square}.

\par\medskip\noindent\textbf{Step 3: the singular weight.}\quad We apply
Lemma~\ref{lem-resolvent} with each $K_i$ the unit point mass at zero, $\Omega=G$, and density
$S=A=A_{j+1}$. A row has three children, so $|d_i|\le 2a_i$ by the Cauchy--Schwarz inequality. The
masses of the measures, the density constant and the constant in \eqref{eq:sq-dir-square} are all
equal to one, that is, $\alpha=\beta=\kappa=1$. Since $q-2=\delta-1$, we obtain
\begin{equation}\label{eq:sq-dir-weighted}
 \int_G A^{\delta-1}|D|^2\le
 \sum_i W_i^{-\delta}\int_G a_i^{\delta-1}|d_i|^2.
\end{equation}

\par\medskip\noindent\textbf{Step 4: orthogonality within a row.}\quad Inside one row the ordered
products $F_h\overline{F_{h'}}$ are mutually orthogonal, even with the weight $a_i^{\delta-1}$. To
see this, write $k=r+Pn$ and let $u=n\bmod3$ label the child. The labels in the row form an affine
line parallel to $V$. Products with different ordered differences are distinguished by spatial
translations by thirds of $1/P$. For a fixed nonzero difference $v'=u-u'$ we use the further shift
of $(x,t)$ by $(2r,1)/(3P^2)$. On each child it gives the common phase $e(|r|^2/(3P^2))$ times
$e(-|u|^2/3)$, while the moduli and the weight are invariant. The energy difference
$2u\cdot v'-|v'|^2$ takes distinct values modulo three as $u$ ranges along the line, since
$|v'|^2\ne0$ modulo three. This separates the products with the same difference, and the
orthogonality follows by translation invariance. All weighted products in the expansion are
absolutely integrable, since their moduli are bounded by $a_i^{1+\delta}$ after including the
weight.

By this orthogonality and the first part of Lemma~\ref{lem-gap},
\begin{equation}\label{eq:sq-dir-row}
 \delta\int_G a_i^{\delta-1}|d_i|^2
 =\delta\int_G a_i^{\delta-1}
   \sum_{\substack{h,h'\in i\\h\ne h'}}|F_h|^2 |F_{h'}|^2
 \le c_\delta\int_G\Phi((|F_h|^2)_{h\in i})
 \le c_\delta K_N\Phi((m_h)_{h\in i}).
\end{equation}

\par\medskip\noindent\textbf{Step 5: rescaling a row.}\quad The last inequality in
\eqref{eq:sq-dir-row} uses the change of variables $(x,t)\mapsto(P(x-2rt),P^2t)$. It preserves the
Haar distribution, being the composition of the shear $(x,t)\mapsto(x-2rt,t)$, which is an
automorphism of $G$ since $2r$ is integral, with the surjective endomorphism $(x,t)\mapsto
(Px,P^2t)$; both preserve Haar measure. After removing the common phase, the children of the row
become extensions in the variable $n$, with distinct collinear first residues and unchanged masses
and numbers of frequencies. This is precisely the class of Definition~\ref{def-sq-KN}. If fewer
than two children have positive mass, both sides of \eqref{eq:sq-dir-row} vanish.

\par\medskip\noindent\textbf{Step 6: summation.}\quad Combining \eqref{eq:sq-dir-weighted} and
\eqref{eq:sq-dir-row}, summing over $j$ and using the second assertion of
Lemma~\ref{lem-probability} proves the lemma.
\end{proof}

\subsection{Conditional averaging and the conclusion}
We now run the descent of the residue tree for a collinear family of inputs simultaneously. The
natural move is to average over translations by digits $(a,b)/(3P)$ and use the Jensen-type part
of Lemma~\ref{lem-gap}. The difficulty is that the inputs are not independent under these
translations, so we first explain which direction survives.

\textbf{Heuristic.} Let the first residues of the inputs be $r_*+b_iw$ with distinct $b_i\in
\mathbb F_3$, and let $V$ be the direction perpendicular to $w$. A translation by digits shifts the
squared modulus of input $i$ through a linear form in the digits that depends on $b_i$. In the
direction $w$ these forms have different slopes, so averaging there decorrelates the inputs. In the
perpendicular direction $V$, by contrast, all inputs see the \emph{same} coordinate, which we call
$z$. We therefore condition on $z$: given $z$ the inputs are pairwise independent, the Jensen-type
inequality applies, and the conditional means retain exactly the cross terms in the direction
$V$. This is why only the single direction $V$ appears on the right of the next lemma, and why
Lemma~\ref{lem-direction} is needed for one direction at a time.

\begin{lemma}[A conditional estimate for collinear residues]\label{lem-fibre}
In Section~\ref{def-square} consider inputs as in the supremum for $K_N$. Write $A_{i,j}$ and
$D_{i,j,V}$ for the quantities of each input separately, and $p_i=m_i/\sum_k m_k$. Let $V$ be the
direction perpendicular modulo three to the affine line of their first residues. Then for $j\ge1$,
\begin{equation}
 \begin{aligned}
 &\int_G\Phi((A_{i,j})_i)-\int_G\Phi((A_{i,j+1})_i)\\
 &\qquad\le\delta\sum_i (p_i^{-\delta}-1)
              \int_G A_{i,j+1}^{\delta-1}|D_{i,j,V}|^2 .
 \end{aligned}
\end{equation}
\end{lemma}
\begin{proof}
\par\medskip\noindent\textbf{Step 1: random digit translations.}\quad Write the distinct first
residues as $r_i^0=r_*+b_i w$ with distinct $b_i\in\mathbb F_3$ and $w\ne0$. The perpendicular
direction $V$ is spanned by $(-w_2,w_1)$. It differs from the span of $w$, because
$|w|^2\not\equiv0$ modulo three, so $(-w_2,w_1)$ and $w$ form a basis of $\mathbb F_3^2$.

Fix a base point and $P=3^j$. We translate $(x,t)$ by $(\eta,\theta)/(3P)$, where $\eta\in\mathbb F_3^2$ and
$\theta\in\mathbb F_3$ are uniform random digits with fixed representatives, and denote by $U_i$ the
translated value of $A_{i,j}$. Inside a parent every frequency difference has the form $Pd$ with
$d$ integral, and the corresponding energy difference is $2Pr_i^0\cdot d$ modulo $3P$, since
$3\mid P$. Consequently a cross term with difference $Pd$ is multiplied by
$e(d\cdot(\eta-2r_i^0\theta)/3)$, and $U_i$ depends on the digits only through $\eta-2r_i^0\theta$ modulo three.
All the next squares $A_{i,j+1}$ are invariant.

\par\medskip\noindent\textbf{Step 2: conditional pairwise independence.}\quad Let $v$ span $V$.
The coordinates
\begin{equation}
 z=v\cdot(\eta-2r_*\theta),\qquad u=w\cdot(\eta-2r_*\theta),\qquad \theta
\end{equation}
are independent uniform digits, because $v,w$ are nonzero perpendicular vectors in the anisotropic
plane $\mathbb F_3^2$. Since $\eta-2r_i^0\theta=(\eta-2r_*\theta)-2b_i\theta w$, conditionally on $z$ the remaining
dependence of $U_i$ is through $u-2b_i|w|^2\theta$. Any two of these linear forms in $(u,\theta)$ are
independent, since their slopes differ. Thus the $U_i$ are pairwise independent conditionally on
$z$. Only this pairwise assertion is needed.

\par\medskip\noindent\textbf{Step 3: conditional means.}\quad Averaging over $u$ kills a cross term
with difference $Pd$ unless $d\bmod3\in V$, because otherwise $d\cdot(\eta-2r_i^0\theta)$ depends on $u$
nontrivially. The zero difference contributes $A_{i,j+1}$. Consequently
\begin{equation}
 \mathbb E(U_i\mid z)=A_{i,j+1}+Y_i(z),
 \qquad \mathbb E_z Y_i=0 ,
\end{equation}
where $Y_i(z)$ is exactly the translate of $D_{i,j,V}$, and depends only on $z$. If $A_{i,j+1}=0$,
every child wave of input $i$ vanishes on the grid, so $U_i=Y_i=0$ there.

\par\medskip\noindent\textbf{Step 4: conclusion.}\quad We apply the third part of
Lemma~\ref{lem-gap} conditionally on $z$, and then its second part with $x_i=A_{i,j+1}$,
$y_i=x_i+Y_i(z)$ and the fixed weights $p_i$. Averaging over $z$ eliminates the linear term.
Finally we integrate over the base point. Haar invariance removes the digit translations from
$\Phi(U)$ and from the weighted squares of the translated differences, which proves the assertion.
\end{proof}

\begin{theorem}[The mixed moment]\label{thm-mixed}
With Section~\ref{def-square} one has $K_N\le(5-\delta)/(1-\delta)$ for every $N$.
\end{theorem}
\begin{proof}
Take any family as in Definition~\ref{def-sq-KN} and a common separating depth $J\ge2$ for all inputs. Since each
input lies in one residue class modulo three, $A_{i,1}=|Fa_i|^2$, and $A_{i,J}=m_i$ by
\eqref{eq:sq-terminal}. We sum Lemma~\ref{lem-fibre} over $1\le j\le J-1$. The weights
$p_i^{-\delta}-1$ are nonnegative. The terms $D_{i,0,V}$ at depth zero vanish, again because each
input lives in a single residue modulo three, so including depth zero in the sums of
Lemma~\ref{lem-direction} costs nothing. Applying that lemma to each input gives
\begin{equation}
 \int_G\Phi((|Fa_i|^2)_i)
 \le\Phi((m_i)_i)+c_\delta K_N\sum_i(p_i^{-\delta}-1)m_i^q .
\end{equation}
Since $q-\delta=1$ and $p_i=m_i/\sum_k m_k$, the last sum equals $\Phi((m_i)_i)$. Dividing by the
positive gap and taking the supremum gives $K_N\le1+c_\delta K_N$. The a priori bound
\eqref{eq:sq-apriori} shows that $K_N$ is finite, so we may absorb, and $K_N\le(1-c_\delta)^{-1}
=(5-\delta)/(1-\delta)$.
\end{proof}

\begin{proof}[Proof of Theorem~\ref{thm-square}]
The case $p=2$ is Parseval's identity, so let $2<p<4$. We set $\delta=(p-2)/2\in(0,1)$, so that
$q=p/2$ in Section~\ref{def-square}, and we take $a$ with finite support of at most $N$
frequencies.

\par\medskip\noindent\textbf{Step 1: one level of the descent.}\quad Fix $j\ge0$ and $P=3^j$. We
average over the spatial shifts by $a'/(3P)$, $a'\in\mathbb F_3^2$, without any time shift.
Conditionally on the base point, $A_{j+1}$ is invariant, and the translated $A_j$ has mean
$A_{j+1}$, because each nonzero difference character has vanishing average. Different directions
carry disjoint sets of nonzero characters, so by \eqref{eq:sq-telescope} the mean square of the
translated difference $A_j-A_{j+1}$ is the sum of the mean squares of the four translated
$D_{j,V}$. We now use the inequality
\begin{equation}
 y^q-x^q-qx^{q-1}(y-x)\le\delta x^{\delta-1}(y-x)^2\qquad(y\ge0,\ x>0),
\end{equation}
which follows from $(y/x)^q\le(1-\delta)(y/x)+\delta(y/x)^2$, with the translated $A_j$ in place of
$y$ and $A_{j+1}$ in place of $x$. Where $A_{j+1}=0$ all child waves vanish throughout the grid. Averaging
kills the linear term, and integrating over the base point gives
\begin{equation}
 \int_GA_j^q\le\int_GA_{j+1}^q+\delta\sum_V\int_GA_{j+1}^{\delta-1}|D_{j,V}|^2 .
\end{equation}

\par\medskip\noindent\textbf{Step 2: summation.}\quad We sum over $0\le j\le J-1$. Since
$A_0=|Fa|^2$ and $A_J=m$ by \eqref{eq:sq-terminal}, Lemma~\ref{lem-direction} applied to each of
the four directions gives
\begin{equation}
 \int_G|Fa|^{2q}\le m^q+
 \delta\sum_V\sum_{j<J}\int_G A_{j+1}^{\delta-1}|D_{j,V}|^2
 \le (1+4 c_\delta K_N)m^q .
\end{equation}
By Theorem~\ref{thm-mixed} the factor is at most $1+16/(1-\delta)=1+32/(4-p)$. This constant is
independent of the support.

\par\medskip\noindent\textbf{Step 3: general data.}\quad We apply the same estimate to
differences of finite truncations, which therefore converge in $L^p$. The limit agrees with the
$L^2$ extension by orthogonality and the probability normalization.
\end{proof}

\subsection{Dependence on the exponent}
The power of $4-p$ in Theorem~\ref{thm-square} has the correct order for the moment. This follows
from the classical box example for the fourth moment, recorded for instance in \cite[(1.1)]{HK}.
We include the count to keep track of the normalization as $p$ varies. Heuristically, the square
box of side $R$ has a fourth moment of size $\log R$, coming from rectangles in the box at all
dyadic scales, and the sup norm bound lets us pass from the fourth moment to the $p$-th moment at
the cost $R^{p-4}$, which is harmless once $\log R\approx(4-p)^{-1}$.
\begin{proposition}[Growth of the square-torus moment constant]\label{prp-growth}
With $E_2$ as in \eqref{eq:ext}, for $3\le p<4$ one has
\begin{equation}
 \sup_{\|a\|_{\ell^2}=1}\int_{\mathbb T_1^3}|E_2a|^p
 \sim \frac{1}{4-p},
\end{equation}
where both comparison constants are absolute.
\end{proposition}
\begin{proof}
The upper bound follows from Theorem~\ref{thm-square}, since $1+32/(4-p)\le 33/(4-p)$ for
$p\ge3$. For the lower bound fix an integer $R\ge64$
and let $a$ be equal to $(2R+1)^{-1}$ on the integer points of $[-R,R]^2$ and zero elsewhere. It
has unit square norm. Write $u=E_2a$.

\par\medskip\noindent\textbf{Step 1: the fourth moment.}\quad We recall the rectangle count giving
$\int |u|^4\gtrsim\log R$. Fix a power of two $1\le H\le R/8$. There are $\gtrsim H^2$ primitive
vectors $v$ with positive integer coordinates and $H/2<\|v\|_\infty\le H$. Indeed, counting common
divisors, the nonprimitive pairs in $[1,H]^2$ number at most $H^2\sum_{k\ge2}k^{-2}$. Removing also
the inner square leaves at least $(1-\sum_{k\ge2}k^{-2}-1/4)H^2$ pairs, and this coefficient is
positive since $\sum_{k\ge2} k^{-2}<1/4+\int_2^\infty x^{-2}dx$.

Take any integer point $z\in[-R/2,R/2]^2$, and let $b=lv$ and $c=j(-v_2,v_1)$ with integers $1\le
l,j\le R/(4H)$. All four vertices $z,z+b+c,z+b,z+c$ belong to the box. The first pair and the last
pair have equal sums and equal sums of squares, since $b\cdot c=0$. These ordered quadruples are
distinct as the parameters vary, because the quadruple determines $z$, its first vertex, and
$b$ and $c$, the differences of the third and fourth vertices from $z$; then $b$ determines its
primitive direction $v$, its multiplier $l$ and the scale $H$, and $c$ determines $j$. By character orthogonality all terms surviving the expansion of the fourth moment have
the positive weight $(2R+1)^{-4}$. Each scale therefore contributes at least a constant times
$R^{-4}R^2H^2(R/H)^2$, and summing over the $\gtrsim\log R$ scales gives the claimed logarithm.

\par\medskip\noindent\textbf{Step 2: passing to the $p$-th moment.}\quad Since $\|u\|_\infty\le
2R+1$,
\begin{equation}
 \int |u|^p \ge (2R+1)^{p-4}\int |u|^4 .
\end{equation}
We choose $R=\lceil\exp(5/(4-p))\rceil$. Then $(4-p)\log(2R+1)$ is bounded above by an absolute
constant and $\log R\ge5/(4-p)$, which proves the lower bound.
\end{proof}

\section{Heat flow and multilinear reduction in higher dimensions}\label{sec:heat}

In this section and the next we prove Theorem~\ref{thm-realform}. This is the periodic input
for Theorem~\ref{thm-vwave} when $n\ge3$, where the diagonal case $m=n$ requires the exponent
$2+2/n$ itself. The main idea is to run a multilinear heat flow on the squared moduli of the
waves, in the spirit of the heat-flow proof of the Loomis--Whitney and Brascamp--Lieb
inequalities. At the exponent $p_*=2+2/d$ this flow is monotone when every wave has its own
\emph{normal direction}, that is, a coordinate along which its modulus is essentially constant.
In general we only know a few such normals. We show that the failure of monotonicity
selects a frequency difference in a direction complementary to the known normals, and that
this difference can be converted into one more normal. An induction on the number of normals,
which we call the rank, then reduces everything to the full-rank case.

The use of Gaussian evolution to analyze transverse products is motivated by Bennett, Carbery
and Tao \cite[Section~3, in particular Proposition~3.1]{BCT}. For heat-flow proofs of
Brascamp--Lieb inequalities see also Carlen, Lieb and Loss \cite[Section~3]{CLL} and Bennett,
Carbery, Christ and Tao \cite[Sections~2 and~8]{BCCT}. A related use of modified local energies
and approximate monotonicity in Euclidean multilinear restriction away from the endpoint appears
in Tao \cite[discussion of (1.22)]{TaoMulti}. The new feature here is that we evolve squared
moduli of periodic waves whose normals are only approximately known.

\par\medskip\noindent\textbf{Roadmap.}\quad In Section~\ref{heat1} we set up the induction.
We introduce, for each rank $1\le r\le n=d+1$, a quantity $M_r(\rho)$ measuring the worst
$r$-linear mixed moment of waves with $r$ approximately known normals, and we show that
$M_1(\rho)$ is the constant $K$ we want to bound. Theorem~\ref{thm-realform} then follows from
two inequalities:
\begin{itemize}
\item the \emph{lower-rank recursion} (Proposition~\ref{prop-heat-recursion}), which bounds
$M_r$ by $C+\tau K+C_\tau M_{r+1}$ for $r<n$;
\item the \emph{top-rank estimate} (Proposition~\ref{prop-heat-top}), which bounds $M_n$ by
$C_\tau+\tau K$.
\end{itemize}
The recursion is proved in Sections~\ref{heat2}--\ref{heat8}, as follows.
\begin{itemize}
\item Section~\ref{heat2}: the heat flow at rank $r$ is monotone up to an error supported where
all $r$ waves oscillate comparably in some direction $v$ complementary to the known normals.
\item Section~\ref{heat3}: on that exceptional set, some wave has a nonzero oscillation that a
fixed finite list of Fourier multipliers detects.
\item Section~\ref{heat4}: the cost of the exceptional set is reduced to a weighted square
function of these multipliers, summed over all heat scales.
\item Section~\ref{heat5}: the frequency pairs responsible for the oscillation are organized
into mass layers, which control their overlap.
\item Section~\ref{heat6}: Fourier localization and Lemma~\ref{lem-resolvent} bound the weighted
square function; thin layers and large values are discarded.
\item Section~\ref{heat7}: each remaining pair supplies a new normal, so the remaining part is
an $(r+1)$-linear moment of rank $r+1$.
\item Section~\ref{heat8}: the remaining pairs are summed against $M_{r+1}$.
\end{itemize}
The top-rank estimate is Lemma~\ref{lem-topheat} in Section~\ref{sec:top}, and the choice of
all parameters is collected in Section~\ref{heat9}.

\subsection{Setup and plan of the argument}\label{heat1}

\par\medskip\noindent\textbf{Conventions.}\quad Within this proof $n=d+1$ counts space and time
together, and we put
\begin{equation}\label{eq:heat-pstar}
 p_*=\frac{2n}{n-1}=2+\frac2d,\qquad q=\frac p2 .
\end{equation}
Initially we allow $p_*\le p\le p_*+1/(4n^2)$. Recall that $d\ge2$, so $n\ge3$; in particular
$p<4$ and $1<q<2$ on this interval. The ambient spatial variable $x$ ranges over
$n$ dimensions, including the periodic evolution coordinate; the letter $t$ always denotes the
auxiliary heat time. We use the Fourier phase $2\pi i x\cdot z$. All means below are normalized
over a period box for finitely many rational frequencies. The period box can always be taken to
have a positive integral side length clearing the denominators; two such choices have a common
multiple and give the same mean by subdivision. For integrable convolution kernels acting on the
periodically extended fields we use the Euclidean Fourier transform. Constants may depend on $n$
and on the fixed tolerances specified below. Unless the interval of exponents is explicitly
reduced, all estimates are uniform in the support size and in this interval of exponents.

We first fix the objects on which the induction runs.

\begin{definition}[Waves and their mass]\label{def-heat-wave}
A \emph{family}, or \emph{wave}, is a finite vector of scalar exponential sums with rational
frequencies. Within a scalar component the frequencies $z$ are distinct. The \emph{mass} of a
wave is the sum of the squared moduli of all its coefficients, in all components, and its value
at a point is measured in the pointwise Euclidean norm $|F|$.
\end{definition}

\begin{definition}[The constant $K$ and the scalar hypothesis]\label{def-heat-K}
Fix a positive integer $N$. Let $K$ be the supremum of the integral in
Theorem~\ref{thm-realform} over all rational symmetric positive definite $d\times d$ matrices $D$
and all positive integers $L$ with $LD$ integral (the normalized integral does not depend on $L$), and over all unit
inputs supported on at most $N$ frequencies. Thus $1\le K\le N^{p/2}$. We say that a wave satisfies the \emph{scalar
hypothesis} if, on the frequency set of any one of its scalar components, every choice of
coefficients yields a scalar wave $f$ of mass $m$ with
\begin{equation}\label{eq:heat-scalar}
 \int|f|^p\le K m^{q}.
\end{equation}
\end{definition}

The scalar hypothesis is designed to be stable under all the operations we perform.

\begin{lemma}[Stability of the scalar hypothesis]\label{lem-heat-stable}
The scalar hypothesis is inherited under restrictions of the frequency sets, duplications of
components, common nonsingular rational linear transformations of frequencies, and separate
translations of the frequencies of each scalar component. Moreover:
\begin{enumerate}
\item[(i)] (Vector moment bound.) A wave $F$ of mass $m$ satisfying the scalar hypothesis obeys
$\int|F|^p\le Km^q$.
\item[(ii)] (Vectorization.) A positive finite average, integral or countable sum of finite total
mass of squared moduli of scalar waves on a fixed finite frequency set is the squared norm of a
vector wave on the same frequency set; its mass is the trace of the associated Gram matrix. If this
frequency set lies in the frequency set of one scalar component of a wave satisfying the scalar
hypothesis, then the vector wave satisfies the scalar hypothesis.
\end{enumerate}
\end{lemma}
\begin{proof}
Translations of a single component only introduce phases, and common rational linear changes
preserve means of products of vector norms: we clear denominators and use the surjective
integral endomorphisms of the torus, which preserve Haar probability. Restrictions and
duplications are immediate. For (i) we use the triangle inequality in $L^q$ for the sum of the
squared moduli of the components, which gives $\||F|^2\|_{L^q}\le K^{1/q}\sum_c m_c$. For (ii),
the positive semidefinite Gram matrix of the coefficient functions on the finite frequency set
admits an exact finite factorization, and its trace is the mass when the coefficients are
included in that matrix. The last assertion of (ii) follows by restriction, since every
component of the vector wave has its frequencies in the given set.
\end{proof}

In particular we may vectorize translations, or any other auxiliary square integrals, whenever
they act independently inside each scalar component.

\par\medskip\noindent\textbf{Approximate normals.}\quad To motivate the next definition,
consider the solution $\sum_k a_ke(k\cdot x-k^tDk\,t)$ of Theorem~\ref{thm-realform}. Its
space-time frequencies $z=(-k^tDk,k)$ lie on a paraboloid, and two frequencies $z,z'$ satisfy a
quadratic relation of the form $(e_1+2g)\cdot\Delta z+\Delta z^tB\Delta z=0$ with $g$ a ``label''
recording the slope of the paraboloid at $z$. Heuristically, $e_1+2g$ is a normal direction
along which the modulus of the wave is nearly constant at the scale of the inverse square of the
frequency diameter, much longer than the inverse diameter. The definition below records $r$ waves with $r$ approximate normals close to
the first $r$ coordinate directions.

\begin{definition}[Admissible systems of rank $r$]\label{def-heat-admissible}
Let $1\le r\le n$, let $W$ be the span of the first $r$ coordinates and $V$ that of the remaining
ones, and let $\rho>0$. An \emph{admissible system of rank $r$ with tolerance $\rho$} consists of
$r$ waves $F_1,\dots,F_r$ satisfying the scalar hypothesis, a common symmetric rational block
diagonal matrix $B$ (with blocks $W$ and $V$), positive rational numbers $C_i\le1$, and rational
labels $g$ attached to the terms, such that
\begin{equation}\label{eq:heat-adm-bounds}
 \|B_W\|\le\rho,\qquad \tfrac12 I\le B_V\le2I,\qquad |g|\le\rho,
 \qquad |\Delta z|\le\rho
\end{equation}
within every component of every wave (the bound on $g$ is absolute), and
\begin{equation}\label{eq:heat-adm-law}
 \Delta g=B\Delta z,\qquad
 (e_i+2C_i g)\cdot\Delta z+C_i \Delta z^t B\Delta z=0
\end{equation}
for any two terms of one component of $F_i$. Here differences are second minus first and $g$ is
the label of the first term. Different ranks may use different tolerances.
\end{definition}

\begin{definition}[The rank-$r$ constant]\label{def-heat-Mr}
Let $M_r(\rho)$ be the supremum of
\begin{equation}\label{eq:heat-Mr}
 \int\prod_{i=1}^r |F_i|^{p/r}
\end{equation}
over admissible systems of rank $r$ with tolerance $\rho$ in which each wave has mass one.
\end{definition}

By the vector moment bound and H\"older's inequality, $M_r(\rho)\le K$. At rank one there is no
loss at all.

\begin{lemma}[Rank one]\label{lem-heat-rankone}
For every $\rho>0$ we have $M_1(\rho)=K$.
\end{lemma}
\begin{proof}
It remains to show $M_1(\rho)\ge K$. Fix a matrix $D$ as in Theorem~\ref{thm-realform} and a finite example. We choose a
rational invertible matrix $T$ with $\tfrac12 I\le D_0=T^{-t}DT^{-1}\le2I$; such a matrix is
obtained by approximating the positive square root of $D$ by rational matrices, without any
condition number constraint. For a sufficiently large integer $A$, depending on the finite
example, we write
\begin{equation}
 z=(-k^t Dk/A^2,Tk/A),\qquad g=(0,D_0 Tk/A),\qquad
 B=\operatorname{diag}(0,D_0),\qquad C_1=1.
\end{equation}
Since $k^t Dk=(Tk)^t D_0(Tk)$, subtraction gives the relations \eqref{eq:heat-adm-law}, and for
$A$ large the bounds \eqref{eq:heat-adm-bounds} hold for any prescribed tolerance. No estimate
depends on $A$ or $T$. The scalar hypothesis holds by invariance of the mean
(Lemma~\ref{lem-heat-stable}): the spatial and temporal period box may first be repeated to a
common integral side length clearing denominators, and the linear map on the original
frequencies is rational and invertible.
\end{proof}

\par\medskip\noindent\textbf{The two inequalities.}\quad We shall choose fixed tolerances
$\rho_n,\rho_{n-1},\ldots,\rho_1>0$, in that order. The proof of Theorem~\ref{thm-realform}
rests on the following two statements.

\begin{proposition}[Lower-rank recursion]\label{prop-heat-recursion}
For each $1\le r<n$ there is a tolerance $\rho_r>0$, chosen after $\rho_{r+1}$, with the
following property. For every $\tau>0$,
\begin{equation}\label{eq:heat-recursion}
 M_r(\rho_r)\le C+\tau K+C_{\tau} M_{r+1}(\rho_{r+1})
\end{equation}
for all $p_*\le p\le p_*+1/(4n^2)$. The constants may depend on $n$ and on the chosen
tolerances, and $C_\tau$ also on $\tau$.
\end{proposition}

\begin{proposition}[Top-rank estimate]\label{prop-heat-top}
There is a tolerance $\rho_n>0$ such that for each $\tau>0$ there are $c_\tau>0$ and
$C_\tau<\infty$ with
\begin{equation}\label{eq:heat-top}
 M_n(\rho_n)\le C_\tau+\tau K\qquad
 (p_*\le p\le p_*+c_\tau).
\end{equation}
\end{proposition}

\begin{proof}[Proof of Proposition~\ref{prop-heat-top}, assuming Lemma~\ref{lem-topheat}]
We take $\rho_n=\min(1,\rho_*)$ with the tolerance $\rho_*$ of Lemma~\ref{lem-topheat}. At full
rank the matrix bound and both term bounds in \eqref{eq:heat-adm-bounds} give the geometric
hypotheses of that lemma, the rational means and the scalar hypothesis agree, and
$1/(4n^2)\le1/8$. Lemma~\ref{lem-topheat} therefore gives \eqref{eq:heat-top} for the full-rank
supremum.
\end{proof}

\begin{remark}
The allowed interval of exponents in Proposition~\ref{prop-heat-top} depends on the final error
budget $\tau$. This is harmless, because the lower-rank constants in
Proposition~\ref{prop-heat-recursion} hold on the whole initial interval. Substituting the
inequalities in increasing order of rank and choosing each $\tau$ small gives $K\le C_d+K/2$;
see Section~\ref{heat9}. Proposition~\ref{prop-heat-recursion} occupies the rest of this section.
\end{remark}

\subsection{Heat flow at lower ranks}\label{heat2}

Fix $1\le r<n$, and take the tolerance $\rho=\rho_r$ sufficiently small, as specified below. We
put
\begin{equation}\label{eq:heat-a}
 a=\frac qr=\frac p{2r}.
\end{equation}
Since $p<2r/(r-1)$ for $2\le r<n$ with a uniform strict margin on our interval of exponents, we
have
\begin{equation}\label{eq:heat-gap}
 (r-1)a<1
\end{equation}
uniformly in the entire range; this is trivially true at rank one.

\par\medskip\noindent\textbf{The model case.}\quad To motivate the argument, consider first the
(non-rigorous) model case in which every normal is exact: $g=0$ and $B=0$, so that by
\eqref{eq:heat-adm-law} each component of $F_i$ has frequencies with a common $i$-th
coordinate. Then $|F_i|^2$ does not depend on $x_i$. Let $f_i=P_t|F_i|^2$ be the Gaussian heat
evolutions and $\Phi=\prod_i f_i^a$. Since each $f_i$ solves the heat equation, a direct
computation gives
\begin{equation}\label{eq:heat-model}
 (\partial_t-\Delta)\Phi=-\Phi\sum_{j=1}^n
 \Big[\Big(a\sum_i X^{(j)}_i\Big)^2-a\sum_i \big(X^{(j)}_i\big)^2\Big],
 \qquad X^{(j)}_i=\partial_j\log f_i .
\end{equation}
In a direction $j\le r$ the entry $X^{(j)}_j$ vanishes, so at most $r-1$ entries are nonzero, and
Cauchy--Schwarz together with \eqref{eq:heat-gap} makes the bracket strictly negative unless all
entries vanish. If $r=n$ and $p\le p_*$, then $(n-1)a\le1$ and the same argument shows that the
bracket is nonpositive in every direction. Then $\int\Phi$ is nondecreasing in $t$, and comparing
$t=0$ with $t=\infty$ gives the Loomis--Whitney type bound $\int\prod_i|F_i|^{p/n}
\le\prod_i(\text{mass of }F_i)^{a}$. If $r<n$, then in a direction $v\in V$ all $r$
entries may be nonzero. The bracket is still negative if one entry is small compared with the
others, since we may omit it and use \eqref{eq:heat-gap}. Thus monotonicity can fail only where
all $r$ logarithmic derivatives in some direction $v\in V$ are comparable. This exceptional
region is the only source of error at rank $r$; it is treated in the remaining subsections.

\par\medskip\noindent\textbf{Tilted normals.}\quad In reality the normal of $F_i$ is
$e_i+2C_ig$, which is tilted by $O(\rho)$, so $\partial_i|F_i|^2$ does not vanish. However, the
relations \eqref{eq:heat-adm-law} give the exact identity
\begin{equation}\label{eq:heat-tilt}
 (z-z')_i=-C_i(g+g')\cdot(z-z')
\end{equation}
for two frequencies in one component. Thus $\partial_i|F_i|^2$ is a divergence of quantities
of the same size as $|F_i|^2$, with a small coefficient. To exploit this we need quadratic
expressions $H_{i\ell}$ whose Fourier coefficients carry the factor $(g+g')_\ell$; the products
of labels that arise force us to enlarge each wave by all monomials in the labels. We then add a
small correction to $\Phi$ which penalizes the gradients of $H_{i\ell}$.

We now make this rigorous.

\par\medskip\noindent\textbf{Step 1: the word expansion.}\quad Fix a small constant $\kappa$, to
be chosen independently of $\rho$. We extend each wave by duplicating each component with
coefficients multiplied by
\begin{equation}
 \prod_{\ell\in w}\frac{g_\ell}{\kappa}
\end{equation}
for all finite words $w$ in the coordinate indices, including the empty word. The extension
converges in squared mass, and uniformly as a vector wave, when $\rho/\kappa$ is small, since the
squared mass multiplier per term is at most the sum of the powers of $\rho^2/\kappa^2$. Finite
Gram factorization (Lemma~\ref{lem-heat-stable}(ii)) realizes the extended square norm by
finitely many components. We call the resulting vector $U_i$; the original norm is bounded
pointwise by $|U_i|$. Using \eqref{eq:heat-tilt} and deleting the first letter of a word, we
obtain real scalar quadratic forms $H_{i\ell}$ in the extended components with
\begin{equation}\label{eq:heat-div}
 \partial_i |U_i|^2=\kappa\sum_\ell\partial_\ell H_{i\ell},
 \qquad |H_{i\ell}|\le2 |U_i|^2.
\end{equation}
Explicitly, $H_{i\ell}$ is minus twice $C_i$ times the real inner product of the vector indexed
by $w$ with the vector indexed by the prefixed words $\ell w$. The identity and the inequality
remain true before or after Gram realization, storing the forms $H_{i\ell}$ as functions.

\par\medskip\noindent\textbf{Step 2: the corrected heat functional.}\quad We put
\begin{equation}
 f_i=P_t|U_i|^2,\qquad h_{i\ell}=P_t H_{i\ell},\qquad \Phi=\prod_i f_i^a ,
\end{equation}
where $P_t$ is the ordinary Gaussian heat flow with generator $\Delta$. Positive masses give
$f_i>0$ at positive $t$. We consider
\begin{equation}\label{eq:heat-Theta}
 \Theta=\Phi\Big(1-\eta_0\sum_{i,\ell}h_{i\ell}^2/f_i^2\Big),\qquad
 E=\int_0^\infty\!\int\Phi\sum_i|\nabla\log f_i|^2\,dx\,dt.
\end{equation}
We take $\eta_0$ small, in particular $\eta_0\le 1/(8rn)$, so that $\Phi/2\le\Theta\le\Phi$ by
\eqref{eq:heat-div}; then we take $\kappa$ small. Both choices are made after that of the constant
$c_{\rm ex}$ below, which depends only on $a$ and $r$; see Section~\ref{heat9} for the full order.

For a spatial derivative in the coordinate $j$ we set $X_i=\partial_j\log f_i$ and
$Y_{i\ell}=\partial_j h_{i\ell}/f_i$. For a function $\Psi$ of the fields $(f,h)$, which all solve
the heat equation, the \emph{Hessian} in the direction $j$ means $d^2\Psi(\partial_j(f,h),\partial_j(f,h))$,
so that $(\partial_t-\Delta)\Psi(f,h)$ is minus the sum of these Hessians over $j$. As in \eqref{eq:heat-model}, the Hessian of the
uncorrected $\Phi$ in this direction, divided by $\Phi$, is
\begin{equation}
 \Big(a\sum_i X_i\Big)^2-a\sum_i X_i^2 .
\end{equation}
\begin{itemize}
\item If $j\le r$, this is bounded by a negative constant times the sum of the squares $X_i^2$
with $i\ne j$, plus a constant times $X_j^2$, because $(r-1)a<1$. For $r=1$ the negative sum is
empty.
\item The correction term contributes to the Hessian at most
\begin{equation}
 -\eta_0\sum_{i,\ell} Y_{i\ell}^2+C\eta_0\sum_i X_i^2,
\end{equation}
by differentiation, the bounds on $h/f$, and absorption of mixed terms.
\end{itemize}
After summing over $j$, the exceptional squares $X_j^2$ with $j\le r$ are absorbed: by the
divergence identity \eqref{eq:heat-div} since $X^{(j)}_j=\kappa\sum_\ell Y^{(\ell)}_{j\ell}$, where
$Y^{(\ell)}$ denotes $Y$ taken in the direction $\ell$, we have
$(X^{(j)}_j)^2\le n\kappa^2\sum_\ell(Y^{(\ell)}_{j\ell})^2$, and $\kappa^2$ is small compared with
$\eta_0$. The terms $Y^{(\ell)}_{j\ell}$ for different $j$ are distinct, so, with $c_*>0$ the strict negativity constant from the two bullets (fixed before $\eta_0$ and $\kappa$), the $Y$-terms dominate
$(C+c_*)\sum_{j\le r}(X^{(j)}_j)^2$; in particular the directions $j\le r$ together contribute at
most $-c_*\sum_{j\le r}|X^{(j)}|^2$.
\begin{itemize}
\item If $j>r$, the same strict negativity holds unless every $|X_i|$ is bounded below by a fixed
small multiple $c_{\rm ex}$ of the Euclidean norm of $X=(X_i)_i$; otherwise we omit a small entry
and use $(r-1)a<1$.
\end{itemize}
The possibility that all entries have this lower bound is the only source of error. Here and
below we call a direction $v\in V$ \emph{exceptional} at a point if
$|X^{(v)}_i|\ge c_{\rm ex}|X^{(v)}|$ for every $i$, where $X^{(v)}=(X^{(v)}_i)_i$ is the vector
of logarithmic derivatives in the direction $v$.

\par\medskip\noindent\textbf{Step 3: the monotonicity inequality.}\quad We integrate the heat
identity for $\Theta$. The integral of its time derivative is the negative integral of the
summed Hessian. Its terminal value at infinite heat time is bounded by a constant, and its
initial value dominates a fixed positive multiple of the mixed moment \eqref{eq:heat-Mr}. With
\begin{equation}\label{eq:heat-Bv}
 D^2=t\sum_i|\nabla\log f_i|^2,\qquad
 \mathcal B_v=\{ \sqrt t\,|\partial_v\log f_i|\ge c D\text{ for every }i\},
\end{equation}
where $v$ ranges over the coordinate directions in $V$ (from now on $D$ denotes this normalized
gradient size, not the matrix of Theorem~\ref{thm-realform}), the resulting inequality is
\begin{equation}\label{eq:heat-mono}
 \int \Phi(0)+c_0 E
 \le C+C\sum_{v\in V}\int_{\mathcal B_v}\Phi D^2\,\frac{dx\,dt}t .
\end{equation}

To pass from the pointwise analysis to \eqref{eq:heat-mono} one small adjustment is needed. The
test above concerns the vector $X^{(v)}$ of a single coordinate direction $v$, whereas $D$
involves all directions: $D^2=t\sum_v|X^{(v)}|^2$, summed over all coordinate directions. We fix
a small $c'>0$ and, at a given point, call an exceptional direction \emph{large} if
$\sqrt t\,|X^{(v)}|\ge c'D$ and \emph{small} otherwise.
\begin{itemize}
\item If some exceptional direction is large, the point lies in $\mathcal B_v$ for that $v$, with
$c=c_{\rm ex}c'$, and the whole integrand there is at most $C\Phi D^2/t$. This is the term kept
on the right of \eqref{eq:heat-mono}.
\item Otherwise the small exceptional directions carry at most $nc'^2D^2/t$ of the squared
gradient and contribute at most $Cnc'^2\Phi D^2/t$ to the summed Hessian, while the remaining
directions carry at least $(1-nc'^2)D^2/t$ and contribute at most $-c_*(1-nc'^2)\Phi D^2/t$,
where $c_*>0$ is the strict negativity constant obtained in Step~2.
\end{itemize}
Choosing $c'$ small, depending only on $n$, $C$ and $c_*$, absorbs the former into half of the
latter. This also handles rank one.

\par\medskip\noindent\textbf{Step 4: justification.}\quad One can start the heat integrals at a
positive lower time and pass down to zero. For finite waves $E$ is finite, by the scalar
variation estimate of Lemma~\ref{lem-heat-variation} below with $0<\gamma<\min(a,1)$; indeed
$\Phi\le S^q(f_i/S)^\gamma$ for $S=\sum_l f_l$. In the heat inequality we absorb the harmless
comparison between $\Theta(0)$ and $\Phi(0)$ into the constants. Positivity at positive times
follows from the positive heat kernel. The initial value is taken by continuity, setting the
correction to zero where any input vanishes, which is consistent because $|h_{i\ell}|\le2 f_i$.

\begin{remark}
In the notation of \eqref{eq:heat-model}, the inequality \eqref{eq:heat-mono} says that the
mixed moment and the total energy $E$ are controlled by the energy on the sets $\mathcal B_v$,
where all $r$ waves vary at a comparable logarithmic rate in a direction $v\in V$. The rest of
the proof of Proposition~\ref{prop-heat-recursion} bounds this energy.
\end{remark}

\subsection{Detection by finitely many Fourier multipliers}\label{heat3}

On $\mathcal B_v$ every wave varies in the direction $v$. Heuristically, this means that some
$|U_i|^2$ has Fourier mass at frequencies $\xi$ with $|\xi\cdot v|\gtrsim t^{-1/2}$ and
$|\xi|\lesssim t^{-1/2}$. The point of this subsection is to make this quantitative with a
\emph{fixed finite} list of multipliers, independent of all frequency parameters. It is the analytic
replacement for the exact congruence directions available on the square torus
(Section~\ref{sec:square}).

\begin{proposition}[Detection]\label{prop-heat-detect}
Fix the rank $r$, the threshold $c$ in \eqref{eq:heat-Bv}, and an allowed fraction $\eta>0$.
There are constants $c_1,c_2,C_1>0$ and a finite list of Schwartz kernels $M$, whose Fourier
transforms are smooth and compactly supported in
\begin{equation}\label{eq:heat-detect-support}
 |\xi_V|>c_1,\qquad |\xi|<C_1 ,
\end{equation}
where $\xi_V$ is the orthogonal projection of $\xi$ to $V$, with the following property. For every admissible system, call a point \emph{good} if it
satisfies the bounds of Step~2 of the proof below, with constants depending on $\eta$; the points
of $\bigcup_v\mathcal B_v$ that are not good form a set of $\Phi D^2\,dx\,dt/t$-measure at most
$\eta E$. There is a subset of $\bigcup_v\mathcal B_v$ of
$\Phi D^2\,dx\,dt/t$-measure at most $\eta E$ outside of which, at every good point of
$\mathcal B_v$ with $D>0$, there are $i$ and a member $M$ of the list (depending on the point and
on $i$) with
\begin{equation}\label{eq:heat-detect}
 |M_t*|U_i|^2|\ \ge c_2 f_i D.
\end{equation}
Here $M_t(y)=t^{-n/2}M(y/\sqrt t)$ is the dilate of $M$ to spatial scale $\sqrt t$, so that
$\widehat{M_t}(\xi)=\widehat M(\sqrt t\,\xi)$. The constants and kernels depend only
on the dimension, the exponents, the threshold $c$, and $\eta$; they are independent of all
frequency parameters. Moreover, all good points satisfy $D\lesssim1$ and a common polynomial
upper bound for heat averages on larger balls; see \eqref{eq:heat-growth}.
\end{proposition}

The proof has three steps. First we show that the vector-valued quantity $G$ below varies little
in space and in heat time, in an averaged sense controlled by $E$. Then we discard the points at
which this control fails at some scale. Finally, a compactness argument shows that at the
remaining points the normalized densities cannot be annihilated by all multipliers in a large
finite list, because their limits would then be polynomials along $v$ with incompatible growth.

\begin{proof}
\par\medskip\noindent\textbf{Step 1: increment estimates.}\quad We write $e$ for the spatial
density $\Phi$ times the sum of the squared gradients of the logarithms $\log f_i$. Then
\begin{equation}
 |(\partial_t-\Delta)\Phi|\le C e .
\end{equation}
We introduce the vector $G$ whose first coordinate is $\sqrt \Phi$ and whose further coordinates
are $\sqrt \Phi\exp(iu\log f_i)$ for $0\le u\le 1$, with Lebesgue measure in $u$. Its squared norm
is a constant times $\Phi$ and its squared spatial gradient is bounded by $C e$. We claim that for
positive times $s$,
\begin{equation}\label{eq:heat-incr}
 \|G(2s)-G(s)\|_2^2\lesssim s\int e(s)+\int_{s/2}^{4s}\int e .
\end{equation}
To see this we first compare $\Phi (4s)$ and $\Phi (s)$. Duhamel's formula gives an $L^1$ error
from smoothing $\Phi (s)$ that is at most the integral of $C e$ between these times. The squared
$L^2$ cost of comparing the square root of the smoothed $\Phi (s)$ with $\sqrt \Phi (s)$ is at
most $C s$ times the integral of $e(s)$, by the triangle inequality in the heat kernel probability
space and the fundamental theorem of calculus for $\sqrt \Phi (s)$ under translations. This
proves the same comparison of the two true square roots.
\begin{itemize}
\item On the set where $\Phi (4s)>4\Phi (s)$, this cost dominates a fixed fraction of
$\Phi (4s)$. Each heat field satisfies $f_i(4s)\ge 4^{-n/2}f_i(s)$, and the analogous comparison
with $2s$ holds, so $\Phi (2s)$ is also controlled there.
\item On the complementary set all ratios $f_i(4s)/f_i(s)$ are bounded. Then on a cylinder of
radius $\sqrt s$ about the spatial point, with times between $3s/4$ and $2s$, every field is
comparable to its value at $(s,x)$. The upper bound is the Gaussian comparison with
$f_i(4s,x)$. For the lower bound we discard distances greater than a fixed large multiple of
$\sqrt s$ in the heat representation of $f_i(s,x)$, using the bounded ratio to $f_i(4s,x)$; the
remaining kernels are comparable.
\end{itemize}
On the smaller cylinder between $s$ and $2s$ at its center, the caloric interior bound gives
\begin{equation}
 \sup_{s\le s'\le2s}|\partial_{s'} f_i(s',x)|^2
 \lesssim s^{-1}\fint_{[3s/4,2s]\times B(x,\sqrt s)}
 |\nabla f_i|^2 .
\end{equation}
This follows by rescaling and applying the interior spatial derivative bound to each caloric
first derivative. Such a bound follows in turn by multiplying a solution by a smooth space-time
cutoff on a larger cylinder and applying the Gaussian representation, integrating by parts on the
cutoff derivatives, which are supported away from the smaller cylinder. We multiply by
$\Phi (s,x)/f_i(s,x)^2$, integrate in $x$, and use comparability and the bounded derivatives of
the phase factors in logarithmic coordinates; this gives \eqref{eq:heat-incr}. Periodic means
permit balls larger than a period, with multiplicity.

We integrate \eqref{eq:heat-incr} in $ds/s$, telescope over dyadic time ratios and translate in
space. For fixed $|w|\le R$ and $R\ge 1$ this gives
\begin{equation}\label{eq:heat-incr2}
 \int\|G(t,x+\sqrt t\,w)-G(t,x)\|^2\,\frac{dx\,dt}t
 \lesssim\log^2(2R) E.
\end{equation}
Indeed we go to a heat time comparable with $R^2t$ by dyadic steps, translate there at a cost
bounded by the spatial gradient estimate, and return to the original time. The same applies with
$t/2$ in place of $t$ in the first argument, and to the increments with no spatial translation at
dyadic time ratios $R^2$.

\par\medskip\noindent\textbf{Step 2: exclusion of exceptional scales.}\quad We apply Chebyshev's
inequality with the measure $\Phi D^2\,dx\,dt/t$ and a summable exceptional budget over all
dyadic $R$. Outside a set of arbitrarily small fraction of $E$, for every dyadic $R\ge1$ the averaged squared
increment divided by $\Phi (t,x)$ is bounded by
\begin{equation}
 C\log^4(2R)D(t,x)^2
\end{equation}
in each of the following four cases: (a) $w$ averaged over the ball of radius $R$, both points at
time $t$; (b) as in (a), with the shifted point at time $t/2$; (c) $w$ averaged over the segment
$w=sv$, $|s|\le R$, both points at time $t$; (d) as in (c), with the shifted point at time $t/2$. Outside a further such set we also have
\begin{equation}\label{eq:heat-growth}
 f_i(2^k t,x)\le C\,2^{Bk} f_i(t,x)\qquad(k\ge1).
\end{equation}

Let us give the details of the latter exclusion. On the event that \eqref{eq:heat-growth} fails
for one $k$, with $C$ and $B$ large, the ratio $\Lambda=\Phi(2^kt)/\Phi(t)$ is at least $C^a$ times a
positive exponential in $k$, by the lower Gaussian bounds on the other fields. Gaussian
differentiation gives
\begin{equation}
 D^2\lesssim 1+\sum_i \log^+(f_i(2t,x)/f_i(t,x))
 \lesssim 1+k+\log \Lambda
\end{equation}
on that event. For the first inequality we use the probability measure on $\mathbb R^n$ with
density $(4\pi t)^{-n/2}e^{-|y|^2/(4t)}|U_i(x-y)|^2/f_i(t,x)$. Denoting expectation by
$\mathbb E$, differentiation of the kernel and Jensen's inequality give
\begin{equation}
 t|\nabla\log f_i(t,x)|^2\le\mathbb E\frac{|y|^2}{4t}
 \le 2\log\mathbb E e^{|y|^2/(8t)}
 =2\log\left(2^{n/2}\frac{f_i(2t,x)}{f_i(t,x)}\right).
\end{equation}
The second inequality follows by comparing the fields at $2t$ and $2^kt$ and using the lower
bounds for the remaining ratios. We arrange $\Lambda\ge A 2^k$ on the failure set, with $A\ge4$
arbitrarily large. Then $1+k+\log \Lambda\lesssim \sqrt \Lambda$, and there
\begin{equation}
 \Phi(t,x)D^2\lesssim A^{-1/2}2^{-k/2}
 \left|\sqrt{\Phi(2^kt,x)}-\sqrt{\Phi(t,x)}\right|^2 .
\end{equation}
The integrated squared difference costs $O(k^2 E)$ by telescoping, and summation in $k$ together
with the choice of $A$ proves the exclusion. In particular $D$ is now bounded by a fixed
constant. The same upper bounds and the Gaussian comparison give polynomial growth in $|w|$ for
the normalized fields at $t/2$ and $t$. They also give a polynomial bound on the original density
averaged over a ball of radius $R\sqrt t$, normalized by $f_i(t,x)$.

\par\medskip\noindent\textbf{Step 3: compactness and detection.}\quad Suppose that no finite list
works. We use countably many dense tests in the spaces of smooth compactly supported multipliers
away from the hyperplane $\xi \cdot v=0$, including, for each test, the extra multiplier obtained
by multiplying its symbol by the half-time Gaussian symbol. We take a sequence of good points at
which the first $j$ tests, for every $i$, give ratios tending to zero after division by $f_i D$.
We omit $D=0$ throughout. In heat-scaled coordinates we put
\begin{equation}
 h_i(w)=\frac{f_i(t/2,x+\sqrt t\,w)/f_i(t,x)-1}{D}.
\end{equation}
The normalized fields have the polynomial bounds just obtained. Also, for any positive vector of
ratios $z$, the increment of $G$ divided by $\sqrt \Phi (t,x)$ controls a constant times
\begin{equation}
 \min(1,\max_i|\log z_i|).
\end{equation}
This follows from the first coordinate for radial changes, and from integration of the squared
phase difference over $u$ on the unit interval for angular changes. For a positive scalar $z$,
$|z-1|\le C(1+z)\min(1,|\log z|)$. Using this for each normalized field, its polynomial upper
bound, and the increment estimate divided by $D^2$, we see that $h_i$ is uniformly bounded in
$L^2$ on balls, with polynomial growth of those bounds, by the averaged increment estimate.

Passing to subsequences gives tempered limits with local weak $L^2$ convergence. Heating for
another half unit of time gives convergence of the normalized differences at time $t$, with all
derivatives, on compact subsets, by Gaussian decay. The tests vanish on the limits of $h_i$,
since the half-time heat multipliers are among the additional tests on the unsmoothed densities,
and the constant part pairs to zero. The local square bounds with polynomial growth make
convergence against every Schwartz test valid, by truncating its tails. Hence the limits after
heating, denoted by $H_i$, are polynomials along the direction $v$, since their Fourier
transforms are tempered distributions supported on $\xi \cdot v=0$. This last fact follows by
multiplying by a sufficiently high power of $\xi \cdot v$, which annihilates a distribution of
finite order supported there, by Taylor expansion and a cutoff to a shrinking strip.

At the origin every $H_i$ vanishes, and the absolute value of its derivative in the direction $v$
is at least $c$, by the definition of $\mathcal B_v$. We now reach a contradiction in two cases.
\begin{itemize}
\item If $D$ tends to zero, the limiting line increments of $G$ divided by $\sqrt\Phi D$ control
each $H_i$, by linearization of the phase. Thus the mean square of each $H_i$ on segments grows
at most like a fixed power of the logarithm, which is impossible for a nonconstant polynomial.
\item If $D$ tends to a positive number $D_0$, each polynomial $1+D_0 H_i$ is nonnegative on the
line and nonconstant, hence grows at both ends. Their product to the power $a$ grows at a
positive power on that line, contradicting the bound on the first coordinate of the increment of
$G$ there.
\end{itemize}
This argument only requires one detected family. The list can be subdivided into finitely many
small Fourier balls by a partition of unity. Shrinking or subdividing these balls does not affect
$\rho$, provided its choice only uses the outer and inner separation constants. Uniformity over a
compact interval of admissible $a$ follows by the same subsequence argument.
\end{proof}

\begin{remark}[On the compactness argument]\label{rem-heat-compact}
We make the logical structure of the preceding proof explicit.
\begin{enumerate}
\item[(i)] The negation used is the following: there is $\eta>0$ such that for every $j$ there is
an admissible system, with its quantities $f_i$, $D$, $E$ and the exceptional set under
consideration, for which the set of good points at which, for every $i$, all of the first $j$
tests (and their half-time heated versions) have ratio at most $1/j$ after division by $f_iD$
has $\Phi D^2\,dx\,dt/t$ measure at least $\eta E$; we pick one point from each such set.
\item[(ii)] The good-point conditions, namely the averaged increment bounds on balls and on the
segment $w=sv$ and the polynomial growth bounds, are imposed both at heat time $t/2$ and at time
$t$. The bounds at time $t/2$ give the compactness of the $h_i$; after the extra half unit of
heat flow the convergence is locally uniform with all derivatives, so the bounds at time $t$ on
the segment pass to the limits $H_i$.
\item[(iii)] The tests may be taken from a countable family of multipliers $\mu(\xi)$, smooth with
compact support in $\{|\xi\cdot v|>0\}$, which is dense in $C^\infty_c(\{\xi\cdot v\neq0\})$;
together with their products with the half-time Gaussian symbol they determine the restriction
of a tempered distribution to the open set $\{\xi\cdot v\neq0\}$.
\item[(iv)] The structure of a distribution supported on the hyperplane $\{\xi\cdot v=0\}$ is the
classical one, see H\"ormander \cite[Theorem~2.3.5]{Hormander}; its inverse Fourier transform is
a finite sum of polynomials in $w\cdot v$ with coefficients that are tempered in the remaining
variables. The theorem is local, and the global statement follows because a tempered distribution
has finite order $k$ on all of $\mathbb R^n$: on each member of a locally finite cover by bounded
open sets it is a sum of at most $k+1$ transversal derivatives of $\delta(\xi\cdot v)$ with
distribution coefficients on the hyperplane. Writing $\xi=\xi'+sv$ with $\xi'\perp v$, the
$j$-th coefficient is recovered by pairing with $\phi(\xi')s^j\chi(s)/j!$, up to the sign
$(-1)^j$, where $\chi\in C^\infty_c(\mathbb R)$ equals one near zero; hence the coefficients are
unique, patch together to global distributions, and are tempered by the same formula.
\item[(v)] The argument is by contradiction and gives no explicit list of multipliers and no
explicit $c_2$. This is the source of ineffectivity in the rank recursion; see
Remark~\ref{rem-eps}.
\end{enumerate}
\end{remark}

\subsection{A weighted reduction at all heights}\label{heat4}

We now begin to bound the right side of \eqref{eq:heat-mono}. Two preliminary reductions remove
the points where the detection of Proposition~\ref{prop-heat-detect} is not useful: points where
one of the densities $f_l$ is much smaller than their sum, and points that are not good. What
remains is a weighted square function of the detecting multipliers. The first reduction rests on
the following variation estimate, which also justified the finiteness of $E$ in
Section~\ref{heat2}.

\begin{lemma}[Scalar variation bound]\label{lem-heat-variation}
Let $S=\sum_i f_i$ and $0<\gamma <1$. Then for each $i$,
\begin{equation}\label{eq:heat-variation}
 \int_0^\infty\int S^{q}(f_i/S)^\gamma
          |\nabla\log f_i|^2\,dx\,dt
 \lesssim K.
\end{equation}
The estimate is uniform for $\gamma=1/(2n)$ and the stated exponents.
\end{lemma}
\begin{proof}
We apply the heat identity to the function
\begin{equation}
 C Z^{q}-X^\gamma Z^{q-\gamma},\qquad 0<X\le Z ,
\end{equation}
evaluated at $(X,Z)=(f_i,S)$. For $C$ large this function is convex, and its Hessian dominates a
positive multiple of
\begin{equation}
 X^{\gamma-2} Z^{q-\gamma}(dX)^2.
\end{equation}
Indeed the positive pure $X$ coefficient is $\gamma(1-\gamma)X^{\gamma-2}Z^{q-\gamma}$, and we
absorb the mixed term by half of this and a bounded multiple of $Z^{q-2}(dZ)^2$, using $X\le Z$.
We integrate the heat identity over positive times, using periodic integration by parts. The
initial integral is bounded by $C K$ by the vector moment bound of
Lemma~\ref{lem-heat-stable}. The limits at the endpoints follow by continuity for the finite sums
and by monotone convergence of the nonnegative energy integrals.
\end{proof}

\par\medskip\noindent\textbf{Reduction to balanced good points.}\quad Let $0<\nu<1$. On the set
where some $f_l<\nu S$ we have, with $\gamma=1/(2n)$,
\begin{equation}
 \Phi\le \nu^{a-\gamma} S^q(f_i/S)^\gamma\quad\text{for every }i ,
\end{equation}
so by Lemma~\ref{lem-heat-variation} the contribution of this set to the right side of
\eqref{eq:heat-mono} is $O(\nu^{1/(2n)}K)$; here we used that $a=q/r>1/n$ and $\gamma=1/(2n)$, so
that $\nu^{a-\gamma}\le\nu^{1/(2n)}$. We fix the exceptional fraction $\eta$ in
Proposition~\ref{prop-heat-detect} small enough that the contribution of the bad points, namely
the points that are not good and those of the exceptional subset, each set having
$\Phi D^2\,dx\,dt/t$-measure at most $\eta E$, is absorbed by the term $c_0E$ on the left of \eqref{eq:heat-mono}. We then restrict to good points
outside the exceptional subset of Proposition~\ref{prop-heat-detect} and require $f_l\ge\nu S$ for every $l$. We denote the
resulting spatial set at heat time $t$ by $\Omega_t$. On $\Omega_t\cap\mathcal B_v$ the detection
inequality \eqref{eq:heat-detect} and $\Phi\le S^q$ give
$\Phi D^2\le c_2^{-2}\nu^{-2}S^{q-2}|M_t*|U_i|^2|^2$ for some $i$ and some member $M$ of the list.
Hence the remaining cost is bounded by a constant depending on $\nu$ times a finite sum of
expressions
\begin{equation}\label{eq:heat-Tcost}
 \int_0^\infty\int_{\Omega_t} S^{q-2}|T_{i,t}|^2\,\frac{dx\,dt}t,
 \qquad T_{i,t}=M_t*|U_i|^2.
\end{equation}

\par\medskip\noindent\textbf{Discretizing the heat scale.}\quad We write
$R=t^{-1/2}=u\,2^{-j}$ with $1\le u<2$ and $j$ an integer. It suffices to estimate the sums in
$j$ uniformly at each fixed $u$, since $|dt/t|=2\,du/u$ on each interval. For any fixed finite
system only finitely many indices contribute, because each multiplier excludes the origin and is
compactly supported in rescaled frequency. In particular $R\lesssim\rho$ whenever the term is
nonzero, by the bound on the diameter of components. We fix the family $i$, the multiplier and
$u$, and write
\begin{equation}\label{eq:heat-starnorm}
 \|T\|_*^2=\sum_j\int_{\Omega_t} S^{q-2}|T_{i,t}|^2\,dx ,
\end{equation}
using the same notation for partial sums of its fields. All weights are evaluated at the base
point $(t,x)$. The rest of the proof of Proposition~\ref{prop-heat-recursion} establishes the
following bound.

\begin{claim}[Target estimate]\label{claim-heat-target}
Fix $\nu$. For every $\tau'>0$ one can choose the parameters $w_0$, $H_0$, $H_1$ of
Sections~\ref{heat6} and~\ref{heat8} so that
\begin{equation}\label{eq:heat-target}
 \|T\|_*^2\le \tau' K+C\,M_{r+1}(\rho_{r+1}),
\end{equation}
uniformly in $u$, where $C$ depends on $\nu$, $w_0$, $H_0$, $H_1$ and the fixed geometric
constants.
\end{claim}

The strategy is as follows. The function $T_{i,t}$ is a sum of interactions between pairs of
pieces of $U_i$ whose frequencies differ by about $R d$, with $d$ in the support of the
multiplier. Section~\ref{heat5} groups these pairs so that their overlaps are controlled.
Section~\ref{heat6} uses this control, through Lemma~\ref{lem-resolvent}, to discard pairs in thin
layers and pairs where the waves are unusually large. Each remaining pair has a frequency
difference with a nontrivial component in $V$, and Section~\ref{heat7} converts that difference
into an additional normal. Section~\ref{heat8} sums the result.

\subsection{Geometric mass layers at real scales}\label{heat5}

In this subsection we decompose $U_i$ into frequency windows at scale $\delta R$ and organize the
interacting pairs of windows. On the square torus the parents of a given difference lie on a
line of residues and we assigned weights of total mass at most one on each such line
(Lemma~\ref{lem-probability}). Here the analogue of a line is a slab $|D\cdot g-\beta|\lesssim R$ in
the label variable, where $D$ is a rescaled frequency (in Sections~\ref{heat5} and~\ref{heat6} the
letter $D$ denotes such a frequency, not the gradient size of \eqref{eq:heat-Bv}), and we construct weights with bounded total weight on each slab; the cost bound
of Lemma~\ref{lem-probability} is replaced by summability of the smaller masses over all depths.

\par\medskip\noindent\textbf{The geometric setting.}\quad We fix one multiplier with frequency
support in a sufficiently small ball around a vector $d$ (a local notation for the frequency
center) such that
\begin{equation}
 |d|\le C_1,\qquad |d_V|\ge c_1 .
\end{equation}
The norms of all matrices in the setup are bounded. We choose $\rho$ small enough that $d^tBd$ is
bounded away from zero; the same then holds for pairings $D^tBd'$ when both $D$ and $d'$ lie in a
small fixed neighborhood of $d$. All centers and parameters used for rational changes of
variables below may be replaced by rational approximations within the stated open
inequalities.

We use a nonnegative smooth partition of unity in $(z,g)$ at mesh $\delta R$, subordinate to cubes
of diameter at most a fixed multiple of $\delta R$. The small constant $\delta$ will be fixed after
the rank-increase analysis of Section~\ref{heat7}. We denote the window waves by $U_h$, and we write
$m_h$ for the squared coefficient mass of the extended wave in their supporting cubes (before the
smooth coefficients). The sum of the $m_h$ is bounded by a constant, and the actual window mass is
at most $m_h$. Only ordered pairs $(h,h')$ sharing a scalar component and with normalized
difference in the specified ball survive the multiplier. Such a pair has a common-component
witness with
\begin{equation}\label{eq:heat-witness}
 z_h-z_{h'}=R d',\qquad g_h-g_{h'}=R B d'
\end{equation}
for some $d'$ in the ball, up to the harmless enlargement by the window width. Here and below we
use actual witness terms. Each window participates in boundedly many pairs per depth, because the
differences of both positions and labels are bounded by a fixed multiple of $R$.

\begin{lemma}[Mass layers]\label{lem-heat-layers}
There are finitely many colors, depending only on fixed constants, with the following property.
Within each color, at each depth $j$ the pairs are partitioned into groups $A$, each containing
boundedly many pairs, with masses $m_A$ equal to the coefficient mass of the parent cell of the
group and labels $g_A$ chosen in that parent cell (see Step~1 of the proof). Each group is
assigned a layer $w=2^{-l}$, $l\ge 0$, such that
\begin{equation}\label{eq:heat-layers}
 \sum_{\substack{A\ \mathrm{at\ depth}\ j\ \mathrm{in\ layer}\ w\\
             |D\cdot g_A-\beta|\le C_* R}}m_A\lesssim w,\qquad
 \sum_j\sum_{(h,h')\ \mathrm{in\ layer}\ w}\min(m_h,m_{h'})\lesssim1 .
\end{equation}
Here $D$ ranges over the small frequency ball, $\beta$ is arbitrary, and $C_*$ is any fixed
constant; the implied constant depends on $C_*$. In Lemma~\ref{lem-heat-orth} we take $C_*$ equal
to twice the constant in \eqref{eq:heat-slab}.
\end{lemma}

The first property says that a slab sees at most mass $w$ in layer $w$; the second says that,
in each layer, the smaller masses of all pairs are summable over all depths. The construction
is a random walk down a tree of nested cells, in which $w$ records the probability of the
\emph{binary} choices made so far; this is the same mechanism as the conditional probabilities in
the proof of Lemma~\ref{lem-probability}.

\begin{proof}
\par\medskip\noindent\textbf{Step 1: nested grids and colors.}\quad We use dyadic grids on the
joint coordinates $(z,g)$ with scale factor $u$, with five choices per coordinate of shifts $k/5$
of a cell, permuted by doubling modulo one under each refinement. This rule gives nested grids.
For each pair we select a grid in which both supporting cubes lie in one parent of side $L_0R$ and
individually in two different descendants of side $L_1R$. We take $L_0$ a large dyadic number and
$L_1$ a small dyadic number, with $\delta$ much smaller than $L_1$. In one coordinate, the
interval spanning the pair at the coarse level excludes at most one shift, and each fine interval
excludes at most one shift, so five choices suffice. The descendants differ in $z$, and by choosing
$L_1$ sufficiently small, independently of $\delta$, their $g$ projections on every such $D$ are
separated by at least $cR$. We color by the grid, by the depth modulo the number of levels from
parent to descendant, and by the ordered positions of the two descendants within the parent. In
each color, at a given parent these positions are fixed and at most a bounded number of pairs
belongs to them. We take $m_A$ to be the full parent mass and choose $g_A$ inside the parent.

\par\medskip\noindent\textbf{Step 2: the random walk.}\quad We start at any common coarsest
selected scale, with the distribution of points over its parents. For each fixed input and
frequency test the levels are finite in number. All mass probabilities below are divided by the
total family mass, which lies between one and a fixed constant. In the induced tree, at a parent
with at least one assigned pair, we first reveal either the choice of the two designated
descendants as one group, or one of the other descendants separately. If the group is chosen, we
next reveal its binary choice; otherwise there is no binary step. A parent with no assigned pair
is traversed without a binary step. Let $Q$ be the product of the conditional probabilities of
the binary steps already taken, beginning with one. We assign the layer by $w/2<Q\le w$ before
the parent is split.

\par\medskip\noindent\textbf{Step 3: the summability of smaller masses.}\quad Each pair has one
descendant which would be incorrectly predicted by choosing the more likely binary outcome, with
fixed tie breaking. Along any path this happens at most once per layer. The probability of a
mistake therefore bounds the sum of the smaller masses, with fixed multiplicity. This is the
second assertion of \eqref{eq:heat-layers}.

\par\medskip\noindent\textbf{Step 4: the slab bound.}\quad A hyperplane strip of thickness $C_*R$,
enlarged by the parent diameter, selects at most one binary descendant at every earlier level of
scale $R'$ sufficiently larger than $R$, by the stated projection separation. There are at most a
bounded number of intervening generations. We include the initial choice of a root among the
nonbinary probabilities. If the binary probabilities are omitted, passing to all compatible
children increases the sum of the remaining products by a factor at most one before the last
bounded number of generations, and by at most two in each remaining generation. Thus the sum of
those products over compatible prefixes is bounded by a constant. Multiplication by $Q$ proves
the first assertion of \eqref{eq:heat-layers}. There is no dependence on the initial or terminal
level.
\end{proof}

\subsection{Real Fourier localization and the weighted square estimate}\label{heat6}

Throughout this subsection $j$ and $R$ are related as in Section~\ref{heat4}. The aim is to bound
the contribution of thin layers $w<w_0$ to \eqref{eq:heat-starnorm} by a small multiple of $K$,
and to reduce the remaining layers to a pointwise bounded quantity $T^0_j$. The mechanism is the
weighted orthogonality of Lemma~\ref{lem-resolvent}, now with smooth Fourier projections instead
of point masses. To apply it we need two kinds of pointwise domination by a fixed averaging
kernel, which we establish first.

For an arbitrarily large fixed $H$, in particular $H>n+2B$ with $B$ the growth exponent in
\eqref{eq:heat-growth} (see the proof of Lemma~\ref{lem-heat-windows}), we use the isotropic
positive averaging kernel
\begin{equation}\label{eq:heat-WR}
 W_R(y)=R^n(1+R|y|)^{-H},
\end{equation}
with exponents allowed to change by bounded amounts. Kernels act on Euclidean space, on periodic
functions extended to the whole space. For any $H>n$ we have $W_R*W_R\le C_H W_R$, by splitting
according to the larger displacement, so repeated applications of such bounds do not affect the
result.

\begin{lemma}[Windows are dominated by local averages]\label{lem-heat-windows}
At good points,
\begin{equation}\label{eq:heat-windows}
 \sum_h|U_h|^2\lesssim W_R*|U_i|^2\lesssim f_i(t,x).
\end{equation}
The first inequality holds pointwise everywhere, with arbitrarily rapid prescribed polynomial
decay in the majorant.
\end{lemma}
\begin{proof}
The second inequality follows from the growth bound \eqref{eq:heat-growth} at good points, and this
is where we need $H>n+2B$, with $B$ the growth exponent in \eqref{eq:heat-growth}. Indeed, we split
$W_R$ into the ball $|y|\le1/R$ and the dyadic annuli $|y|\sim2^\nu/R$, and bound the average of
$|U_i|^2$ over the ball of radius $2^\nu/R=2^\nu\sqrt t$ by a constant times $f_i(4^\nu t,x)\lesssim
2^{2B\nu}f_i(t,x)$; this gives a sum of $2^{-\nu(H-n-2B)}$, which converges. For the
first, recall that in a fixed scalar component $g=Bz+\mathrm{constant}$, with $B$ now the matrix of the admissible system, so that for each spatial
frequency cube only boundedly many label cubes arise. After shifting its frequency center and
scaling by $\delta R$, the scalar window symbol in $z$ has uniform smooth bounds, and its kernel
has uniform decay after modulation. The essential point is to sum squares over the frequency
centers rather than absolute values.

To do this we expand the smooth symbol on a fixed larger cube in a Fourier series with rapidly
decreasing uniform coefficients, using a common smooth cutoff that equals one on all inner cubes.
At each fixed Fourier-series index, the term has the same spatial shift for all centers. We write
$\varphi$ for the common cutoff centered at the origin at frequency scale one, $\lambda=\delta R$, and
$V$ for one scalar input. The values of the shifted cutoff operators, up to phases, have the form
\begin{equation}
 \int_{\mathbb R^n}\check\varphi(y)V(x-y/\lambda)e^{2\pi i k\cdot y}\,dy\qquad(k\in\mathbb Z^n),
\end{equation}
which are Fourier coefficients, on the reciprocal lattice, of the periodization of the product of
the kernel with the translated input. Parseval on the unit cube after summing over integer
translates, and weighted Cauchy--Schwarz using the Schwartz decay, bound their squared sum by
\begin{equation}
 C_H\int_{\mathbb R^n}(1+|y|)^{-H}|V(x-y/\lambda)|^2\,dy .
\end{equation}
The Fourier-series shifts add translations of the point $x$ by integer vectors divided by a fixed
multiple of $\lambda$; their polynomial losses are summable against the rapid decay of the
coefficients. Since the windows of a component are not translates of one symbol, we first split
them into boundedly many classes, indexed by the position of the label cube relative to
$Bz_h+\mathrm{constant}$, so that each class contains at most one window per spatial frequency
cube; within a class the Fourier coefficients depend on the window but are bounded uniformly by a
rapidly decreasing sequence, and weighted Cauchy--Schwarz in the Fourier-series index reduces us
to the common cutoff above. The resulting majorant is $W_{\delta R}*|V|^2$, and
$W_{\delta R}\le\delta^{n-H}W_R$. Summing over components and using that $\delta$ is fixed gives the first inequality
in \eqref{eq:heat-windows}. These bounds remain valid for rational frequencies, since the lattice
here concerns the centers of the window grid.
\end{proof}

\par\medskip\noindent\textbf{Thin slabs.}\quad For a group $A$ we take the tilted normal
$n_A=e_i+2C_i g_A$. By the difference law \eqref{eq:heat-adm-law} and the diameter of the parent,
all products from that group have Fourier support in
\begin{equation}\label{eq:heat-slab}
 |\xi|\le C R,\qquad |n_A\cdot\xi|\le C C_i R^2 .
\end{equation}
We choose a smooth multiplier $\Pi_A$ which equals one on this slab and vanishes outside twice the
slab, using a smooth cutoff both in $\xi /R$ and in the thin coordinate. The absolute kernels are
dominated by Schwartz averages over the shifts
\begin{equation}
 y/R+s n_A/(C_iR^2)
\end{equation}
with rapid decay in $y$ and $s$, independently of the thinness. Although this displacement can be
long, it does not move the moduli of the windows by much, because along $n_A$ each window is
almost constant.

\begin{lemma}[Thin slabs see only local averages]\label{lem-heat-slab}
For every constituent window $h$ of a group $A$,
\begin{equation}\label{eq:heat-slab-dom}
 |\Pi_A|*|U_h|^2\lesssim W_R*|U_h|^2 ,
\end{equation}
where on the left $|\Pi_A|$ denotes the absolute value of the convolution kernel. The estimate
continues to hold if the kernel for $M_t$ is also taken in absolute value and convolved with this
one.
\end{lemma}
\begin{proof}
We center a scalar component of the window at a term $(z_0,g_0)$. Under the long shift, the phase
relative to the center, divided by $2\pi$, is
\begin{equation}
 s\frac{n_A\cdot(z-z_0)}{C_iR^2}
 =-s\left(2\frac{g_0-g_A}{R}\cdot\frac{z-z_0}{R}
              +Q((z-z_0)/R)\right),\qquad Q(z)=z^t Bz .
\end{equation}
As a multiplier in the rescaled frequency, this is a smooth exponential whose derivatives grow
polynomially in $s$ on a fixed compact set. We insert a smooth cutoff there. Kernel decay and
Cauchy--Schwarz prove the estimate with polynomial losses in the displacement parameters,
integrated against rapid decay. One may apply Cauchy--Schwarz for the amplitude with weight a
higher decay exponent before integrating the shift, so that the final decay exponent can be
prescribed. The relation $R=t^{-1/2}$ enters only through $|M_t|\lesssim W_R$ in the last
assertion.
\end{proof}

\par\medskip\noindent\textbf{The groups as inputs to Lemma~\ref{lem-resolvent}.}\quad At each
depth and for each color of Section~\ref{heat5} we fix a layer $w$. In each group of this layer we
write
\begin{equation}\label{eq:heat-groups}
 d_A=\sum_{(h,h')\in A}\langle U_h,U_{h'}\rangle,\qquad
 a_A=\sum_{h\ {\rm participating\ in}\ A}|U_h|^2,\qquad
 W_A=m_A/w .
\end{equation}
Only positive masses are used, and each norm in $a_A$ occurs once. Let $K_A$ be the kernel defined
by $\widehat K_A(\xi)=\widehat M(\xi/R)\Pi_A(\xi)$ and put $L_A=|K_A|$. The kernels have uniformly
bounded $L^1$ norms, and $M_t*d_A=K_A*d_A$. Lemmas~\ref{lem-heat-slab} and~\ref{lem-heat-windows},
the bounded multiplicity of the windows and the bound $W_R*W_R\lesssim W_R$ give
\begin{equation}\label{eq:heat-dom}
 \sum_A L_A*a_A\lesssim \sum_h W_R*|U_h|^2
 \lesssim W_R*|U_i|^2 \lesssim S\quad\text{on }\Omega_t .
\end{equation}

\begin{lemma}[Orthogonality of the groups]\label{lem-heat-orth}
For any family of square-integrable functions $b_A$ on the period box,
\begin{equation}\label{eq:heat-orth}
 \int\left|\sum_A K_A*b_A\right|^2
 \lesssim \sum_A W_A^{-1}\int |b_A|^2 .
\end{equation}
\end{lemma}
\begin{proof}
At each contributing frequency $\xi=R D$ in the support of the fixed multiplier, the enlarged slab
\eqref{eq:heat-slab} imposes
\begin{equation}
 |D\cdot g_A+D_i/(2C_i)|\lesssim R,
\end{equation}
where $D_i$ is the $i$-th coordinate of $D$. Thus the sum of $W_A$ over the contributing groups is
bounded, by the first assertion of Lemma~\ref{lem-heat-layers}. We apply weighted Cauchy--Schwarz
at this frequency and then Parseval on the period box.
\end{proof}

\par\medskip\noindent\textbf{The negative power of the density.}\quad We now apply
Lemma~\ref{lem-resolvent} on the period torus, with density $S$ and set $\Omega_t$. The measures
are the pushforwards of $K_A(y)\,dy$ under the quotient map, so their total variations are
dominated by the pushforwards of $L_A(y)\,dy$. The group sizes are bounded and
$|d_A|\lesssim a_A$ by Cauchy--Schwarz. The domination hypothesis is \eqref{eq:heat-dom}, and
Lemma~\ref{lem-heat-orth} applies in particular to multipliers depending only on $a_A$. We obtain
\begin{equation}\label{eq:heat-resolvent-applied}
 \int_{\Omega_t} S^{q-2}\left|\sum_A K_A*d_A\right|^2
 \lesssim\sum_A W_A^{1-q}\int a_A^{q-2}|d_A|^2.
\end{equation}
For each pair we write $h,l$ for its two nodes in order of decreasing mass, with ties broken
arbitrarily. Since $q-2<0$,
\begin{equation}
 a_A^{q-2}|\langle U_h,U_l\rangle|^2
 \le |U_h|^{p-2}|U_l|^2 ,
\end{equation}
and its integral is at most $K m_h^{q-1}m_l$ by H\"older and the vector moment bound. The number of
pairs per group is bounded and $m_h\le m_A$. Thus the right side of
\eqref{eq:heat-resolvent-applied} is bounded by a constant times $K w^{q-1}$ times the sum of the
smaller masses. Summing over depths by the second assertion of Lemma~\ref{lem-heat-layers}, the
squared norm \eqref{eq:heat-starnorm} of this layer is at most $C K w^{q-1}$. Taking square roots
and using the triangle inequality over the finitely many colors and over the layers $w<w_0$, we
find that these layers cost at most
\begin{equation}\label{eq:heat-thin}
 C K^{1/2} w_0^{1/(2d)}
\end{equation}
in the norm $\|\cdot\|_*$, since $q-1\ge1/d$. Henceforth we take $w_0>0$ fixed and retain only the
layers $w\ge w_0$.

At depth $j$ we denote all remaining pairs by $\mathcal P_j$ and set
\begin{equation}\label{eq:heat-aj}
 a_j=\sum_{\mathcal P_j}m_l,\qquad c_{hl}=\sqrt{m_hm_l}.
\end{equation}
By Lemma~\ref{lem-heat-layers}, the bounded multiplicities and Cauchy--Schwarz,
\begin{equation}\label{eq:heat-aj-sum}
 \sum_j a_j\lesssim_{w_0}1,\qquad
 \sum_{\mathcal P_j}c_{hl}\lesssim\sqrt{a_j}.
\end{equation}

\par\medskip\noindent\textbf{Truncation after orthogonality.}\quad We next remove the points where
a window is unusually large compared with the density $S$. The cutoff is imposed inside each
convolution integral, \emph{after} the Fourier estimates have been used, and compares the windows
at $x-y$ with the density at the base point $x$; since no further Fourier support is used for the
retained pairs, this is harmless. We write $V_h=|U_h|/\sqrt{m_h}$, and
likewise for $l$. Given $H_0\ge1$ we keep the integrand at $(x,y)$ only on the set
\begin{equation}
 \mathcal G_{hl}(x,y)=
 \{V_h(x-y)\le H_0\sqrt{S(t,x)},\quad
    V_l(x-y)\le H_0\sqrt{S(t,x)}\}.
\end{equation}
Let $T_j^0(x)$ be the resulting sum of projected pair integrals, using the kernel $K_A(y)$ of the
group of each pair and retaining the original order in its inner product. The squared error from
this cutoff on $\Omega_t$ is bounded by
\begin{equation}
 C S(t,x)\sum_{\mathcal P_j}m_l
 \int L_A(y)V_l(x-y)^2 {\bf1}_{\mathcal G_{hl}(x,y)^c}\,dy ,
\end{equation}
by Cauchy--Schwarz, simultaneously over pairs and absolute kernels, together with the pointwise
comparison \eqref{eq:heat-dom} applied to the larger nodes. On the failure event,
\begin{equation}
 S(t,x)^{q-1}\le H_0^{2-p}
   \big(V_h(x-y)^{p-2}+V_l(x-y)^{p-2}\big).
\end{equation}
We multiply the squared error by $S^{q-2}$ and integrate. The vector moment estimate with H\"older
gives the cost $C K H_0^{2-p}a_j$, since the kernel masses are bounded. By
\eqref{eq:heat-aj-sum} the summed cost is arbitrarily small compared with $K$ for sufficiently
large $H_0$, uniformly in $p$ on the stated interval. Finally, by construction,
\begin{equation}\label{eq:heat-T0}
 |T_j^0(x)|\lesssim H_0^2 S(t,x)\sqrt{a_j}.
\end{equation}

\subsection{Raising the rank in real coordinates}\label{heat7}

Each retained pair consists of two windows of $U_i$ whose frequencies differ by $R_0d$ with
$|d_V|\gtrsim1$. Heuristically, the product of these two windows behaves like a wave with a new
normal direction, transverse to the $r$ known normals, and we may regard the pair as two separate
waves $F_i$ and $F_{r+1}$. The following lemma makes this precise by an explicit rational change
of coordinates in which the $r+1$ normals become coordinate directions again, so that the
definition of $M_{r+1}$ applies. Set
\begin{equation}
 b=\frac p{r+1}.
\end{equation}
The inequalities $p<4$ and $p<2n/(n-2)$ give $b\le 2$ and $(r-1)b\le 2$.

\begin{lemma}[Rank increase]\label{lem-heat-rankup}
Select one retained pair in family $i$ and any one window in each other family at the same scale,
normalized by the square roots of the corresponding masses $m_h$. Allow each selected family to be
translated separately, and allow vectorized probability averages of translations independently in
each original window. Assume that the two selected windows of the pair have a common component
witness before those translations and vectorizations. Then the resulting vector waves
$V_1,\dots,V_{r+1}$ satisfy
\begin{equation}\label{eq:heat-rankup}
 \int \prod_{l=1}^{r+1}|V_l|^b\lesssim M_{r+1}(\rho_{r+1}).
\end{equation}
\end{lemma}

The original reference terms and labels remain available as centers whether or not particular new
coefficients vanish.

\begin{proof}
\par\medskip\noindent\textbf{Step 1: references and local coordinates.}\quad We choose $R_0$
rational between $R$ and $2R$. We keep the same orientation and call the two windows of the
selected pair $i$ and $r+1$. In their common component we choose the reference terms so that the
reference of family $r+1$ minus that of family $i$ gives differences $R_0d$ and $R_0Bd$ in $z$ and
$g$, reversing the order of the two window names if necessary. In each other window we choose an
actual term. Thus $d$ remains in a fixed comparable cone, and its $V$ projection stays bounded
below. On each selected wave, with its own reference term, we put
\begin{equation}
 y=(z-z_l)/R_0,\quad t'=(g-g_l)/R_0,\quad
 n_l=e_l+2C_l g_l\quad(l\le r).
\end{equation}
(The auxiliary label $t'$ is unrelated to the heat time.) The magnitudes of $y$ and $t'$ are at
most $C\delta$. Let $N_0$ be the matrix with rows $n_l$ followed by the final coordinate rows, and
set
\begin{equation}
 U=N_0^{-1}\operatorname{diag}(1,\ldots,C_iR_0,\ldots,1)
\end{equation}
with the exceptional entry at position $i$. The matrix $U$ is bounded, because $N_0$ is close to
the identity and $R_0$ is bounded above by a fixed multiple of $\rho$. The transformation to
$Y=U^{-1}y$ has only one potentially costly row. Within either member of the selected pair,
differences in this row are bounded by $C\delta$, since
\begin{equation}
 \frac{n_i\cdot\Delta y}{C_iR_0}
 =-2t'\cdot\Delta y-Q(\Delta y)
\end{equation}
in wave $i$, with the additional term $-2Bd\cdot \Delta y$ in the other wave.

\par\medskip\noindent\textbf{Step 2: averaging in the distinguished direction.}\quad The other
$r-1$ waves may still have large frequency spread in the costly row. We split each component of
each of them into slots of width $\delta$ in the scalar frequency $n_i\cdot y/(C_iR_0)$; we show
that this costs only a fixed factor in the mixed integral. We apply the common rational dilation
and translations giving $y$, and average the product integral over simultaneous spatial shifts
$s\, n_i/(C_iR_0)$, $0\le s\le 1$.
\begin{itemize}
\item In the two primary waves we center the frequency of each component separately for the
shift, without affecting its modulus. The fundamental theorem of calculus on the unit interval
bounds the square of the supremum over $s$ by a constant times the integral of the square plus
that of its $s$-derivative. These expressions give vectorized waves of bounded mass, because the
oscillation of the scalar shift frequency is bounded in each primary component. The added factors
are just new coefficients on the same support.
\item For the other $r-1$ waves we use H\"older in the shift variable, replacing their norms by
their mean square roots; this is possible since $(r-1)b\le 2$. We majorize the averaging interval
by a nonnegative integrable bandlimited weight $\omega\ge\ind_{[0,1]}$ on the line whose Fourier
transform is supported in $|\zeta|<\delta/2$ in the normalization of the slot frequency, for
instance a suitable constant times a squared sinc dilated by a factor comparable to $\delta^{-1}$
and centered at the midpoint. Then $\int\omega\le C_\delta$ with $C_\delta\lesssim\delta^{-1}$. In
this weighted mean all pairs of slots except a bounded number of neighboring ones are orthogonal,
because their frequencies differ by more than $\delta/2$. Cauchy--Schwarz bounds the mean by a
constant times the sum of the individual slot means, and Gram factorization realizes these mean
squares by additional vector slots.
\end{itemize}
The constant depends on $\delta$; since $\delta$ is fixed before the rank $r$ estimate is closed,
it is absorbed into the constant $C_\tau$ of the rank recursion. Every component now has the
required width, the new masses are bounded, and every step preserves the scalar hypothesis. For
$r=1$ there are no other waves to split.

\par\medskip\noindent\textbf{Step 3: the new normals.}\quad We translate $y$ within the resulting
components to center the differences, keeping $t'$ unchanged, and pass to $Y$ by $U^{-1}$. The
frequencies $Y$ have size at most $C\delta$ per component after centering. Let
\begin{equation}
 B_0=U^tBU,\qquad t''=U^t t'.
\end{equation}
Then $\Delta t''=B_0\Delta Y$ and the quadratic relations take the form
\begin{equation}\label{eq:heat-newlaw}
 (H_l^t+2C_l' t'')\cdot\Delta Y+C_l'\Delta Y^t B_0\Delta Y=0.
\end{equation}
Here $H$ is the matrix with the first $r$ coordinate rows and the final row
\begin{equation}
 (e_i+2U^t Bd)^t .
\end{equation}
The waves of the pair have coefficients $C'$ equal to one, by division by $C_iR_0$. The others have
$C'_l=C_l R_0\le1$, choosing $\rho$ sufficiently small. No lower bound on the $C'_l$ is needed,
since admissible systems allow any rational coefficients in $(0,1]$. On $V$ the last functional is
bounded away from zero, since $U$ maps $(0,d_V)$ to a vector with final coordinates $d_V$ and
initial coordinates $O(\rho )$, while the first block of $B$ is small. Thus $H$ has a uniformly
bounded right inverse. On its kernel the form $B_0$ is uniformly elliptic, because vectors there
have zero first $r$ coordinates and the same calculation applies. The full norm of $B_0$ is
bounded.

\par\medskip\noindent\textbf{Step 4: the new quadratic form.}\quad We choose rational columns $E$
spanning the kernel of $H$ with $E^tB_0E$ between one half and twice the identity; one may first
use a real orthonormal basis for this inner product and then approximate in a rational basis of the
kernel. A bounded rational right inverse of $H$ may be chosen by minors and projected
$B_0$-orthogonally off the kernel using $E$. We denote the resulting right inverse by $J$. For a
fixed small rational $\sigma >0$ we take
\begin{equation}
 \Gamma=[\sigma J,E],\quad Y=\sigma \Gamma Z,\quad
 g_{\rm new}=\sigma^{-1}\Gamma^t t'',\quad
 B_{\rm new}=\Gamma^t B_0 \Gamma.
\end{equation}
An empty kernel is harmless. The inverse of $\Gamma$ has a bound depending only on $\sigma$ and the
fixed geometric constants, by taking the first coordinates via $H$ and subtracting their lifts.
Substitution in \eqref{eq:heat-newlaw} and division by $\sigma ^2$ give the required relations
\eqref{eq:heat-adm-law} with coordinate normals and the same coefficients $C'$. The bounds above
give $|g_{\rm new}|\lesssim\delta/\sigma$ and $|\Delta Z|\lesssim\delta/\sigma^2$, uniformly in
$C_iR_0$. We first take $\sigma$ so small that the first block of $B_{\rm new}$ meets the tolerance
at rank $r+1$, and then take $\delta$ so small that all new labels and within-component diameters
meet that tolerance. All scalings of frequencies used for this comparison can be rational,
including $R_0$, regardless of the real value of the heat time. We invoke the definition of
$M_{r+1}(\rho_{r+1})$ and restore the bounded masses by homogeneity. This proves
\eqref{eq:heat-rankup}.
\end{proof}

\begin{remark}[Order of choices in Lemma~\ref{lem-heat-rankup}]\label{rem-heat-order}
The constants in this subsection are chosen in the following order.
\begin{enumerate}
\item The geometric constants are fixed first: the cone containing $d$, which depends on the
constants $c_1,C_1$ of Proposition~\ref{prop-heat-detect}, and the bounds for $U$, $H$, its right
inverse and the ellipticity of $B_0$ on the kernel.
\item Then $\sigma$ is chosen, depending on these and on the tolerance $\rho_{r+1}$.
\item Then $\delta$ is chosen, depending on $\sigma$, and small compared with $L_1$ of
Section~\ref{heat5}.
\end{enumerate}
The constant $C_\delta$ of the slot decomposition and the window-overlap constants in
Sections~\ref{heat5} and~\ref{heat8} depend on $\delta$ and are absorbed into $C_\tau$.
\end{remark}

\subsection{Summation of retained pairs}\label{heat8}

We finally bound the contribution of $T^0_j$ to \eqref{eq:heat-starnorm}. Lemma~\ref{lem-heat-rankup}
handles one pair together with one window from each of the other $r-1$ families. To reach this
form, we insert into the integrand, for each of the other families, a factor which is bounded
below by one and which expands into a sum over windows. This is possible on the set where the
windows of that family are not too large, and the complementary set is discarded at a small cost.
The powers of $S$ then cancel exactly.

\par\medskip\noindent\textbf{Step 1: a window majorant for the other families.}\quad For each of the
remaining $r-1$ families $l$ we take the smooth windows of Section~\ref{heat5}. We use a positive
integrable bandlimited majorant $w_R$ of the unit Gaussian after scaling. In one dimension, such a
majorant is obtained by adding two translates of the squared sinc, with separation half a zero
spacing, so that their zeros are disjoint; their sum is bounded below by a constant times
$(1+|x|)^{-2}$, and a tensor product of such bounds dominates the Gaussian after multiplication by a
constant. Bounded overlap of the $z$ windows per component and the compact Fourier support of the
majorant give
\begin{equation}\label{eq:heat-majorant}
 f_l(t,x)\lesssim\sum_h m_h W_h(x)^2,\qquad
 W_h(x)^2=\frac1{m_h}\int w_R(y)|U_h(x-y)|^2\,dy.
\end{equation}
Indeed we expand the window sum against the majorant; each window interacts with boundedly many
others in the same component, because $g=Bz+\mathrm{constant}$ therein. For clarity, $W_h$ is the
norm defined by the displayed square. Each normalized vector square has $p/2$ moment at most $C K$,
by vectorization of the positive kernel of fixed mass. We drop zero-mass windows.

\par\medskip\noindent\textbf{Step 2: exclusion of large windows.}\quad At each depth we exclude the
set where, for some such family,
\begin{equation}
 \sum_h m_h W_h^2{\bf1}_{W_h>H_1\sqrt S}>c_\nu S .
\end{equation}
The constant $c_\nu>0$ is chosen so small that on the rest of $\Omega_t$ the sum below the cutoff
is at least $c_\nu S$, by \eqref{eq:heat-majorant} and $f_l\ge\nu S$. The integral of $S^q$ over the
excluded set is at most $C_\nu K H_1^{2-p}$: there $S^q$ is bounded by a constant times the sum over
families of $S^{q-1}$ times the excluded sums, and on the large terms
$S^{q-1}W_h^2\le H_1^{2-p}W_h^p$. By the pointwise bound \eqref{eq:heat-T0}, the contribution of
the excluded set to the weighted squared norm of $T^0_j$ is at most $C_\nu H_0^4 H_1^{2-p} K a_j$.
After summation over $j$ by \eqref{eq:heat-aj-sum}, this is as small as desired compared with $K$
if $H_1$ is sufficiently large.

\par\medskip\noindent\textbf{Step 3: insertion of the other families.}\quad Elsewhere, for each of
the other $r-1$ families, the portion below the cutoff gives, with $b=p/(r+1)\le2$,
\begin{equation}\label{eq:heat-insert}
 1\le C_{\nu,H_1} S^{-b/2}\sum_h m_h W_h^b .
\end{equation}
For $T_j^0$ we use Cauchy--Schwarz with the weights $c_{hl}$ and the absolute kernels:
\begin{equation}
 |T_j^0(x)|^2\lesssim \left(\sum_{\mathcal P_j}c_{hl}\right)
 \sum_{\mathcal P_j} c_{hl}\int L_A(y)
   V_h(x-y)^2 V_l(x-y)^2 {\bf1}_{\mathcal G_{hl}(x,y)}\,dy .
\end{equation}
On $\mathcal G_{hl}$ we bound the surplus powers of each factor by $(H_0\sqrt S)^{2-b}$ and retain
the power $b$ of each. We multiply by $S^{q-2}$ and by one copy of \eqref{eq:heat-insert} for each
of the other families. The combined power of $S$ is
\begin{equation}
 q-2+(2-b)-(r-1)\frac b2=0 .
\end{equation}

\par\medskip\noindent\textbf{Step 4: conclusion.}\quad We drop all indicators. For every fixed pair
and fixed $y$, the integral of the two remaining factors and of one $W_h^b$ from each of the other
families is at most $C M_{r+1}(\rho_{r+1})$, by Lemma~\ref{lem-heat-rankup}; the translation
averages defining the norms $W_h$ have fixed mass and can be vectorized within each original
component. We sum in their window weights, which are bounded in total for each family. The squared
sum of the pair weights is $O(a_j)$ by \eqref{eq:heat-aj-sum}, which is summable over depths. This
proves the desired bound for the retained part, and hence Claim~\ref{claim-heat-target}. For
$r=1$ there are no other families, exclusions or inserted factors.

Combining Claim~\ref{claim-heat-target} with the reductions of Sections~\ref{heat2}
and~\ref{heat4} proves Proposition~\ref{prop-heat-recursion}; the order in which the parameters
$\nu$, $w_0$, $H_0$, $H_1$ are chosen is recorded in Section~\ref{heat9}.

\section{The full-rank estimate and closure of the induction}\label{sec:top}

In this section we prove the top-rank estimate, Lemma~\ref{lem-topheat}, which gives
Proposition~\ref{prop-heat-top}, and then close the rank induction of Section~\ref{sec:heat}. We
continue to use $n=d+1$ and $p_*=2n/(n-1)$.

At full rank every wave has its own approximate normal, close to a coordinate direction. At the
limiting exponent the identity $p_*/n=2/(n-1)$ permits averaging in one coordinate using
H\"older's inequality on the other $n-1$ squared factors. This is the exponent of the
Loomis--Whitney inequality \cite{LW}, which was also obtained by a Gaussian monotonicity argument
closely related to heat flow in \cite[Section~3 and Remark~3.3]{BCT}; for the heat-semigroup form
of such arguments see \cite[Section~3]{CLL} and \cite[Section~2]{BCCT}. The difficulty is that
each distinguished factor can still vary slowly along its own coordinate, because its normal is tilted. Our strategy is to first decrease all
component diameters, which makes the tilt less harmful, and then to realign the normals for each
tuple of components. This order lets us fix the geometric tolerance $\rho_*$ before specifying the
coefficient $\tau$ of the scalar constant $K$.

\subsection{A full set of normal directions}

\par\medskip\noindent\textbf{The model case.}\quad To motivate the argument, suppose (non-rigorously)
that all labels and the matrix vanish, $g=0$ and $B=0$. The relation \eqref{eq:top-law} below then
says that the frequencies of each component of $F_i$ have a common $i$-th coordinate, so $|F_i|$ does
not depend on $x_i$. Since $p_*/n=2/(n-1)$, the classical Loomis--Whitney inequality, applied to the
functions $|F_i|^{2/(n-1)}$ of the $n-1$ variables other than $x_i$, gives
\begin{equation}\label{eq:top-model}
 \int\prod_{i=1}^n |F_i|^{p_*/n}\le\prod_{i=1}^n\Big(\int|F_i|^2\Big)^{1/(n-1)}=1 .
\end{equation}
In the real situation $F_i$ is only almost constant along $e_i$: by the difference law, the
$i$-th coordinates of the frequencies in a component of diameter $R$ vary by at most $2\rho_*R$, so
$F_i$ is almost constant on segments of length $T\approx R^{-1}$ in the direction $e_i$. Averaging
the other waves over such segments decreases their component diameters, at the price of a factor
slightly larger than one. Iterating, we reach diameters $h\ll1$, where the tilt only produces an
error of size $h$ in a heat-flow argument. Finally we reassemble the components.

\begin{lemma}[The full-rank estimate]\label{lem-topheat}
Let $n\ge3$ be an integer, $p_*=2n/(n-1)$ and $p_*\le p\le p_*+1/8$. Use probability means on
common period boxes of finite rational-frequency sums on $\mathbb R^n$ with characters $\exp(2\pi
i z\cdot x)$. A wave is a finite vector of scalar sums, with distinct frequencies within each
component. Its mass is the sum of the squared absolute values of all coefficients. Write $|F|$ for
the pointwise Euclidean norm. Consider $n$ waves $F_i$ of unit mass. Suppose that for every choice
of coefficients on the frequency set of any one scalar component the resulting scalar wave $f$ of
mass $m$ satisfies
\begin{equation}
 \int |f|^p\le K m^{p/2},\qquad 1\le K<\infty.
\end{equation}
Suppose that $B$ is a symmetric rational matrix, $0<C_i\le1$ are rational and each term of each
wave has a rational vector label $g$. Within each component of wave $i$, for differences taken as
second minus first with $g$ the first label, require
\begin{equation}\label{eq:top-law}
 \Delta g=B\Delta z,\qquad
 (e_i+2C_i g)\cdot\Delta z+C_i\Delta z^t B\Delta z=0.
\end{equation}
There is a constant $\rho_*>0$ depending only on $n$ with the following property. Assume
\begin{equation}
 \|B\|\le\rho_*,\qquad |g|\le\rho_*,\qquad |\Delta z|\le1
\end{equation}
where the last condition is within each component. For any $\tau>0$ there exist
$\varepsilon(n,\tau)>0$ and $C(n,\tau)<\infty$ such that whenever $p\le p_*+\varepsilon(n,\tau)$,
\begin{equation}
 \int\prod_{i=1}^n |F_i|^{p/n}\le C(n,\tau)+\tau K .
\end{equation}
In particular the geometric tolerance $\rho_*$ does not depend on $\tau$.
\end{lemma}

The proof occupies the next three subsections. We put
\begin{equation}
 q=\frac p2,\qquad a=\frac qn,\qquad a_*=\frac1{n-1},\qquad \Delta=p-p_*,
\end{equation}
and write $I=\int\prod_i|F_i|^{p/n}$ for the mixed integral. All implicit constants below are
uniform for the stated interval of $p$. The scalar estimate passes to vector waves, persists under
restrictions, new coefficient choices, separate frequency translations within components and common
nonsingular rational frequency changes, and allows vectorization of positive averages of squared
moduli, exactly as in Lemma~\ref{lem-heat-stable}. (When a rational change is made, we choose the
new denominator sufficiently divisible that the transformed cleared frequencies arise from the old
cleared frequencies by a nonsingular integer matrix.) Each new component uses only a subset of the
old frequency set, retaining the labels, so all scalar and geometric hypotheses persist when these
operations are carried out separately within individual components.

\subsection{Step 1: successive decreases of the component diameters}

\par\medskip\noindent\textbf{Parameters.}\quad We set
\begin{equation}\label{eq:top-sigma}
 \sigma=\frac1{30 n(n-1)^2}.
\end{equation}
We fix $0<\eta<1/10$ so small that $(1+4\eta)^{nq}\le 2^\sigma$ for all the indicated $q$. We choose a
nonnegative integrable probability kernel on the line with bounded Fourier support, for example a
normalized squared sinc. After concentrating it at zero by dilation, we convolve it with the
indicator of $[-c,1+c]$ and divide by the kernel mass on $[-c,c]$. Taking $c$ small and then the
dilation sufficiently concentrated gives a majorant $w$ of the indicator of $[0,1]$, with mass at
most $1+\eta$ and Fourier support in $[-D,D]$ for a fixed $D\ge1$. We fix $W\ge 4D/\eta^2$, put
$L=2\sqrt n W$, and choose $\rho_*$ so small that
\begin{equation}\label{eq:top-rhostar}
 4\pi\rho_* L\le\eta,\qquad 2\sqrt n\rho_*\le\frac12,\qquad 2\rho_*\le\frac14 .
\end{equation}

\begin{claim}[Halving the diameters]\label{claim-top-halve}
Suppose that the current unit-mass waves have component diameters at most $R\le1$. Then there are
new unit-mass waves satisfying the same scalar and geometric hypotheses, with component diameters
at most $R/2$, whose mixed integral $I'$ satisfies
\begin{equation}\label{eq:top-halve}
 I\le 2^{\sigma}\big(I'+C_n\Delta K\big).
\end{equation}
Consequently, after $k$ such steps, starting from $R=1$, the final waves have component diameters
at most $h=2^{-k}$, and their mixed integral $I_h$ satisfies
\begin{equation}\label{eq:top-iterate}
 I\le h^{-\sigma}\big(I_h+C_n'\Delta K\big),
\end{equation}
where $C_n'=C_n2^\sigma/(2^\sigma-1)$ depends only on $n$.
\end{claim}

\begin{proof}
We treat one coordinate $i$ at a time, keeping the original $R$ during a cycle through
$i=1,\ldots,n$.

\par\medskip\noindent\emph{The distinguished wave is almost constant.}\quad We translate by
$s T e_i$ for $0\le s\le1$, where $T=L/R$. In the distinguished wave $i$ the difference law gives
\begin{equation}
 |\Delta z_i|=|C_i(g+g')\cdot\Delta z|\le 2\rho_* R ,
\end{equation}
with $g,g'$ the two labels. We demodulate each component in the shift parameter by a chosen
frequency of that component. Its derivative in $s$ then multiplies the remaining coefficients by
factors of modulus at most $4\pi\rho_* L\le\eta$. By the fundamental theorem of calculus and
Cauchy--Schwarz,
\begin{equation}\label{eq:top-sup}
 \sup_{0\le s\le1}|F_i(x+sTe_i)|^2
 \le (1+\eta)|F_i(x)|^2+
 (1+\eta^{-1})\int_0^1|\partial_s\widetilde F_i(x,s)|^2 ds
 =|G_i(x)|^2,
\end{equation}
where the tilde denotes the demodulation. This defines a new vector wave $G_i$ by Gram
factorization, of mass at most $1+3\eta$.

\par\medskip\noindent\emph{The other waves are averaged.}\quad For each wave $l\ne i$ we use the
scalar shift frequency $T z_i$ to split its terms into slots of width $W$ with a common offset. In
each slot we place the two strips of width $D$ adjacent to the endpoints into the boundary part,
and all remaining frequencies into the interior part. By averaging the offset uniformly modulo $W$
we choose it so that the total boundary mass is at most $2D/W\le\eta^2$; a generic choice avoiding
endpoints is possible. Interior portions belonging to distinct slots are separated by at least $2D$
in shift frequency. We group the boundary portions by the slot endpoint they abut, with both sides
taken together; distinct such boundary groups are separated by at least $W-2D>D$. Hence, separately
among interior pieces and among boundary groups, different pieces in the same component are
orthogonal for the measure $w(s)\,ds$. We use the inequality
\begin{equation}
 |I+B'|^2\le (1+\eta)|I|^2+(1+\eta^{-1})|B'|^2
\end{equation}
on the sums $I$ and $B'$ of all interior and of all boundary pieces, and then this orthogonality.
Gram factorization of each resulting piece gives
\begin{equation}\label{eq:top-avg}
 \int_0^1 |F_l(x+sTe_i)|^2 ds\le |G_l(x)|^2,\qquad
 m(G_l)\le(1+\eta)\big(1+\eta+(1+\eta^{-1})\eta^2\big)\le1+4\eta .
\end{equation}
Every new component of this wave has $i$-coordinate width at most $W/T=R/(2\sqrt n)$. The
distinguished wave satisfies the same width bound already, since $2\rho_*R\le W/T$.

\par\medskip\noindent\emph{H\"older at the limiting exponent.}\quad At $p_*$, taking the supremum
\eqref{eq:top-sup} for wave $i$ and applying H\"older's inequality with the $n-1$ other squared norms
\eqref{eq:top-avg} gives, pointwise in $x$,
\begin{equation}\label{eq:top-holder}
 \int_0^1\prod_l|F_l(x+sTe_i)|^{p_*/n} ds
 \le \prod_l |G_l(x)|^{p_*/n}.
\end{equation}
At the exponent $p$ the same inequality holds with the additional right side $C\Delta M(x)^p$,
where $M$ is the maximum of all the $|G_l(x)|$ and of the suprema in $s$ of all the translated wave
norms. To see this, we divide each norm by $M$ and apply $|u^{p_*}-u^p|\le C\Delta$ on $[0,1]$ to
the geometric means, the zero case being immediate. Moreover $\int M^p\lesssim_n K$. Indeed the
derivative argument for the distinguished wave applies to every other wave, with the bound $2\pi L$
on the multipliers in place of $\eta$, since all component diameters are at most $R$; the resulting
squared majorants are squared vector waves of bounded mass, with $L$ fixed in terms of $n$.

\par\medskip\noindent\emph{Conclusion.}\quad Integration in $x$ restores the original mixed integral
by translation invariance. Renormalizing the new waves to unit mass costs at most $(1+4\eta)^q$ as a
factor in the mixed integral. None of their previous width restrictions is lost, and all new masses
are positive by the integrated majorizations. After a cycle through $i=1,\ldots,n$, all component
diameters are at most $R/2$, and the accumulated factor is at most $(1+4\eta)^{nq}\le2^\sigma$. This
proves \eqref{eq:top-halve}. Iterating from $R=1$, after $k$ steps we obtain
$I\le 2^{k\sigma}I_h+C_n\Delta K\sum_{j=1}^k2^{j\sigma}$, and summing this geometric series gives
\eqref{eq:top-iterate}.
\end{proof}

\subsection{Step 2: single components after localization}

After Step~1 the component diameters are at most $h$. We now look at one scalar component of each
wave. With such small diameters, the normals can be straightened exactly by a linear change of
variables, and the remaining tilt is a divergence with coefficient $h$. The heat-flow argument of
the model case then works up to an error of size $(h+\Delta)K$.

\begin{claim}[Single components]\label{claim-top-single}
Choose one nonzero scalar component in each of the final waves of Claim~\ref{claim-top-halve},
normalized to mass one, and denote the choices by $V_i$. Then
\begin{equation}\label{eq:top-single}
 \int \prod_i |V_i|^{p/n}\lesssim_n 1+(h+\Delta)K .
\end{equation}
\end{claim}

\begin{proof}
\par\medskip\noindent\emph{Straightening the normals.}\quad In each chosen component we pick a
reference term with label $g_i^0$ and frequency $z_i^0$. The matrix $H$ with rows
$(e_i+2C_i g_i^0)^t$ satisfies $\|H-I\|\le 2\sqrt n\rho_*\le1/2$. We use the transformed frequencies
$H(z-z_i^0)$ and labels $b=H^{-t}(g-g_i^0)$. For two resulting frequencies $u,u'$ with labels
$b,b'$ we have
\begin{equation}
 (u-u')_i=-C_i(b+b')\cdot(u-u'),\qquad |b|\le2\rho_* h .
\end{equation}
The mean and the scalar hypothesis are preserved.

\par\medskip\noindent\emph{The word expansion.}\quad As in Section~\ref{heat2}, we duplicate the
scalar terms using all finite words in the coordinates, including the empty word, multiplying each
coefficient by the corresponding product of $b_j/h$. The vector $U_i$ of the duplicated waves has
mass bounded by $\sum_{m\ge0}(2\rho_*)^{2m}$, and dominates the scalar modulus. Writing $U_{i,w}$
for its components and putting
\begin{equation}
 H_{ij}=-2 C_i\,\operatorname{Re}\sum_w U_{i,jw}\overline{U_{i,w}},
\end{equation}
we obtain $|H_{ij}|\le2|U_i|^2$ and
\begin{equation}\label{eq:top-div}
 \partial_i |U_i|^2=h\sum_j\partial_j H_{ij}.
\end{equation}
Indeed a frequency pair in $H_{ij}$ has the multiplier $-C_i(b_j+b'_j)/h$ times the corresponding
coefficient in the square. The series and their differentiated quadratic expressions converge by
the geometric bound and the finiteness of the original support.

\par\medskip\noindent\emph{An energy bound.}\quad Let $P_t$ be the Gaussian heat semigroup with
generator the ordinary Laplacian, acting on periodic functions. We write $f_i=P_t|U_i|^2$,
$h_{ij}=P_t H_{ij}$, $S=\sum_i f_i$ and $\Phi=\prod_i f_i^a$. At positive times $f_i>0$ and
$|h_{ij}|\le2 f_i$. We claim that
\begin{equation}\label{eq:top-energy}
 \int_0^\infty\!\int\Phi\sum_i\left(
 |\nabla\log f_i|^2+\sum_j\frac{|\nabla h_{ij}|^2}{f_i^2}\right)\,dx\,dt
 \lesssim_n K,
\end{equation}
where spatial integrals are normalized. To prove this we put $\gamma=a_*/2$ and consider any of the
nonnegative heat fields $X=f_i$ or $X=3f_i+h_{ij}$, with $Z=5S$. Thus $f_i\le X\le5f_i$ and $X\le Z$.
As in Lemma~\ref{lem-heat-variation}, the Hessian of
\begin{equation}
 C Z^q-X^\gamma Z^{q-\gamma}
\end{equation}
dominates $c X^{\gamma-2} Z^{q-\gamma}(dX)^2$ on $0<X\le Z$: the pure $X$ coefficient is
$\gamma(1-\gamma)X^{\gamma-2}Z^{q-\gamma}$, the mixed term is absorbed by half of this and a fixed
multiple of $Z^{q-2}(dZ)^2$ using $X\le Z$, and the pure $Z$ coefficient then suffices for $C$ large,
since $q$ stays in a compact subset of $(1,2)$. We integrate the heat identity for this nonnegative
convex function, first between positive times. The integral of the Hessian applied to spatial
derivatives equals the decrease in the mean, by integration by parts. The starting value is bounded
by $C\int Z(0)^q\lesssim_n K$, by Jensen's inequality and the scalar bound. Passing to all positive
times, \eqref{eq:top-energy} follows from $\Phi\le S^q(f_i/S)^\gamma$ and the triangle inequality
for the gradients of $3 f_i+h_{ij}$ and $f_i$.

\par\medskip\noindent\emph{Almost monotonicity.}\quad In the spatial direction $j$ we write
$X_i=\partial_j\log f_i$. The Hessian of the product $\Phi$ applied to these heat-field
derivatives, divided by $\Phi$, satisfies
\begin{equation}
 \Big(a\sum_i X_i\Big)^2-a\sum_i X_i^2
 \le C_n\Delta\sum_i X_i^2+C_n|X_j|\Big(\sum_i X_i^2\Big)^{1/2}.
\end{equation}
Indeed, we omit the $j$ term, use $(n-1)a_*=1$ and Cauchy--Schwarz at $a_*$, and then bound the
change in $a$ on the fixed compact range. Compared with the model case \eqref{eq:heat-model}, the
new terms are the one containing $X_j$, which vanished there, and $C_n\Delta\sum_iX_i^2$, which
comes from $p>p_*$. By the divergence identity
\eqref{eq:top-div},
\begin{equation}
 |X_j|\le h\sum_l|\partial_l h_{jl}|/f_j ,
\end{equation}
so \eqref{eq:top-energy} controls the upper contribution of the Hessian by $C_n(h+\Delta)K$. The
heat identity expresses the initial mixed moment of the augmented waves as the limiting mean at
infinity plus this integrated Hessian. The limiting mean is bounded by the product of powers of the
masses, since all frequencies are rational and the heat flow removes each nonconstant Fourier mode.
The initial value follows by continuity on the compact period box. This proves
\eqref{eq:top-single}.
\end{proof}

\subsection{Step 3: reassembling the vectors}

It remains to pass from single components back to the vector waves of Claim~\ref{claim-top-halve}.
Heuristically, the mixed integral of the vector waves is an average of the mixed integrals of the
choices of components, weighted by their masses. Since $a<1$, concavity gives
$A_i^a\ge\sum_c m_{ic}W_{ic}^{2a}$, which is the wrong direction; the reverse bound holds up to the
factor $2\mu^{-1}H_0^{2-2a}$ at points where $A_i\ge\mu Z$ and no component exceeds $H_0\sqrt Z$.
We discard the points where this fails.

\begin{proof}[Proof of Lemma~\ref{lem-topheat}]
In the final wave $i$ we denote the component masses by $m_{ic}$ and the normalized scalar moduli
by $W_{ic}$, omitting zero components. We put
\begin{equation}
 A_i=\sum_c m_{ic} W_{ic}^2,\quad Z=\sum_i A_i,\quad
 H_0=h^{-1/(10n)},\qquad \mu=H_0^{-1/(n-1)} .
\end{equation}
We have $\sum_c m_{ic}=1$ and $\int Z^q\lesssim_n K$. We split $I_h$ into three parts.
\begin{itemize}
\item The part of $I_h$ where some $A_i<\mu Z$ costs at most $C_n\mu^{a_*}K$.
\item The part where
\begin{equation}
 \sum_c m_{ic}W_{ic}^2\ind_{W_{ic}>H_0\sqrt Z}>\mu Z/2
\end{equation}
for some $i$ costs at most $C_n\mu^{-1}H_0^{2-p}K$, since $Z^{q-1}W_{ic}^2\le H_0^{2-p}W_{ic}^p$
on the indicated large terms.
\item Elsewhere, wherever $Z>0$,
\begin{equation}
 \frac{\mu Z}2\le (H_0\sqrt Z)^{2-2a}\sum_c m_{ic}W_{ic}^{2a}.
\end{equation}
We use $A_i^a\le Z^a$, multiply these estimates over $i$, and apply Claim~\ref{claim-top-single}
for each choice of components. The product weights sum to one.
\end{itemize}
Thus
\begin{equation}
 I_h\lesssim_n
 (\mu^{a_*}+\mu^{-1}H_0^{2-p})K+
 \mu^{-n}H_0^{2n(1-a)}[1+(h+\Delta)K] .
\end{equation}
The first coefficient is at most $2h^{3\sigma}$, and the multiplier of the square bracket is at most
$h^{-1/4}$, since $(2+1/(n-1))/10\le1/4$. Inserting this into \eqref{eq:top-iterate} gives
\begin{equation}
 I\lesssim_n h^{-1/4-\sigma}
 +\big(h^{2\sigma}+h^{3/4-\sigma}+\Delta h^{-1/4-\sigma}\big)K.
\end{equation}
We choose the dyadic $h$ sufficiently small depending on $n$ and $\tau$, and then the admissible
excess $\Delta$ sufficiently small depending on these choices. This proves the lemma, with the
originally fixed $\rho_*$.
\end{proof}

\begin{remark}
The exponent $p_*$ enters the H\"older step \eqref{eq:top-holder} and the almost monotonicity
through the identity $(n-1)a_*=1$; the reassembly step also uses $p-2\ge2/(n-1)$. Above $p_*$ both steps produce errors of size
$\Delta K$, which is why the lemma allows only an increment $\varepsilon(n,\tau)$ that shrinks with
$\tau$.
\end{remark}

\subsection{Choice of constants and conclusion}\label{heat9}

We now collect the choices of all parameters in the rank induction and complete the proof of
Theorem~\ref{thm-realform}.

\begin{proof}[Conclusion of the proof of Theorem~\ref{thm-realform}]
\par\medskip\noindent\textbf{Fixed constants.}\quad These are chosen once and for all, independently
of $\tau$, of $N$ and of the particular exponent in the initial interval.
\begin{enumerate}
\item The tolerance $\rho_n$ at rank $n$, by Proposition~\ref{prop-heat-top} (that is, by
Lemma~\ref{lem-topheat}).
\item At each lower rank $r$, in decreasing order of $r$:
\begin{enumerate}
\item the constants of Section~\ref{heat2}, using the uniform gap $(r-1)a<1$, in the order
$c_{\rm ex}\to\eta_0\to\kappa\to c'$: first $c_{\rm ex}$, which depends only on $a$ and $r$; then
$\eta_0\le1/(8rn)$, small compared with the resulting negativity constant; then $\kappa$, with
$n\kappa^2$ small compared with $\eta_0$; and then $c'$, depending on $n$ and the strict
negativity constant $c_*$;
\item the exceptional budget, the good-point bounds and the finite multiplier list of
Proposition~\ref{prop-heat-detect}, which are thereby fixed independently of $\rho$, and then
the decay exponent $H>n+2B$ of the kernel \eqref{eq:heat-WR}, where $B$ is the growth exponent
in \eqref{eq:heat-growth};
\item the tolerance $\rho_r$, small enough for the word expansion (in particular small compared
with $\kappa$), the geometry in Section~\ref{heat5} and the bounded changes of variables in
Section~\ref{heat7};
\item the dyadic scales $L_0$ (large) and $L_1$ (small) of Section~\ref{heat5}, with $L_1$ chosen
independently of $\delta$, and then the slab constant $C_*$ of Lemma~\ref{lem-heat-layers}, as
required in Lemma~\ref{lem-heat-orth};
\item the parameter $\sigma$ of Section~\ref{heat7}, using the already fixed tolerance
$\rho_{r+1}$, and then the window size $\delta$, small compared with $L_1$
(Remark~\ref{rem-heat-order}).
\end{enumerate}
At this point the number of colors and the projection kernel bounds are fixed.
\end{enumerate}

\par\medskip\noindent\textbf{Parameters depending on $\tau$.}\quad For each lower rank and each
desired coefficient $\tau>0$ of $K$, we choose, in this order,
\begin{enumerate}
\item $\nu$ small (Section~\ref{heat4});
\item $w_0$ small (thin layers, \eqref{eq:heat-thin});
\item $H_0$ large (truncation after orthogonality, Section~\ref{heat6});
\item $H_1$ large (exclusion of large windows, Section~\ref{heat8}).
\end{enumerate}
By Sections~\ref{heat4}, \ref{heat6} and~\ref{heat8}, the sum of all errors after fixed factors,
including the cost of the finitely many multipliers and the triangle inequality in the weighted
square norm, is at most $\tau K$. The remaining terms cost at most $C+C_\tau M_{r+1}(\rho_{r+1})$.
The estimates are uniform for fixed $u$, so integrating in $u$ gives the lower-rank inequalities
\eqref{eq:heat-recursion}.

\par\medskip\noindent\textbf{Closing the induction.}\quad We start with $K=M_1(\rho_1)$
(Lemma~\ref{lem-heat-rankone}) and substitute the successive inequalities \eqref{eq:heat-recursion}
in increasing order of rank, ending with \eqref{eq:heat-top}. At each step we choose $\tau$ small
enough that its coefficient, after multiplication by all preceding constants, is at most $1/(2n)$.
Let $\tau_n$ be the choice made at rank $n$. Then all these inequalities hold for
$p_*\le p\le p_*+\varepsilon_d$ with
\begin{equation}
 \varepsilon_d=\min\big(c_{\tau_n},1/(4n^2)\big)>0,
\end{equation}
where $c_{\tau_n}$ is given by Proposition~\ref{prop-heat-top}. Thus $K\le C_d+K/2$, and since $K$ is finite for fixed
$N$, we obtain a bound uniform in $N$. We apply this estimate to differences of finite truncations
and use orthogonality to identify the limit in square mean. Smaller exponents, down to two, follow
by monotonicity of $L^p$ norms on a probability space.
\end{proof}

\section{Global endpoint estimates on waveguides}\label{sec:return}

We now return to Barron's question and prove Theorem~\ref{thm-vwave}. All the work has already been
done: by Theorem~\ref{thm-equiv} (in the sharper form of Theorem~\ref{thm-exact}) it suffices to
bound the periodic constant at the exponent $p=p_{m,n}$, and by \eqref{eq:key} the range
$p\le2+2/n$ suffices when $m\ge n$. We use the notation of Section~\ref{sec:intro}, so that $n$
again counts only the periodic directions. The three periodic estimates play distinct roles: for
$n=1$ we use Lemma~\ref{lem-circle}; for $n=2$ we use Theorem~\ref{thm-square}, which also covers
the case $m=1$ below the diagonal; and for $n\ge3$ we use Theorem~\ref{thm-realform}, which reaches
the diagonal $m=n$.

\begin{proof}[Proof of Theorem~\ref{thm-vwave}]
Write $p=p_{m,n}$ and $q=q_{m,n}$. We shall bound the periodic constant $P(N)$ of
Theorem~\ref{thm-exact} independently of $N$.

\par\medskip\noindent\textbf{Step 1: reduction to the unit-period torus.}\quad In angular
variables the initial Fourier coefficients $a_k$ give
\begin{equation}
 U_0(t)g(y)=\sum_{k\in\mathbb Z^n} a_k e^{i(k\cdot y-|k|^2t)},\qquad
 \|g\|_2^2=\sum_k |a_k|^2 .
\end{equation}
Setting $y=2\pi x$ and $t=2\pi s$, we have $U_0(t)g(y)=E_na(x,s)$, and the map $x\mapsto2\pi x$
preserves the normalized spatial measure. The time substitution maps $[0,1]$ into $[0,1/(2\pi)]$, inside a single time period of
the unit-period sum, and the change of variables contributes the factor $2\pi$ to the integral. It
therefore suffices to estimate the periodic $p$-th moment of $E_na$ on the unit probability torus
$\mathbb T_1^{n+1}$, uniformly in the number and location of the modes.

\par\medskip\noindent\textbf{Step 2: the periodic input.}\quad We distinguish three cases.
\begin{itemize}
\item If $n=1$, then $p=2+4/(m+1)\le4$, and Lemma~\ref{lem-circle} applies.
\item If $n=2$, then $p\le10/3<4$ even when $m=1$, and Theorem~\ref{thm-square} applies.
\item If $n\ge3$, then $m\ge n$ gives $m+n\ge2n$, hence
 \begin{equation}
 2<p=2+\frac4{m+n}\le2+\frac2n ,
 \end{equation}
 with equality when $m=n$. We apply Theorem~\ref{thm-realform} with $d=n$ and the identity
 matrix.
\end{itemize}
In each case the constant is uniform in the number and location of the modes, so $\sup_NP(N)<
\infty$.

\par\medskip\noindent\textbf{Step 3: removing the finite support.}\quad The comparison of
Theorem~\ref{thm-exact} now gives \eqref{eq:main} for all data with finite periodic support and
arbitrary dependence on the Euclidean variables. For general $f\in L^2(X_{m,n})$, let $f_j$ be the
projection onto the periodic modes in $[-j,j]^n$. Then $f_j\to f$ in $L^2$. By unitarity the
squared space-time distance between the evolutions of $f_j$ and of $f$ on $[-T,T]\times X_{m,n}$ is
$2T\|f_j-f\|_2^2$. By exhaustion we obtain a single subsequence converging almost everywhere. We
apply Fatou's lemma on each unit interval, raise to the power $q/p$, and apply Fatou's lemma to
the sum. This proves the full assertion.
\end{proof}

\subsection{Examples and comparison}
The exponents for a few standard products are given in Table~\ref{tab:pairs}. Each entry allows
all square integrable data.

\begin{table}[htbp]
\caption{Local and global exponents in Theorem~\ref{thm-vwave}.}
\label{tab:pairs}
\centering
\renewcommand{\arraystretch}{1.2}
\begin{tabular}{cccl}
\hline
$(m,n)$ & Local $p$ & Sequence $q$ & Periodic input used here\\
\hline
$(1,1)$ & $4$ & $8$ & Lemma~\ref{lem-circle}\\
$(1,2)$ & $10/3$ & $10$ & Theorem~\ref{thm-square}\\
$(2,2)$ & $3$ & $6$ & Theorem~\ref{thm-square}\\
$(3,3)$ & $8/3$ & $16/3$ & Theorem~\ref{thm-realform}\\
$(4,4)$ & $5/2$ & $5$ & Theorem~\ref{thm-realform}\\
\hline
\end{tabular}
\end{table}

For example, the two different periodic arguments give
\begin{equation}
 \|U_{1,2}f\|_{\ell^{10}L^{10/3}(X_{1,2})}\lesssim\|f\|_2,
 \qquad
 \|U_{3,3}g\|_{\ell^{16/3}L^{8/3}(X_{3,3})}\lesssim\|g\|_2 .
\end{equation}

\begin{remark}[Comparison with other approaches]\label{rem-ret-compare}
For the three-dimensional waveguide, compare the finite-time bounds of Deng, Di, Ma, Yan and Yang
\cite[Theorem~1.4 and Corollary~1.5]{DDMYY}. Another way to use periodic information is the
Bloch--Floquet transfer of Cen and Zhang \cite[Corollary~1.4]{CZ}, which uses the short-time
estimates of Quinn \cite[Theorem~1.1 and Section~9]{Quinn} to give a lossless elliptic estimate on
frequency-dependent intervals. In the present approach the periodic input is an estimate on a fixed
time interval in the periodic variables alone, and Theorem~\ref{thm-exact} supplies both the
Euclidean directions and the sum over all unit time intervals.
\end{remark}

\subsection{Sharpness of the exponents}\label{sec:sharp}
We prove Proposition~\ref{prp-blockoptimal}. The two conditions come from two different
obstructions, which are the higher-dimensional versions of the concentration and slow-dispersion
tests discussed for the cylinder in \cite[discussion of (1.3)]{BCP}; the second test is also the one
in \cite[Remark~6.2]{Barron}.

\textbf{Heuristic.} A datum concentrated at scale $R^{-1}$ in all $m+n$ spatial variables does not
feel the periodicity for times $\lesssim R^{-2}$, so on the first unit block the estimate behaves
like the Euclidean Strichartz estimate in dimension $m+n$, and scaling forces $p_1\le2+4/(m+n)$. At
the other extreme, a datum in the constant periodic mode that is spread over scale $R$ in the
Euclidean variables remains coherent for times $\lesssim R^2$, during which it has size
$R^{-m/2}$ on a region of volume $R^m$. Each of the $\approx R^2$ unit blocks then contributes
$\approx R^{-m/2+m/p_1}$, and the $\ell^{q_1}$ sum over the blocks is $\approx R^{2/q_1-m(1/2-1/p_1)}$,
which must stay bounded. We now make both tests rigorous.

\begin{proof}[Proof of Proposition~\ref{prp-blockoptimal}]
We use the spatial measures of Section~\ref{sec:intro}, and fix a positive Gaussian $G$ on
$\mathbb R^m$ of square norm one.

\par\medskip\noindent\textbf{Step 1: concentration.}\quad For integers $R\ge2$ we take the datum
\begin{equation}
 R^{m/2}G(Rx)\,R^{-n/2}
 \sum_{k\in\{1,\ldots,R\}^n} e^{ik\cdot y}.
\end{equation}
Its $L^2$ norm is one. For $0\le t\le cR^{-2}$ and $|y_i|\le c/R$, all periodic phases have absolute
value at most $2nc$. Fixing $c>0$ sufficiently small, the evolved periodic factor has modulus at
least $R^{n/2}/2$. For $|x|\le c/R$ the Euclidean factor has modulus at least a positive constant
times $R^{m/2}$, by scaling and continuity at the origin. The zeroth block alone thus gives a lower
bound of order $R^{(m+n)/2-(m+n+2)/p_1}$. Letting $R\to\infty$ proves the first inequality.

\par\medskip\noindent\textbf{Step 2: slow dispersion.}\quad We take the constant periodic mode
and the Euclidean datum $R^{-m/2}G(x/R)$. On $0\le t\le cR^2$ and $|x|\le cR$ its evolution has
modulus at least a positive constant times $R^{-m/2}$. For all large $R$ there are at least a
constant times $R^2$ full unit blocks in this time range. Their sequence norm is therefore bounded
below by a positive multiple of $R^{2/q_1-m(1/2-1/p_1)}$. Letting $R\to\infty$ proves the second
inequality.

Substituting $(p_{m,n},q_{m,n})$ gives equality in both conditions.
\end{proof}

\begin{remark}\label{rem-ret-sharp}
Neither example sees the relation between $m$ and $n$. The condition $m\ge n$ in
Theorem~\ref{thm-vwave} enters only through the periodic input, via \eqref{eq:key}. This is the
subject of the next section.
\end{remark}

\section{Below the diagonal}\label{sec:further}

The examples in Proposition~\ref{prp-blockoptimal} impose no restriction of the form $m\ge n$. In
this section we explain exactly how much of the periodic theory is needed to remove that
restriction, and we isolate the first open cases.

\subsection{How much of the periodic conjecture is needed?}
By Corollary~\ref{cor-threshold}, all Euclidean dimensions $m\ge1$ for a fixed $n$ are covered as
soon as the periodic bound $\cP_n(s_n)<\infty$ holds at the single exponent
\begin{equation}
 s_n=p_{1,n}=2+\frac4{n+1}.
\end{equation}
Conversely, the waveguide with $m=1$ already forces that bound. Thus, for the global waveguide
problem, only the periodic exponent $s_n$ matters, and it lies well below Bourgain's subcritical
threshold $2+4/n$. For $n=1$ we have $s_1=4=2+2/1$, and for $n=2$ we have $s_2=10/3<4$; this is why
all $m\ge1$ are covered in Theorem~\ref{thm-vwave} for these $n$. For $n\ge3$ the exponent $s_n$
exceeds $2+2/n$, and the question becomes the following.

\begin{question}\label{q-further-general}
Let $n\ge3$. Is $\cP_n(2+4/(n+1))<\infty$? Equivalently, by Corollary~\ref{cor-threshold}, does the
lossless global endpoint estimate \eqref{eq:goal} hold on $\mathbb R^m\times\mathbb T^n$ for every
$m\ge1$?
\end{question}

\subsection{The first open cases}
For $n=3$ we have $s_3=3$. Hence the lossless estimate on $\mathbb R\times\mathbb T^3$, that is,
$\cP_3(3)<\infty$, would by Corollary~\ref{cor-threshold} imply the global endpoint on
$\mathbb R^m\times\mathbb T^3$ for every $m\ge1$. The first case below the diagonal is
$\mathbb R^2\times\mathbb T^3$, where $p_{2,3}=14/5$. More generally, just below the diagonal,
\begin{equation}
 p_{n-1,n}-\Big(2+\frac2n\Big)=\frac4{2n-1}-\frac2n=\frac{2}{n(2n-1)},
\end{equation}
which equals $2/15$ for $n=3$. The increment $\varepsilon_n$ in Theorem~\ref{thm-realform} is
qualitative (Remark~\ref{rem-eps}), and the argument gives no lower bound of this size.
Theorem~\ref{thm-equiv} identifies the remaining question for $\mathbb R^2\times\mathbb T^3$ in
purely periodic terms.

\begin{question}\label{q-further-first}
\leavevmode
\begin{enumerate}
\item (The case $\mathbb R^2\times\mathbb T^3$.) Is $E_3$ uniformly bounded from
 $\ell^2(\mathbb Z^3)$ to $L^{14/5}(\mathbb T_1^4)$?
\item (The case $\mathbb R\times\mathbb T^3$.) Is $E_3$ uniformly bounded from
 $\ell^2(\mathbb Z^3)$ to $L^{3}(\mathbb T_1^4)$? By Corollary~\ref{cor-threshold} an affirmative
 answer would settle Question~\ref{q-further-general} for $n=3$.
\end{enumerate}
\end{question}

Since $14/5<3$ and $\mathbb T_1^4$ has measure one, H\"older's inequality shows that an affirmative
answer to part~(2) implies part~(1); thus part~(1) is the weaker question.

\section*{Acknowledgments}
\begin{sloppypar}
The author was supported by the Chongqing Science and Technology Commission
(ncamc2022-msxm04), the Natural Science Foundation of Chongqing, China
(CSTB2024NSCQ-MSX0867, CSTB2024NSCQ-LZX0139), the NSF grants of China (Nos.~12301296 and 12371244), and the Science and
Technology Research Program of Chongqing Municipal Education Commission (Grant
No.~KJZD-K202400505).
\end{sloppypar}

\section*{Statements and Declarations}


\smallskip
\noindent\textbf{Competing interests.} The author has no relevant financial or non-financial
interests to disclose.

\smallskip
\noindent\textbf{Data availability.} Data sharing is not applicable to this article, as no datasets
were generated or analysed during the current study.

\smallskip
\noindent\textbf{Use of generative artificial intelligence.} The author used ChatGPT and Claude
during the research process to discuss mathematical ideas and to assist with the preparation of
the manuscript. All mathematical statements and proofs in the article were carefully checked and
independently verified by the author. The author takes full responsibility for the accuracy and
integrity of the work.

\end{document}